\documentclass[oneside, reqno, 10pt, a4paper]{amsart}

\title[Reduced order models for hydroelasticity]{Reduced order models for hydroelasticity problems on very large floating structures}
\date{\today}
\address{$^\dagger$Faculty Of Civil Engineering and Geosciences\\TU Delft\\Delft\\The Netherlands}
\author[N. Mueller]{Nicholas Mueller$^\dagger$}
\email{nmueller@tudelft.nl}
\author[O. Colom\'es]{Oriol Colom\'es$^\dagger$}
\email{J.O.ColomesGene@tudelft.nl}

\usepackage{dutchcal}
\usepackage{microtype,times}
\AtBeginDocument{
  \DeclareSymbolFont{AMSb}{U}{msb}{m}{n}
  \DeclareSymbolFontAlphabet{\mathbb}{AMSb}
}
\DeclareFontFamily{U}{mathx}{\hyphenchar\font45}
\DeclareFontShape{U}{mathx}{m}{n}{<-> mathx10}{}
\DeclareSymbolFont{mathx}{U}{mathx}{m}{n}
\DeclareMathAccent{\widebar}{0}{mathx}{"73}
\DeclareMathAccent{\widecheck}{0}{mathx}{"71}

\usepackage[dvipsnames]{xcolor}
\usepackage{graphicx}
\usepackage{subfig}
\usepackage{svg}
\usepackage{tikz}
\tikzstyle{arrow} = [thick,->,>=stealth]
\usetikzlibrary{shapes.misc,matrix,fit,positioning,arrows.meta,decorations.pathreplacing,calc,shapes.geometric,arrows}
\tikzset{Matrix/.style={matrix of nodes, font=\footnotesize,text height=1pt, text depth=0.5pt, text width=8.5pt, align=center, column sep=0pt, row sep=0pt, nodes in empty cells}}
\tikzset{cross/.style={cross out, draw=black, minimum size=2*(#1-\pgflinewidth), inner sep=0pt, outer sep=0pt},cross/.default={3pt}}
\usetikzlibrary{patterns}
\definecolor{setupfluid}{RGB}{220,241,250}
\definecolor{setupdamp}{RGB}{180,222,240}
\definecolor{setupsurf}{RGB}{20,40,230}
\definecolor{setupstruct}{RGB}{230,20,20}
\definecolor{setupjoint}{RGB}{20,130,20}
\definecolor{setupbed}{RGB}{110,50,10}
\definecolor{setupdim}{RGB}{70,70,70}
\tikzset{
  setup fluid/.style={fill=setupfluid, draw=none},
  setup damp/.style={fill=setupdamp, draw=none, pattern color=setupsurf!35},
  setup surf/.style={draw=setupsurf, thick},
  setup bdry/.style={draw=setupsurf, thick, dashed},
  setup struct/.style={draw=setupstruct, line width=2.2pt},
  setup bed/.style={draw=setupbed, line width=2.2pt},
  setup lfs/.style={fill=setupjoint, draw=setupjoint!60!black, minimum size=5pt, inner sep=0pt, rectangle},
  setup lj/.style={fill=setupjoint, draw=setupjoint!60!black, minimum size=6pt, inner sep=0pt, circle},
  setup dim/.style={draw=setupdim, thin, {Stealth[length=4pt]}-{Stealth[length=4pt]}},
  setup guide/.style={draw=setupdim, very thin, densely dotted},
  setup lbl/.style={font=\footnotesize, text=setupdim},
}
\usepackage[a4paper, pdftex, left=2cm, top=2cm, right=2cm, bottom=2cm]{geometry}
\usepackage[final]{pdfpages}
\usepackage{changepage}

\usepackage[foot]{amsaddr}

\usepackage{url}
\usepackage{hyperref}
\hypersetup{
    breaklinks=true,
    bookmarksopen=true,
    pdftitle={Reduced order models for hydroelasticity problems on very large floating structures}, 
    pdfauthor={Nicholas Mueller, Oriol Colomes}, 
    pdfsubject={Model order reduction, reduced basis method, fluid-structure interaction, very large floating structures}, 
    pdfkeywords={complexity reduction, algorithmic efficiency, parametric dependence}, 
    colorlinks=true,
    linkcolor=black,
    citecolor=blue,
    filecolor=black,
    urlcolor=blue
}

\usepackage{csquotes}
\usepackage[backend=biber, maxbibnames=5, style=numeric-comp, isbn=false, bibencoding=utf8, safeinputenc, url=false, doi=true, giveninits=true]{biblatex}

\PassOptionsToPackage{normalem}{ulem}
\usepackage{ulem}
\providecolor{added}{rgb}{0,0,1}
\providecolor{deleted}{rgb}{1,0,0}

\usepackage{float}
\usepackage{framed}
\usepackage{verbatim}
\usepackage{fancyvrb}
\usepackage{booktabs}
\usepackage{colortbl}
\usepackage{multirow}
\usepackage{algorithm}
\usepackage{algpseudocode}
\makeatletter
\algdef{S}[IF]{IfNoThen}[1]{\algorithmicif\ #1}
\makeatother
\usepackage[inline]{enumitem}
\usepackage{siunitx}
\usepackage{mathtools}
\mathtoolsset{showonlyrefs}

\newtheorem{assumption}{Assumption}
\newtheorem{remark}{Remark}

\newtheorem{proposition}{Proposition}

\usepackage[breakable]{tcolorbox}
\tcbuselibrary{theorems}
\tcbuselibrary{skins}
\tcbset{
	commonstyle/.style={
		theorem style=plain,
		enhanced jigsaw,
		fonttitle=\bfseries,
		fontupper=\itshape,
		halign=justify,
		separator sign=:,
		description delimiters none,
		description font=\bfseries, 
		terminator sign={.\hspace{0.25em}},
		arc=0mm,outer arc=0mm,
		boxrule=0pt,toprule=0pt,bottomrule=0pt,leftrule=0pt,rightrule=0pt,
		titlerule=0pt,toptitle=0pt,bottomtitle=0pt,top=0pt,
		colback=white,coltitle=black,
		boxsep=0pt, bottom=0pt, left=0pt, 
	}
}
\newtcbtheorem[]{myproblem}{Problem}%
{center, commonstyle, fonttitle=\bfseries}{pb}
\newtcbtheorem[]{mydefinition}{Definition}
{center, commonstyle, fonttitle=\bfseries}{pb}
\newtcbtheorem[]{myassumption}{Assumption}
{center, commonstyle, fonttitle=\bfseries}{pb}

\definecolor{shadecolor}{gray}{.92}
\definecolor{incolor}{rgb}{0,0,.7}
\definecolor{outcolor}{rgb}{.65,0,0}
\definecolor{syntaxcolor}{rgb}{.65,0,0}
\definecolor{bg}{rgb}{0.93,0.93,0.93}
\definecolor{myblue}{RGB}{93,188,210}
\definecolor{mygreen}{RGB}{189,210,93}
\definecolor{myorange}{RGB}{210,173,93}
\definecolor{myred}{RGB}{210,93,130}
\definecolor{mydarkblue}{RGB}{93,130,210}
\definecolor{mydarkgreen}{RGB}{93,210,173}

\usepackage{amsmath, amsfonts, amssymb, amscd, bm, bbm, mathtools, stmaryrd}

\renewcommand{\vec}[1]{\underline{#1}}

\newcommand{\N}{\mathbb{N}}
\newcommand{\R}{\mathbb{R}}

\usepackage{acronym}
\acrodef{ode}[ODE]{ordinary differential equation}
\acrodef{pde}[PDE]{partial differential equation}
\acrodef{fe}[FE]{finite element}
\acrodef{dg}[DG]{discontinuous Galerkin}
\acrodef{cdg}[C/DG]{continuous/discontinuous Galerkin}
\acrodef{fem}[FEM]{finite element method}
\acrodef{bem}[BEM]{boundary element method}
\acrodef{dof}[DOF]{degree of freedom}
\acrodefplural{dof}[DOFs]{degrees of freedom}
\acrodef{be}[BE]{Backward Euler}
\acrodef{hf}[HF]{high fidelity}
\acrodef{fom}[FOM]{full order model}
\acrodef{lhs}[LHS]{left hand side}
\acrodef{rhs}[RHS]{right hand side}
\acrodef{rom}[ROM]{Reduced order model}
\acrodef{rb}[RB]{reduced basis}
\acrodefplural{rb}[RBs]{reduced bases}
\acrodef{svd}[SVD]{singular value decomposition}
\acrodef{sthosvd}[ST-HOSVD]{sequentially truncated high order singular value decomposition}
\acrodef{pod}[POD]{proper orthogonal decomposition}
\acrodef{lspg}[LSPG]{least-squares Petrov-Galerkin}
\acrodef{tpod}[TPOD]{truncated proper orthogonal decomposition}
\acrodef{strb}[ST-RB]{space-time reduced basis}
\acrodef{eim}[EIM]{empirical interpolation method}
\acrodef{deim}[DEIM]{discrete empirical interpolation method}
\acrodef{mdeim}[MDEIM]{its matrix counterpart}
\acrodef{sopt}[S-OPT]{subspace-orthogonal point selection}
\acrodef{stmdeimrb}[ST-MDEIM-RB]{space-time MDEIM-RB}
\acrodef{dl}[DL]{deep learning}
\acrodef{nn}[NN]{neural network}
\acrodef{tt}[TT]{tensor-train}
\acrodef{ttrb}[TT-RB]{tensor-train reduced basis}
\acrodef{podrb}[POD-RB]{proper orthogonal decomposition reduced basis}
\acrodef{ttsvd}[TT-SVD]{tensor-train SVD}
\acrodef{ttcross}[TT-CROSS]{tensor-train cross}
\acrodef{ttmdeim}[TT-MDEIM]{tensor-train MDEIM}
\acrodef{jit}[JIT]{just-in-time}
\acrodef{hpc}[HPC]{high-performance computing}
\acrodef{rbf}[RBF]{radial basis function}
\acrodefplural{rbf}[RBFs]{radial bases functions}
\acrodef{ale}[ALE]{arbitrary Eulerian-Lagriangian}
\acrodef{fsi}[FSI]{fluid-structure interaction}
\acrodef{vlfs}[VLFS]{very large floating structure}

\graphicspath{{img/}}

\newcommand{\asmpt}[1]{Assumption~\ref{#1}}

\newcommand{\myfont}[1]{{\fontfamily{qcr}\selectfont #1}}

\begin{document}

\begin{abstract}
    In this paper, we develop projection-based reduced-order models for the solution of parameterised hydroelasticity problems involving very large floating structures. These problems are modelled using a mixed-dimensional, monolithic formulation coupling a linear potential flow model for the fluid with a linear Poisson--Kirchhoff equation for the structure under the thin-plate assumption. Starting from a finite element discretisation, we construct a reduced basis approximation via proper orthogonal decomposition of a dictionary of solution snapshots. To keep online evaluations fast, we hyper-reduce the weak form using empirical interpolation, lowering the cost of assembling the reduced operators.
    The resulting approach is highly general, as it applies to both frequency- and time-domain problems and accommodates arbitrary geometries for both the fluid and the structure. Most importantly, the proposed methodology achieves the two principal objectives of reduced-order modelling: computational efficiency and solution accuracy. These claims are supported by numerical experiments on three benchmark problems, each considered in both the time and frequency domains: a beam with an elastic joint in a 2D fluid domain, a beam in a 2D fluid domain characterised by an irregular seabed, and a plate in a 3D fluid domain. In each case, the parameterisation affects both the fluid and the structure, through the frequency of the incoming waves and the structural material properties, respectively.
\end{abstract}

\maketitle

\section{Introduction}
\label{sec:introduction}

In recent years, there has been a growing interest in the study of \ac{vlfs}, driven by their potential in offshore applications such as floating airports and cities \cite{WANG201162,ZHANG201746,MARINO2024119251}, and renewable energy production \cite{LAMASPARDO2015677,RePEc:eee:rensus:v:66:y:2016:i:c:p:815-824,https://doi.org/10.1002/pip.2466}. These structures are subject to complex fluid-structure interactions, leading to challenging hydroelasticity problems whose accurate modelling and simulation are crucial for their design and analysis. Common modelling strategies include the \ac{bem} \cite{Watanabe2004,Hemanth2025MDBEM,Hemanth2025PorousVLFS}, the \ac{fem} \cite{Maeda1995,Hamamoto1998,COLOMESMONOLITHIC2023714} and hybrid methods combining the two \cite{Hong2016BEMFEM,Shirkol2019BEMFEM}. \\

\noindent
The great accuracy achieved by the aforementioned methods -- henceforth referred to as \ac{hf} approaches -- comes at the cost of significant computational requirements, owing to their inherently high dimensionality; even with \ac{hpc} resources, this cost can be prohibitive \cite{lassila2013model}, especially in multi-query scenarios such as design optimization \cite{quarteroni2014reduced,Benner2015} or uncertainty quantification \cite{Rozza2008,Peherstorfer2018}. Such scenarios arise naturally in the presence of parametric dependencies affecting the underlying physics -- typically through fluid/material coefficients, boundary conditions, source terms, or geometry -- in which case the \ac{hf} model is encoded by a parameterised \ac{pde}, to be solved for a range of parameter values. \\

\noindent
\acp{rom} are efficient alternatives which promise accurate approximations of \ac{hf} solutions at a fraction of the computational cost. These algorithms, whose overall goal is to reduce the dimension of the manifold of parameterised solutions, fall into three main categories: (i) data-driven methods \cite{Peherstorfer2018,Brunton2016}, (ii) physics-based projection methods \cite{quarteroni2014reduced,Benner2015}, and (iii) hybrid methods \cite{Raissi2019}; in this work we focus exclusively on the second category. Undoubtedly, one of the most well-known exponents of these algorithms is the \ac{rb} method \cite{quarteroni2015reduced}: a low-dimensional subspace approximating the solution manifold is built from a dictionary of \ac{hf} solutions -- commonly referred to as snapshots -- and the governing equations are projected onto it to obtain the \ac{rom}. A second key ingredient in the construction of efficient \acp{rom} is hyper-reduction of the weak formulation, typically carried out via a collocation method \cite{CARLBERG2013623} such as the \ac{eim} \cite{barrault2004empirical}; this enables the cheap evaluation of (approximate) \ac{hf} operators, such as the residual and Jacobian, for any value of the parameter.\\

\noindent
In this work, we develop a general-purpose framework for projection-based \acp{rom} applied to hydroelastic problems on \acp{vlfs}, addressing both the frequency and the time domain. To the best of our knowledge, this work represents one of the first applications of these models in the context of hydroelasticity for \acp{vlfs}, largely owing to the challenging nature of the underlying problem: as in any \ac{fsi} problem, the coupling of the fluid and structure models is far from trivial, and may be carried out via one of two approaches, namely (i) partitioned, or (ii) monolithic. Partitioned approaches are based on the sequential solution of the fluid and structure models; they are simpler to implement, but suffer from numerical instabilities due to the added mass effect \cite{causin2005added}. Monolithic approaches, on the other hand, solve the fluid and structure models simultaneously; they are inherently stable, yet far more challenging to implement, since they involve coupling terms arising from mixed-dimensional discretisations. In this work, we adopt the monolithic approach developed in \cite{COLOMESMONOLITHIC2023714}, which successfully overcomes the difficulties typically associated with this class of solvers by exploiting the \ac{cdg} framework of \cite{engel2002continuous}; the resulting formulation is applicable to both the frequency and the time domain, as well as to linear and nonlinear models for the fluid and/or the structure, and forms the \ac{fom} underlying the \acp{rom} we subsequently develop. We highlight that the \acp{rom} framework developed in this work can be directly applied to the case of floating membranes \cite{agarwal2024dynamic}, floating elastic structures using a Mindlin--Timoshenko formulation \cite{pradnyanata2026unified}, or floating submerged structures \cite{wegert2026discontinuous}. In the frequency domain, we construct the reduced subspace via a \ac{tpod}-based approach \cite{Volkwein2012} -- as is typically done in the \ac{rb} method \cite{quarteroni2015reduced} -- and hyper-reduce the problem's \ac{rhs} and \ac{lhs} by means of the \ac{deim} \cite{chaturantabut2010nonlinear} and \ac{mdeim} \cite{NEGRI2015431}, respectively. In the time domain, we run analogous procedures separately in space and in time, and take the Kronecker product of the resulting reduced subspaces to construct the final one. This constitutes the \ac{strb} approach \cite{doi:10.1137/22M1509114,choi2021space,kim2021efficient,yano2014space2,MUELLER2024115767}, a recent development in the field of projection-based \acp{rom} for time-dependent problems. We also note the work of \cite{TENDERINI2025118347}, in which the authors successfully apply the \ac{strb} approach to an \ac{fsi} problem arising in haemodynamics. To the best of our knowledge, this is the only other application of the \ac{strb} approach to an \ac{fsi} problem. However, unlike the present work, it does not address the additional challenges associated with the hyper-reduction of weak formulations.
\\

\noindent
The contributions of this work can be summarised as follows:
\begin{itemize}
  \item We develop a general-purpose framework for projection-based \acp{rom} applied to parameterised hydroelastic problems on \acp{vlfs} -- to the best of our knowledge, the first such framework in this context.
  \item We provide a comprehensive numerical study of the proposed methodology, considering three benchmark problems in both the frequency and the time domain: a floating beam with an elastic joint in a 2D fluid domain, a floating beam in a 2D fluid domain characterised by an irregular seabed, and a plate in a 3D fluid domain. In each case, we consider parameterisations affecting the frequency of the incoming waves, as well as the structure's material properties.
  \item We extend \texttt{GridapROMs.jl} \cite{MUELLER2026109985}, our open-source software package written in Julia that implements a wide range of \acp{rom} for parameterised \acp{pde}, to accommodate the novel aspects of the proposed methodology and to conduct our numerical experiments using distributed-in-memory capabilities. Although software development is not the primary focus of this work, the package integrates several state-of-the-art components, ranging from solvers for mixed-dimensional parameterised \acp{pde} to comprehensive \ac{rom} workflows, within a unified \ac{hpc} architecture. This integration is particularly important for the present work, as it enables the efficient execution of our numerical experiments. Moreover, we anticipate that the resulting software infrastructure will be of interest to a broader community of researchers.
\end{itemize}
The remainder of this paper is structured as follows. In Section~\ref{sec:fom}, we introduce the \ac{fom} for hydroelasticity problems on \acp{vlfs}. In Section~\ref{sec:rom}, we develop the projection-based \acp{rom} for the \ac{fom} introduced in Section~\ref{sec:fom}. In Section~\ref{sec:results}, we present the results of our numerical tests, and finally, in Section~\ref{sec:conclusions}, we draw our conclusions and discuss future research directions.
\section{Full-order model}
\label{sec:fom}

\subsection{Problem setup}
Let us consider a thin structure $\Gamma_{\texttt{S}} \subset \mathbb{R}^{d-1}$ floating on a fluid domain $\Omega_{\texttt{F}} \subset \mathbb{R}^d$, with $d$ indicating the spatial dimension ($d = 2,3$ in our numerical experiments). We also introduce the following topological entities:
\begin{itemize}
  \item The free surface $\Gamma_{\texttt{FS}} \subset \mathbb{R}^{d-1}$ of the fluid domain.
  \item The sea bottom $\Gamma_{\texttt{B}} \subset \mathbb{R}^{d-1}$ of the fluid domain.
  \item The inlet and outlet surfaces $\Gamma_{\texttt{IN}}$ and $\Gamma_{\texttt{OUT}}$ of the fluid domain.
  \item The interface between the structure and the free surface $\Lambda_{\texttt{FS}} \subset \mathbb{R}^{d-2}$.
  \item A set of internal joints for the structure, which we denote as $\Lambda_{\texttt{J}} \subset \mathbb{R}^{d-2}$.
\end{itemize}
\begin{figure}
  \centering
  \includegraphics[width=0.8\textwidth]{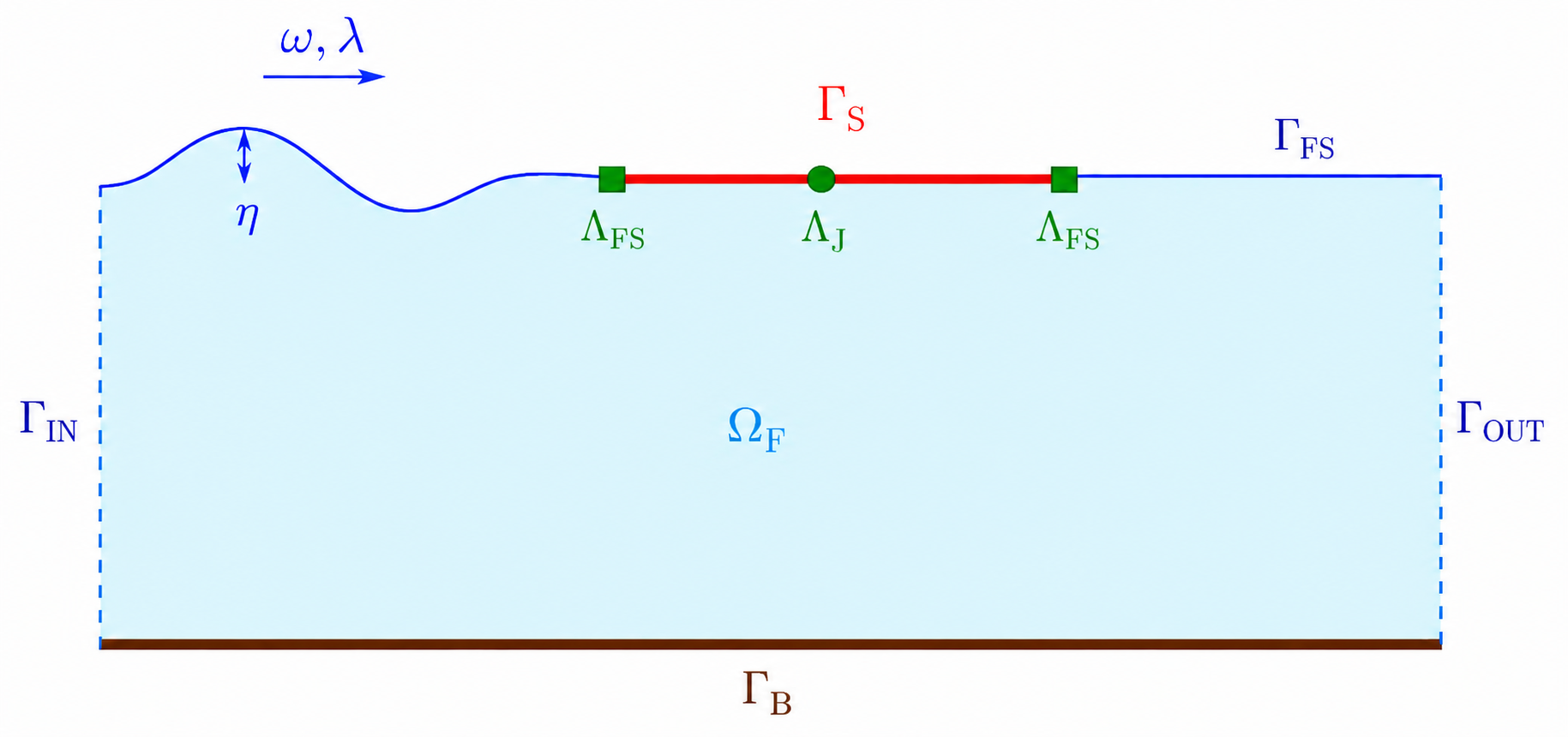}
  \caption{Schematic of the problem setup.}
  \label{fig:problem_setup}
\end{figure}
The problem setup is illustrated in \autoref{fig:problem_setup}. As previously mentioned, one of the challenges we face is the coupling of quantities across dimensions $d$, $d-1$ and $d-2$. We now make the following assumptions on the fluid and the structure:
\begin{assumption}
  The fluid is inviscid and incompressible, and the flow is irrotational; additionally, there is no cavitation, i.e. no boundary layer between fluid and structure.
  \label{asmpt:fluid}
\end{assumption}
\begin{assumption}
  The incoming waves have small gradients, and can be described by (linear) Airy wave theory.
  \label{asmpt:waves}
\end{assumption}
\begin{assumption}
  The floating structure is thin, and its dynamics can be described by the (linear) Poisson-Kirchhoff equation (or the Euler-Bernoulli equation, when considering $d = 2$).
  \label{asmpt:structure}
\end{assumption}
These assumptions are common in the literature on hydroelasticity for \acp{vlfs}, and are typically made to simplify the problem's formulation. Before stating it explicitly, we introduce the following notation:
\begin{itemize}
  \item The temporal domain $\mathcal{T} \doteq (0,T)$, where $T > 0$ denotes the final time instant. 
  \item We introduce a space of parameters $\mathcal{P} \subset \R^p$, for a given $p \in \N$, and we denote one of its elements by $\bm{\mu} \in \mathcal{P}$. We employ the notation $(\cdot)^{\bm{\mu}}$ to indicate the dependence of a variable on the value of the parameter $\bm{\mu}$.
\end{itemize}
Thanks to \asmpt{asmpt:fluid}, the fluid velocity $\vec{u}^{\bm{\mu}} : \Omega_{\texttt{F}} \times \mathcal{T} \to \R^d$ can be described in terms of a potential field $\phi^{\bm{\mu}} : \Omega_{\texttt{F}} \times \mathcal{T} \to \R^d$ such that $\vec{u}^{\bm{\mu}} = \bm{\nabla} \phi^{\bm{\mu}}$. The latter satisfies the Laplace equation in the fluid domain
\begin{equation}
  \label{eq:laplace}
  \Delta \phi^{\bm{\mu}} = 0 \quad \text{in } \Omega_{\texttt{F}} \times \mathcal{T},
\end{equation}
and the following boundary conditions:
\begin{subequations}
  \label{eq:bcs}
  \begin{align}
    \label{eq:no penetration bc}
    \vec{n} \cdot \bm{\nabla} \phi^{\bm{\mu}} &= 0 &&\text{on } \Gamma_{\texttt{B}} \times \mathcal{T} &&\textit{no penetration}, \\ 
    \label{eq:inlet bc}
    \vec{n} \cdot \bm{\nabla} \phi^{\bm{\mu}} &= u^{\bm{\mu}}_{\texttt{IN}} &&\text{on } \Gamma_{\texttt{IN}} \times \mathcal{T} &&\textit{inlet condition}, \\ 
    \label{eq:outlet bc}
    \vec{n} \cdot \bm{\nabla} \phi^{\bm{\mu}} &= u^{\bm{\mu}}_{\texttt{OUT}} &&\text{on } \Gamma_{\texttt{OUT}} \times \mathcal{T} &&\textit{outlet condition}, \\ 
    \label{eq:free surface bc}
    \vec{n} \cdot \bm{\nabla} \phi^{\bm{\mu}} &= \dot{\eta}^{\bm{\mu}} &&\text{on } (\Gamma_{\texttt{FS}} \cup \Gamma_{\texttt{S}}) \times \mathcal{T} &&\textit{free surface condition}, \\
    \label{eq:dynamic bc}
    p^{\bm{\mu}} &= -\rho_{\omega}(\dot{\phi}^{\bm{\mu}} + g\eta^{\bm{\mu}}) &&\text{on } (\Gamma_{\texttt{FS}} \cup \Gamma_{\texttt{S}}) \times \mathcal{T} &&\textit{dynamic condition}.
  \end{align}
\end{subequations}
Here, $\vec{n}$ is the outward normal vector to the boundary, $u^{\bm{\mu}}_{\texttt{IN}}$ and $u^{\bm{\mu}}_{\texttt{OUT}}$ are the inlet and outlet velocities along the outward normal direction, $\eta^{\bm{\mu}} : (\Gamma_{\texttt{FS}} \cup \Gamma_{\texttt{S}}) \times \mathcal{T} \to \R$ is the free surface elevation (which was already illustrated in \autoref{fig:problem_setup}), $p^{\bm{\mu}} : (\Gamma_{\texttt{FS}} \cup \Gamma_{\texttt{S}}) \times \mathcal{T} \to \R$ is the pressure field, $\rho_{\omega}$ is the fluid density and $g$ is the gravitational acceleration. We recall that Eqs.~\eqref{eq:free surface bc}--\eqref{eq:dynamic bc} result from the small gradient assumption on the incoming waves. Additionally, we fix the value of $p^{\bm{\mu}}$ to zero on $\Gamma_{\texttt{FS}}$, assuming that the atmospheric pressure can be defined up to an additive constant. Lastly, \asmpt{asmpt:structure} implies the validity of the Poisson-Kirchhoff equation for the floating plate:
\begin{equation}
  \label{eq:poisson-kirchhoff}
  \rho_b h_b \ddot{\eta}^{\bm{\mu}} + \bm{\nabla}^2 : (\bm{C} : \bm{\nabla}^2 \eta^{\bm{\mu}}) = p^{\bm{\mu}} \quad \text{on } \Gamma_{\texttt{S}} \times \mathcal{T},
\end{equation}
where $\bm{\nabla}^2$ is the Hessian operator, $\rho_b$ and $h_b$ are respectively the structure's density and thickness, and $\bm{C}$ is the fourth-order symmetric elastic tensor. Assuming that the structure is isotropic and aligned with the coordinate axes, $\bm{C}$ can be expressed as follows:
\begin{align}
  \label{eq:elastic tensor}
  C_{ijkl} \doteq 
  \begin{cases}
    \frac{h_b^3}{12} \left(\mu (\delta_{ik} \delta_{jl} + \delta_{il} \delta_{jk}) + \lambda \delta_{ij} \delta_{kl} \right) & \text{if } 1 \leq i,j,k,l \leq 2, \\ 
    0 & \text{otherwise.}
  \end{cases}
\end{align}
Here, $\delta_{ij}$ is Kronecker's delta function, and $\mu \doteq \frac{E}{2(1+\nu)}$, $\lambda \doteq \frac{E\nu}{1-\nu^2}$ are the Lamé coefficients for a given Young modulus $E$ and Poisson coefficient $\nu$. Replacing \eqref{eq:poisson-kirchhoff} into \eqref{eq:dynamic bc} yields the following equations on the free surface and the structure:
\begin{subequations}
  \label{eq:coupled system}
  \begin{align}
    \label{eq:coupled system fs}
    \dot{\phi}^{\bm{\mu}} + g \eta^{\bm{\mu}} &= 0 &&\text{on } \Gamma_{\texttt{FS}} \times \mathcal{T}, \\
    \label{eq:coupled system str}
    d_0 \ddot{\eta}^{\bm{\mu}} + \bm{\nabla}^2 : (\bm{C}_{\rho} : \bm{\nabla}^2 \eta^{\bm{\mu}}) + \dot{\phi}^{\bm{\mu}} + g \eta^{\bm{\mu}} &= 0 &&\text{on } \Gamma_{\texttt{S}} \times \mathcal{T}, 
  \end{align}
\end{subequations}
where $\bm{C}_{\rho} \doteq \bm{C} / \rho_{\omega}$, and $d_0 \doteq \rho_b h_b / \rho_{\omega}$ is the draft (submerged section) of the structure. \\
Finally, we also introduce conditions for the structure's boundary and internal joints. For the former, we assume that the structure is free of reactions at $\Lambda_{\texttt{FS}}$, i.e. zero bending moment and shear force. For the latter, we assume that they behave as linear rotational springs with stiffness $k$. This means that the following conditions hold:
\begin{subequations}
  \label{eq:structure bcs}
  \begin{align}
    \label{eq:no moment}
    (\bm{C}_{\rho} : \bm{\nabla}^2 \eta^{\bm{\mu}}) \cdot \vec{n}_{\Lambda} &= 0 &&\text{on } \Lambda_{\texttt{FS}} \times \mathcal{T}, \\
    \label{eq:no shear}
    \bm{\nabla} \cdot (\bm{C}_{\rho} : \bm{\nabla}^2 \eta^{\bm{\mu}}) \cdot \vec{n}_{\Lambda} &= 0 &&\text{on } \Lambda_{\texttt{FS}} \times \mathcal{T}, \\
    \label{eq:structure bcs joints}
    \{\!\{ \bm{C}_{\rho} : \bm{\nabla}^2 \eta^{\bm{\mu}} \}\!\} &= -k \llbracket \bm{\nabla} \eta^{\bm{\mu}} \otimes \vec{n}_{\Lambda} \rrbracket &&\text{on } \Lambda_{\texttt{J}} \times \mathcal{T}, \\
    \label{eq:no moment joints}
    \llbracket (\bm{C}_{\rho} : \bm{\nabla}^2 \eta^{\bm{\mu}}) \cdot \vec{n}_{\Lambda} \rrbracket &= 0 &&\text{on } \Lambda_{\texttt{J}} \times \mathcal{T}, \\
    \label{eq:no shear joints}
    \llbracket \bm{\nabla} \cdot (\bm{C}_{\rho} : \bm{\nabla}^2 \eta^{\bm{\mu}}) \cdot \vec{n}_{\Lambda} \rrbracket &= 0 &&\text{on } \Lambda_{\texttt{J}} \times \mathcal{T}.
  \end{align}
\end{subequations}
Here, $\vec{n}_{\Lambda}$ is the normal vector to $\Lambda_{\texttt{FS}}$ and $\Lambda_{\texttt{J}}$ coplanar with the structure $\Gamma_{\texttt{S}}$, whereas $\{\!\{\cdot\}\!\}$ and $\llbracket \cdot \rrbracket$ are the average and jump operators, respectively. The conditions on the joints are derived by noting that the bending moment and shear force at the joints are proportional to the jump in the surface elevation gradient across them, with stiffness $k$ as proportionality constant. \\
The full order equations described in Subsection \ref{subs:weak form} are obtained by combining Eqs.~\eqref{eq:laplace}, \eqref{eq:bcs}, \eqref{eq:coupled system} and \eqref{eq:structure bcs}.

\subsection{Full order equations: weak formulation}
\label{subs:weak form}
The definition of the weak formulation is based on the work \cite{COLOMESMONOLITHIC2023714} and its precursor \cite{AKKERMAN2020107114}, to which we refer for a complete derivation. The potential field, is typically modelled by introducing a Bochner space 
\begin{equation}
  \mathcal{V} \doteq L^2(\mathcal{T},H^1(\Omega_{\texttt{F}})) \doteq \{v : \Omega_{\texttt{F}} \times \mathcal{T} \to \R \text{ such that } \int_{\mathcal{T}} \|v(\cdot,t)\|^2_{H^1(\Omega_{\texttt{F}})} dt < \infty \},
\end{equation}
whereas for the surface elevation, we introduce the two following lower-dimensional spaces 
\begin{equation}
  \label{eq:trace space}
  \begin{split}
    \mathcal{V}_{\Gamma_{\texttt{FS}}} &\doteq \{v_n(\cdot,t)|_{\Gamma_{\texttt{FS}}} \text{ such that } v_n(\cdot,t) \doteq \vec{n} \cdot \bm{\nabla} v(\cdot,t) \text{ where } v \in \mathcal{V}, \forall t \in \mathcal{T} \}, \\ 
    \mathcal{W}_{\Gamma_{\texttt{S}}} &\doteq \{v_n(\cdot,t)|_{\Gamma_{\texttt{S}}} \text{ such that } v_n(\cdot,t) \doteq \vec{n} \cdot \bm{\nabla} v(\cdot,t) \text{ where } v \in \mathcal{V}, \forall t \in \mathcal{T} \} \cap L^2(\mathcal{T},H^2(\Gamma_{\texttt{S}})).
  \end{split}
\end{equation}
Considering two separate trace spaces is integral to the derivation of a stable formulation \cite{AKKERMAN2020107114}. However, the presence of the internal joints in the structure implies that the surface elevation gradients may be discontinuous across $\Lambda_{\texttt{J}}$, and thus $\mathcal{W}_{\Gamma_{\texttt{S}}}$ is not a suitable space as defined in \eqref{eq:trace space}. To circumvent this issue, we instead consider a broken trace space for the surface elevation, defined as follows:
\begin{equation}
  \mathcal{V}_{\Gamma_{\texttt{S}}} \doteq \{v(\cdot,t)|_{\Gamma_{\texttt{S}} \setminus \Lambda_{\texttt{J}}} : v \in \mathcal{V}, \forall t \in \mathcal{T}\}.
\end{equation}
The space above allows us to weakly impose the conditions on the internal joints \eqref{eq:structure bcs joints}--\eqref{eq:no shear joints}. To distinguish between free surface elevation and structural deflection, we use different notation for the corresponding variables and test functions, i.e. we denote the free surface elevation by $\kappa^{\bm{\mu}}$ with test function $v$, and the structural deflection by $\eta^{\bm{\mu}}$ with test function $u$. On the other hand, we use the pair $(\phi^{\bm{\mu}},w)$ to denote the potential and its test function. We now state the weak formulation of the monolithic problem: 
\begin{equation}
  \label{eq:weak form}
  \mathcal{B}^{\bm{\mu}}\left((\phi^{\bm{\mu}}, \kappa^{\bm{\mu}}, \eta^{\bm{\mu}}), (w, v, u)\right) = \mathcal{L}^{\bm{\mu}}\left((w, v, u)\right) \quad \forall (w, v, u) \in \mathcal{V} \times \mathcal{V}_{\Gamma_{\texttt{FS}}} \times \mathcal{V}_{\Gamma_{\texttt{S}}},
\end{equation}
where 
\begin{equation}
  \label{eq:bilinear form}
  \begin{split}
    \mathcal{B}^{\bm{\mu}}\left((\phi^{\bm{\mu}}, \kappa^{\bm{\mu}}, \eta^{\bm{\mu}}), (w, v, u)\right) &\doteq  
    \int_{\Omega_{\texttt{F}}} \bm{\nabla} \phi^{\bm{\mu}} \cdot \bm{\nabla} w - \int_{\Gamma_{\texttt{FS}}} \kappa^{\bm{\mu}} w
    - \int_{\Gamma_{\texttt{S}}} \eta^{\bm{\mu}} w
    + \int_{\Gamma_{\texttt{FS}}} \beta_{\texttt{F}} (\dot{\phi}^{\bm{\mu}}+ g\kappa^{\bm{\mu}}) (\alpha_{\texttt{F}} w + v)
    \\ & + \int_{\Gamma_{\texttt{S}}} (d_0 \ddot{\eta}^{\bm{\mu}} + \dot{\phi}^{\bm{\mu}} + g \eta^{\bm{\mu}}) u + \int_{\Gamma_{\texttt{S}}} (\bm{C}_{\rho} : \bm{\nabla}^2 \eta^{\bm{\mu}}) : \bm{\nabla}^2 u 
    \\ & + \int_{\Lambda_{\texttt{J}}} k \llbracket \bm{\nabla} \eta^{\bm{\mu}} \otimes \vec{n}_{\Lambda} \rrbracket : \llbracket \bm{\nabla} u \otimes \vec{n}_{\Lambda} \rrbracket,
  \end{split}
\end{equation}
and 
\begin{align}
  \label{eq:linear form}
  \mathcal{L}^{\bm{\mu}}\left((w, v, u)\right) \doteq \int_{\Gamma_{\texttt{IN}}} u^{\bm{\mu}}_{\texttt{IN}} w + \int_{\Gamma_{\texttt{OUT}}} u^{\bm{\mu}}_{\texttt{OUT}} w.
\end{align}
Let us now briefly outline the steps necessary to derive Eqs.~\eqref{eq:weak form}--\eqref{eq:linear form}. The linear form and the first two terms of the bilinear form result from integrating by parts the Laplace equation \eqref{eq:laplace} against $w$, and using the free surface condition \eqref{eq:free surface bc}. The third term of \eqref{eq:bilinear form} derives by testing the dynamic condition \eqref{eq:coupled system fs} against the modified test function $\alpha_{\texttt{F}} w + v$ and weighing the result by a parameter $\beta_{\texttt{F}}$. In essence, $\alpha_{\texttt{F}} w$ is added to $v$ -- which ordinarily would multiply the dynamic condition alone -- to ensure coercivity of the monolithic formulation \cite{AKKERMAN2020107114}, while the value of $\beta_{\texttt{F}}$ is fixed by that of $\alpha_{\texttt{F}}$ \cite{COLOMESMONOLITHIC2023714}. The second and third lines of \eqref{eq:bilinear form} are obtained by testing the dynamic condition on the structure \eqref{eq:coupled system str} against $u$. In particular, we integrate by parts twice -- to remove the fourth order term in \eqref{eq:coupled system str} -- and remove the resulting evaluations on the boundary, by noting they vanish as a result of the boundary conditions \eqref{eq:no moment}--\eqref{eq:no shear} and the equations on the joints \eqref{eq:structure bcs joints}--\eqref{eq:no shear joints}. The final term of \eqref{eq:bilinear form} is the only lower-dimensional term that survives the double integration process. As previously mentioned, the weak formulation \eqref{eq:weak form} is monolithic, as the coupling conditions \eqref{eq:coupled system} are incorporated directly into the definition of the bilinear form $\mathcal{B}^{\bm{\mu}}$, rather than imposed as separate constraints.

\subsection{Full order equations: semidiscrete problem}
\label{subs:semidiscrete problem}
To discretise in space the weak formulation \eqref{eq:weak form}, we introduce a conforming, quasi-uniform partition of $\Omega_{\texttt{F}}$, which we denote by $\Omega_{\texttt{F},h} \subset \R^d$, together with the induced partitions of the relevant lower-dimensional topological entities:
\begin{equation}
  \label{eq:FE topological entities}
  \Gamma_{\texttt{FS},h} \doteq \Omega_{\texttt{F},h} \cap \Gamma_{\texttt{FS}}, \qquad
  \Gamma_{\texttt{S},h} \doteq \Omega_{\texttt{F},h} \cap \Gamma_{\texttt{S}}, \qquad
  \Lambda_{\texttt{S},h} \doteq \Omega_{\texttt{F},h} \cap \Lambda_{\texttt{S}}.
\end{equation}
In other words, $\Gamma_{\texttt{FS},h} \subset \R^{d-1}$ and $\Gamma_{\texttt{S},h} \subset \R^{d-1}$ are the sets of faces of $\Omega_{\texttt{F},h}$ located on $\Gamma_{\texttt{FS}}$ and $\Gamma_{\texttt{S}}$, respectively, whereas $\Lambda_{\texttt{S},h} \subset \R^{d-2}$ is the set of edges between facets of $\Gamma_{\texttt{S},h}$. We henceforth assume that the joints are such that $\Lambda_{\texttt{J}} \subset \Lambda_{\texttt{S},h}$. After having introduced these topological entities, we can define the following \ac{fe} spaces:
\begin{align}
  \label{eq: fe spaces}
  \mathcal{V}_h &\doteq \{ v_h \in L^2 \left(\mathcal{T},C^0(\Omega_{\texttt{F}})\right) : v_h(\cdot,t) |_K \in \mathbb{P}_p(K), \forall (K,t) \in \Omega_{\texttt{F},h} \times \mathcal{T} \}, \\ 
  \mathcal{V}_{h,\Gamma_{\texttt{FS}}} &\doteq \{ v_h(\cdot,t)|_F : v_h \in \mathcal{V}_h, \forall (F,t) \in \Gamma_{\texttt{FS},h} \times \mathcal{T} \}, \\
  \mathcal{V}_{h,\Gamma_{\texttt{S}}} &\doteq \{ v_h(\cdot,t)|_F : v_h \in \mathcal{V}_h, \forall (F,t) \in \Gamma_{\texttt{S},h} \times \mathcal{T} \}.
\end{align}
Here, $\mathbb{P}_p(K)$ is the space of polynomials of degree at most $p \geq 2$ on the element $K$. We denote by $N_h^{\phi}$, $N_h^{\kappa}$ and $N_h^{\eta}$ the dimensions of $\mathcal{V}_h$, $\mathcal{V}_{h,\Gamma_{\texttt{FS}}}$ and $\mathcal{V}_{h,\Gamma_{\texttt{S}}}$, respectively, and by $N_h \doteq N_h^{\phi} + N_h^{\kappa} + N_h^{\eta}$ the total dimension of the semidiscrete problem. The latter can be formulated as follows: 
\begin{equation}
  \label{eq:semidiscrete weak form}
  \mathcal{B}_h^{\bm{\mu}}\left((\phi_h^{\bm{\mu}}, \kappa_h^{\bm{\mu}}, \eta_h^{\bm{\mu}}), (w_h, v_h, u_h)\right) = \mathcal{L}_h^{\bm{\mu}}\left((w_h, v_h, u_h)\right) \quad \forall (w_h, v_h, u_h) \in \mathcal{V}_h \times \mathcal{V}_{h,\Gamma_{\texttt{FS}}} \times \mathcal{V}_{h,\Gamma_{\texttt{S}}},
\end{equation}
where 
\begin{equation}
  \label{eq:semidiscrete bilinear form}
  \begin{split}
    \mathcal{B}_h^{\bm{\mu}}\left((\phi_{h}^{\bm{\mu}}, \kappa_{h}^{\bm{\mu}}, \eta_{h}^{\bm{\mu}}), (w_h, v_h, u_h)\right) 
    & \doteq  
    \int_{\Omega_{\texttt{F},h}} \bm{\nabla} \phi_{h}^{\bm{\mu}} \cdot \bm{\nabla} w_h - \int_{\Gamma_{\texttt{FS},h}} \kappa_{h}^{\bm{\mu}} w_h - \int_{\Gamma_{\texttt{S},h}} \eta_{h}^{\bm{\mu}} w_h 
    \\ & + \int_{\Gamma_{\texttt{FS},h}} \beta_{\texttt{F}} \left(\dot{\phi}_h^{\bm{\mu}} + g\kappa_{h}^{\bm{\mu}}\right) (\alpha_{\texttt{F}} w_h + v_h) 
    \\ & + \int_{\Gamma_{\texttt{S},h}} \left(d_0 \ddot{\eta}_h^{\bm{\mu}} + \dot{\phi}_h^{\bm{\mu}} + g \eta_{h}^{\bm{\mu}}\right) u_h + \int_{\Gamma_{\texttt{S},h}} (\bm{C}_{\rho} : \bm{\nabla}^2 \eta_{h}^{\bm{\mu}}) : \bm{\nabla}^2 u_h 
    \\ & + \int_{\Lambda_{\texttt{J}}} k \llbracket \bm{\nabla} \eta_{h}^{\bm{\mu}} \otimes \vec{n}_{\Lambda} \rrbracket : \llbracket \bm{\nabla} u_h \otimes \vec{n}_{\Lambda} \rrbracket
    + \int_{\Lambda_{\texttt{S},h}} \frac{\gamma}{h} \llbracket \bm{\nabla} \eta_h^{\bm{\mu}} \otimes \vec{n}_{\Lambda} \rrbracket : \llbracket \bm{\nabla} u_h \otimes \vec{n}_{\Lambda} \rrbracket 
    \\ & - \int_{\Lambda_{\texttt{S},h}} \{\!\{\bm{C}_{\rho} : \bm{\nabla}^2 \eta_{h}^{\bm{\mu}}\}\!\} : \llbracket \bm{\nabla} u_h \otimes \vec{n}_{\Lambda} \rrbracket - 
    \int_{\Lambda_{\texttt{S},h}} \llbracket \bm{\nabla} \eta_{h}^{\bm{\mu}} \otimes \vec{n}_{\Lambda} \rrbracket : \{\!\{\bm{C}_{\rho} : \bm{\nabla}^2 u_h\}\!\},
  \end{split}
\end{equation}
and 
\begin{align}
  \label{eq:semidiscrete linear form}
  \mathcal{L}_h^{\bm{\mu}}\left((w_h, v_h, u_h)\right) \doteq \int_{\Gamma_{\texttt{IN},h}} u^{\bm{\mu}}_{\texttt{IN}} w_h + \int_{\Gamma_{\texttt{OUT},h}} u^{\bm{\mu}}_{\texttt{OUT}} w_h.
\end{align}
With respect to the weak formulation \eqref{eq:weak form}, the semidiscrete problem \eqref{eq:semidiscrete weak form} only differs in that the bilinear form \eqref{eq:semidiscrete bilinear form} includes penalty terms (the last three) which ensure the consistency and stability of \eqref{eq:semidiscrete weak form}. These are derived by integrating the term $(\bm{C}_{\rho} : \bm{\nabla}^2 \eta_{h}^{\bm{\mu}}) : \bm{\nabla}^2 u_h$
on $\Gamma_{\texttt{S},h}$, and weakly enforcing Eqs.~\eqref{eq:no moment joints}--\eqref{eq:no shear joints} on $\Lambda_{\texttt{S},h}$:
\begin{equation*}
  \llbracket (\bm{C}_{\rho} : \bm{\nabla}^2 \eta^{\bm{\mu}}) \cdot \vec{n}_{\Lambda} \rrbracket = 0 \quad \text{on } \Lambda_{\texttt{S},h} \times \mathcal{T}, \qquad 
  \llbracket \bm{\nabla} \cdot (\bm{C}_{\rho} : \bm{\nabla}^2 \eta^{\bm{\mu}}) \cdot \vec{n}_{\Lambda} \rrbracket = 0 \quad \text{on } \Lambda_{\texttt{S},h} \times \mathcal{T}.
\end{equation*}
We recall that the value of $\gamma$ only depends on the material properties of the structure \cite{COLOMESMONOLITHIC2023714}, and the trace operator for $\mathcal{V}_h$ \cite{ArnoldPenalty1982}. We also note that the discrete problem is still monolithic, as the coupling conditions are still imposed as part of the definition of the bilinear form $\mathcal{B}_h^{\bm{\mu}}$. Lastly, in order to simplify the notation, we introduce the following ``Cartesian product'' quantities:
\begin{equation}
  x_h^{\bm{\mu}} \doteq (\phi_h^{\bm{\mu}}, \kappa_h^{\bm{\mu}}, \eta_h^{\bm{\mu}}), \qquad
  y_h \doteq (w_h, v_h, u_h), \qquad
  \mathcal{X}_h \doteq \mathcal{V}_h \times \mathcal{V}_{h,\Gamma_{\texttt{FS}}} \times \mathcal{V}_{h,\Gamma_{\texttt{S}}},
\end{equation}
which allows us to rewrite the semidiscrete problem \eqref{eq:semidiscrete weak form} in a more compact form:
\begin{equation}
  \label{eq:semidiscrete weak form compact}
  \mathcal{B}_h^{\bm{\mu}}\left(x_h^{\bm{\mu}}, y_h\right) = \mathcal{L}_h^{\bm{\mu}}\left(y_h\right) \quad \forall y_h \in \mathcal{X}_h.
\end{equation}

\subsection{Full order equations: time domain}
\label{subs:time domain}

In this subsection, we introduce a time discretisation for the semidiscrete problem \eqref{eq:semidiscrete weak form}. We introduce a uniform partition of the temporal domain $\mathcal{T}$, which we denote by $\mathcal{T}_{\delta} \doteq \{t_n\}_{n=0}^{N_{\delta}}$, where $t_0 \equiv 0$, $t_{N_{\delta}} \equiv T$, and $t_n - t_{n-1} = \delta$. Here, $N_{\delta}$ is the number of time steps, and $\delta$ is the time step size. We consider a generalised-$\alpha$ method for second-order equations \cite{chung1993generalizedalpha}, for which the following update rules apply:
\begin{align}
  \label{eq: generalised alpha}
  \begin{cases}
    x_{n+1} &= x_n + \delta \dot{x}_n + \frac{\delta^2}{2} \left( \left( 1- 2\beta \right)\ddot{x}_n + 2\beta \ddot{x}_{n+1}\right) \\
    \dot{x}_{n+1} &= \dot{x}_n + \delta \left( (1-\gamma)\ddot{x}_n + \gamma \ddot{x}_{n+1} \right)
  \end{cases}
  \implies
  \begin{cases}
    \dot{x}_{n+1} &= \frac{\gamma}{\beta \delta} (x_{n+1} - x_n) + \frac{1 - \gamma}{\beta}\dot{x}_n + \delta \frac{1-\gamma}{2\beta}\ddot{x}_n \\
    \ddot{x}_{n+1} &= \frac{1}{\beta \delta^2} (x_{n+1} - x_n) - \frac{1}{\beta \delta} \dot{x}_n + \frac{1-2\beta}{2\beta}\ddot{x}_n 
  \end{cases}
\end{align}
for positive scalars $\beta, \gamma$ that determine the stability and accuracy of the scheme. While running our numerical experiments, we consider $\beta \doteq \frac{1}{4}$ and $\gamma \doteq \frac{1}{2}$, which reduces to the second-order Newmark-$\beta$ method \cite{newmark1959method}. As the time marching eliminates the time dependency from the unknowns, we introduce the steady-state counterparts of \eqref{eq: fe spaces}:
\begin{align}
  \label{eq: steady fe spaces}
  \widebar{\mathcal{V}}_h &\doteq \{ v_h \in C^0(\Omega_{\texttt{F}}): v_h |_K \in \mathbb{P}_p(K), \forall K \in \Omega_{\texttt{F},h} \}, \\ 
  \widebar{\mathcal{V}}_{h,\Gamma_{\texttt{FS}}} &\doteq \{ v_h|_F : v_h \in \widebar{\mathcal{V}}_h, \forall F \in \Gamma_{\texttt{FS},h}\}, \\
  \widebar{\mathcal{V}}_{h,\Gamma_{\texttt{S}}} &\doteq \{ v_h|_F : v_h \in \widebar{\mathcal{V}}_h, \forall F \in \Gamma_{\texttt{S},h}\}.
\end{align}
Abusing the notation, we henceforth drop the overbar from the spaces in \eqref{eq: steady fe spaces}, as it will be clear from the context whether we are referring to time-dependent or time-independent spaces. Now, we introduce two constants 
\begin{equation}
  \label{eq:time identities}
  \dot{\delta} \doteq \frac{1}{\beta \delta}, \qquad 
  \ddot{\delta} \doteq \frac{1}{\beta \delta^2},
\end{equation}
and replacing them into the semidiscrete problem -- while employing the shorthand notation in \eqref{eq:semidiscrete weak form compact} -- yields the following fully discrete formulation: 
\begin{equation}
  \label{eq:time weak form}
  \mathcal{B}_{h,\delta}^{\bm{\mu}}(x_{h,n+1}^{\bm{\mu}}, y_h) = \mathcal{L}_{h,\delta}^{\bm{\mu}}(y_h) \quad \forall y_h \in \mathcal{X}_h,
\end{equation}
for all $n = 0,\hdots,N_{\delta}-1$, where 
\begin{equation}
  \label{eq:time bilinear form}
  \begin{split}
    \mathcal{B}_{h,\delta}^{\bm{\mu}}(x_{h,n+1}^{\bm{\mu}}, y_h) 
    & \doteq  
    \int_{\Omega_{\texttt{F},h}} \bm{\nabla} \phi_{h,n+1}^{\bm{\mu}} \cdot \bm{\nabla} w_h - \int_{\Gamma_{\texttt{FS},h}} \dot{\delta}\kappa_{h,n+1}^{\bm{\mu}} w_h - \int_{\Gamma_{\texttt{S},h}} \dot{\delta} \eta_{h,n+1}^{\bm{\mu}} w_h 
    \\ & + \int_{\Gamma_{\texttt{FS},h}} \beta_{\texttt{F}}\left(\dot{\delta}\phi_{h,n+1}^{\bm{\mu}} + g\kappa_{h,n+1}^{\bm{\mu}}\right) (\alpha_{\texttt{F}} w_h + v_h) 
    \\ & + \int_{\Gamma_{\texttt{S},h}} \left(d_0 \ddot{\delta}\eta_{h,n+1}^{\bm{\mu}} + \dot{\delta}\phi_{h,n+1}^{\bm{\mu}} + g \eta_{h,n+1}^{\bm{\mu}}\right) u_h 
    \\ & + \int_{\Gamma_{\texttt{S},h}} (\bm{C}_{\rho} : \bm{\nabla}^2 \eta_{h,n+1}^{\bm{\mu}}) : \bm{\nabla}^2 u_h 
    \\ & + \int_{\Lambda_{\texttt{J}}} k \llbracket \bm{\nabla} \eta_{h,n+1}^{\bm{\mu}} \otimes \vec{n}_{\Lambda} \rrbracket : \llbracket \bm{\nabla} u_h \otimes \vec{n}_{\Lambda} \rrbracket
    \\ & + \int_{\Lambda_{\texttt{S},h}} \frac{\gamma}{h} \llbracket \bm{\nabla} \eta_{h,n+1}^{\bm{\mu}} \otimes \vec{n}_{\Lambda} \rrbracket : \llbracket \bm{\nabla} u_h \otimes \vec{n}_{\Lambda} \rrbracket 
    \\ & - \int_{\Lambda_{\texttt{S},h}} \{\!\{\bm{C}_{\rho} : \bm{\nabla}^2 \eta_{h,n+1}^{\bm{\mu}}\}\!\} : \llbracket \bm{\nabla} u_h \otimes \vec{n}_{\Lambda} \rrbracket 
    \\ & - 
    \int_{\Lambda_{\texttt{S},h}} \llbracket \bm{\nabla} \eta_{h,n+1}^{\bm{\mu}} \otimes \vec{n}_{\Lambda} \rrbracket : \{\!\{\bm{C}_{\rho} : \bm{\nabla}^2 u_h\}\!\}, 
  \end{split}
\end{equation}
and 
\begin{align}
  \label{eq:time linear form}
  \mathcal{L}_{h,\delta}^{\bm{\mu}}(y_h) 
  &\doteq \int_{\Gamma_{\texttt{IN},h}} u^{\bm{\mu}}_{\texttt{IN}} w_h + \int_{\Gamma_{\texttt{OUT},h}} u^{\bm{\mu}}_{\texttt{OUT}} w_h 
  \\ & - \int_{\Gamma_{\texttt{FS},h}} \left(\dot{\delta}\kappa_{h,n}^{\bm{\mu}} - \frac{1 - \gamma}{\beta}\dot{\kappa}_{h,n}^{\bm{\mu}} - \delta \frac{1-\gamma}{2\beta}\ddot{\kappa}_{h,n}^{\bm{\mu}}\right) v_h 
  \\ & - \int_{\Gamma_{\texttt{S},h}} \left(\dot{\delta}\eta_{h,n}^{\bm{\mu}} - \frac{1 - \gamma}{\beta}\dot{\eta}_{h,n}^{\bm{\mu}} - \delta \frac{1-\gamma}{2\beta}\ddot{\eta}_{h,n}^{\bm{\mu}}\right) u_h
  \\ & + \int_{\Gamma_{\texttt{FS},h}} \beta_{\texttt{F}} \left(\dot{\delta}\phi_{h,n}^{\bm{\mu}} - \frac{1 - \gamma}{\beta}\dot{\phi}_{h,n}^{\bm{\mu}} - \delta \frac{1-\gamma}{2\beta}\ddot{\phi}_{h,n}^{\bm{\mu}}\right) (\alpha_{\texttt{F}} w_h + v_h)
  \\ & + \int_{\Gamma_{\texttt{S},h}} d_0\left( \ddot{\delta}\eta_{h,n}^{\bm{\mu}} + \frac{1}{\beta \delta} \dot{\eta}_{h,n}^{\bm{\mu}} - \frac{1-2\beta}{2\beta}\ddot{\eta}_{h,n}^{\bm{\mu}}\right) u_h  
  \\ & + \int_{\Gamma_{\texttt{S},h}} \left(\dot{\delta}\phi_{h,n}^{\bm{\mu}} - \frac{1 - \gamma}{\beta}\dot{\phi}_{h,n}^{\bm{\mu}} - \delta \frac{1-\gamma}{2\beta}\ddot{\phi}_{h,n}^{\bm{\mu}}\right) u_h
  .  
\end{align}
As discussed in \cite{COLOMESMONOLITHIC2023714}, the following relationship between $\alpha_{\texttt{F}}$ and $\beta_{\texttt{F}}$ must hold to guarantee well-posedness of \eqref{eq:time weak form}:
\begin{equation}
  \label{eq:alpha}
  \alpha_{\texttt{F}} \doteq \frac{\dot{\delta}(1-\beta_{\texttt{F}})}{g\beta_{\texttt{F}}}.
\end{equation} 
Assuming the above relationship holds, the bilinear form \eqref{eq:time bilinear form} is coercive, and can be shown to induce the following norm:
\begin{equation}
  \label{eq:inner product}
  \begin{split}
    \|x_h\|^2_{\mathcal{X}_h} &\doteq \|w_h\|^2_{H^1(\Omega_{\texttt{F},h})} + \|(\beta_{\texttt{F}}g)^{1/2}v_h\|^2_{L^2(\Gamma_{\texttt{FS},h})} + \|(\ddot{\delta}d_0 + g)^{1/2}u_h\|^2_{L^2(\Gamma_{\texttt{S},h})} 
    \\ &+ \|\bm{C}_{\rho}^{1/2} : \bm{\nabla}^2 u_h\|^2_{L^2(\Gamma_{\texttt{S},h})} + \|k^{1/2} \llbracket \bm{\nabla} u_h \otimes \vec{n}_{\Lambda} \rrbracket\|^2_{L^2(\Lambda_{\texttt{J}})} + \|h^{-1/2} \llbracket \bm{\nabla} u_h \otimes \vec{n}_{\Lambda} \rrbracket\|^2_{L^2(\Lambda_{\texttt{S},h})}.
  \end{split}
\end{equation} 
Algebraically, we can express \eqref{eq:time weak form} as a system of equations at each time step, as follows:
\begin{equation}
  \label{eq:time algebraic form}
  \begin{pmatrix}
    \bm{A}_{h,n+1}^{\bm{\mu}} & \bm{B}_{h,n+1}^{\bm{\mu}} & \bm{C}_{h,n+1}^{\bm{\mu}} \\
    \widetilde{\bm{B}}_{h,n+1}^{\bm{\mu}} & \bm{D}_{h,n+1}^{\bm{\mu}} & \bm{0} \\
    \widetilde{\bm{C}}_{h,n+1}^{\bm{\mu}} & \bm{0} & \bm{E}_{h,n+1}^{\bm{\mu}}
  \end{pmatrix}
  \begin{pmatrix}
    \bm{\phi}_{h,n+1}^{\bm{\mu}} \\
    \bm{\kappa}_{h,n+1}^{\bm{\mu}} \\
    \bm{\eta}_{h,n+1}^{\bm{\mu}}
  \end{pmatrix}
  =
  \begin{pmatrix}
    \bm{a}_{h,n}^{\bm{\mu}} \\
    \bm{b}_{h,n}^{\bm{\mu}} \\
    \bm{c}_{h,n}^{\bm{\mu}}
  \end{pmatrix}
  \Longleftrightarrow
  \bm{K}_{h,n+1}^{\bm{\mu}} \bm{x}_{h,n+1}^{\bm{\mu}} = \bm{f}_{h,n}^{\bm{\mu}},
\end{equation}
We henceforth refer to the above system as the \ac{fom} equations for the monolithic hydroelastic problem, expressed in time domain. Though never explicitly assembled in practice, we also introduce the space-time full-order equations:
\begin{equation}
  \label{eq:space-time algebraic form}
  \bm{K}_{h\delta}^{\bm{\mu}} \bm{x}_{h\delta}^{\bm{\mu}} = \bm{f}_{h\delta}^{\bm{\mu}}, \qquad 
  \bm{K}_{h\delta}^{\bm{\mu}} \in \R^{N_{h\delta} \times N_{h\delta}}, \quad \bm{x}_{h\delta}^{\bm{\mu}} \in \R^{N_{h\delta}}, \quad \bm{f}_{h\delta}^{\bm{\mu}} \in \R^{N_{h\delta}},
\end{equation}
obtained by stacking the systems in \eqref{eq:time algebraic form} for all time steps, and $N_{h\delta} \doteq N_h N_{\delta}$. We further discuss the properties of \eqref{eq:space-time algebraic form} throughout Section~\ref{sec:rom}. We also define the symmetric, positive definite matrix representing the product \eqref{eq:inner product} restricted to the \ac{fe} space $\mathcal{X}_h$:
\begin{equation}
  \label{eq:norm matrix}
  \bm{X}_h \doteq 
  \begin{pmatrix}
    \bm{X}_h^{\phi} & \bm{0} & \bm{0} \\
    \bm{0} & \bm{X}_h^{\kappa} & \bm{0} \\
    \bm{0} & \bm{0} & \bm{X}_h^{\eta}
  \end{pmatrix} \in \R^{N_h \times N_h}, \quad \text{where} \quad
  \bm{X}_h^{\phi} \in \R^{N_h^{\phi} \times N_h^{\phi}}, \ \bm{X}_h^{\kappa} \in \R^{N_h^{\kappa} \times N_h^{\kappa}}, \ \bm{X}_h^{\eta} \in \R^{N_h^{\eta} \times N_h^{\eta}}.
\end{equation}
Here, $\bm{X}_h^{\phi}$ and $\bm{X}_h^{\kappa}$ are associated with the first two terms in \eqref{eq:inner product}, respectively, while $\bm{X}_h^{\eta}$ is associated with the last four terms. 

\subsection{Full order equations: frequency domain}
\label{subs:frequency domain}

Now, we formulate the \ac{fom} in frequency domain. This is possible because the equations of motion for the fluid-structure system are linear, and thus the response of the system to a harmonic excitation at frequency $\omega$ is also harmonic at the same frequency. This allows us to express the potential and surface elevation fields as space-only-dependent functions, multiplied by an exponential in time:
\begin{equation}
  \label{eq:frequency ansatz}
  x_h^{\bm{\mu}}(\vec{x},t) = \widebar{x}_h^{\bm{\mu}}(\vec{x}) e^{-i \omega t}.
\end{equation}
Replacing the ansatz above into the semidiscrete problem \eqref{eq:semidiscrete weak form} and using the identities 
\begin{equation}
  \label{eq:frequency derivatives}
  \dot{x}_h^{\bm{\mu}} = -i \omega \widebar{x}_h^{\bm{\mu}} e^{-i \omega t}, \qquad 
  \ddot{x}_h^{\bm{\mu}} = -\omega^2 \widebar{x}_h^{\bm{\mu}} e^{-i \omega t},
\end{equation}
we can factor out the exponential in time from all terms in the bilinear and linear forms. This yields a frequency-domain formulation of the full order equations, where the unknowns are the space-only-dependent functions $\widebar{\phi}_h^{\bm{\mu}}$ and $\widebar{\eta}_h^{\bm{\mu}}$. As we are only interested in the spatial dependence of the solution, we consider the steady-state \ac{fe} spaces in \eqref{eq: steady fe spaces}. In the frequency-domain formulation, we adopt a sesquilinear form, i.e linear in its first argument and conjugate-linear in its second argument. We use \((\cdot)^*\) to denote complex conjugation for scalar quantities and Hermitian transposition for vectors and matrices. The fully discrete frequency-domain formulation of the full order equations can then be stated as follows:
\begin{equation}
  \label{eq:frequency weak form}
  \mathcal{B}_{h,\omega}^{\bm{\mu}}\left(x_h^{\bm{\mu}}, y_h\right) = \mathcal{L}_{h,\omega}^{\bm{\mu}}\left(y_h\right) \quad \forall y_h \in \mathcal{X}_h,
\end{equation}
where 
\begin{equation}
  \label{eq:frequency bilinear form}
  \begin{split}
    \mathcal{B}_{h,\omega}^{\bm{\mu}}\left(x_h^{\bm{\mu}}, y_h\right) 
    & \doteq  
    \int_{\Omega_{\texttt{F},h}} \bm{\nabla} \phi_{h}^{\bm{\mu}} \cdot \bm{\nabla} w_h^* - \int_{\Gamma_{\texttt{FS},h}} \kappa_{h}^{\bm{\mu}} w_h^* - \int_{\Gamma_{\texttt{S},h}} \eta_{h}^{\bm{\mu}} w_h^* 
    \\ & + \int_{\Gamma_{\texttt{FS},h}} \beta_{\texttt{F}} \left(-i \omega \phi_h^{\bm{\mu}} + g\kappa_{h}^{\bm{\mu}}\right) (\alpha_{\texttt{F}} w_h^* + v_h^*) 
    \\ & + \int_{\Gamma_{\texttt{S},h}} \left((g - d_0 \omega^2) \eta_h^{\bm{\mu}} -i \omega \phi_h^{\bm{\mu}} \right) u_h^* + \int_{\Gamma_{\texttt{S},h}} (\bm{C}_{\rho} : \bm{\nabla}^2 \eta_{h}^{\bm{\mu}}) : \bm{\nabla}^2 u_h^* 
    \\ & + \int_{\Lambda_{\texttt{J}}} k \llbracket \bm{\nabla} \eta_{h}^{\bm{\mu}} \otimes \vec{n}_{\Lambda} \rrbracket : \llbracket \bm{\nabla} u_h^* \otimes \vec{n}_{\Lambda} \rrbracket
    + \int_{\Lambda_{\texttt{S},h}} \frac{\gamma}{h} \llbracket \bm{\nabla} \eta_h^{\bm{\mu}} \otimes \vec{n}_{\Lambda} \rrbracket : \llbracket \bm{\nabla} u_h^* \otimes \vec{n}_{\Lambda} \rrbracket 
    \\ & - \int_{\Lambda_{\texttt{S},h}} \{\!\{\bm{C}_{\rho} : \bm{\nabla}^2 \eta_{h}^{\bm{\mu}}\}\!\} : \llbracket \bm{\nabla} u_h^* \otimes \vec{n}_{\Lambda} \rrbracket - 
    \int_{\Lambda_{\texttt{S},h}} \llbracket \bm{\nabla} \eta_{h}^{\bm{\mu}} \otimes \vec{n}_{\Lambda} \rrbracket : \{\!\{\bm{C}_{\rho} : \bm{\nabla}^2 u_h^*\}\!\},
  \end{split}
\end{equation}
and 
\begin{align}
  \label{eq:frequency linear form}
  \mathcal{L}_{h,\omega}^{\bm{\mu}}\left(y_h\right) \equiv \mathcal{L}_h^{\bm{\mu}}\left(y_h^*\right).
\end{align}
Algebraically, we express this as
\begin{equation}
  \label{eq:frequency algebraic form}
  \begin{pmatrix}
    \bm{A}_h^{\bm{\mu}} & \bm{B}_h^{\bm{\mu}} & \bm{C}_h^{\bm{\mu}} \\
    \widetilde{\bm{B}}_h^{\bm{\mu}} & \bm{D}_h^{\bm{\mu}} & \bm{0} \\
    \widetilde{\bm{C}}_h^{\bm{\mu}} & \bm{0} & \bm{E}_h^{\bm{\mu}}
  \end{pmatrix}
  \begin{pmatrix}
    \bm{\phi}_h^{\bm{\mu}} \\
    \bm{\kappa}_h^{\bm{\mu}} \\
    \bm{\eta}_h^{\bm{\mu}}
  \end{pmatrix}
  =
  \begin{pmatrix}
    \bm{a}_h^{\bm{\mu}} \\
    \bm{b}_h^{\bm{\mu}} \\
    \bm{c}_h^{\bm{\mu}}
  \end{pmatrix}
  \Longleftrightarrow
  \bm{K}_h^{\bm{\mu}} \bm{x}_h^{\bm{\mu}} = \bm{f}_h^{\bm{\mu}}.
\end{equation}
Lastly, the value of $\alpha_{\texttt{F}}$ that guarantees stability of \eqref{eq:frequency weak form} can be derived by replacing the identities  
\begin{equation}
  \label{eq:frequency identities}
  \dot{\delta} = -i \omega, \qquad
  \ddot{\delta} = -\omega^2,
\end{equation}
into Eq.~\eqref{eq:alpha}.
\begin{remark}
  \label{rmk:1}
  In the frequency domain, \eqref{eq:inner product} is a valid norm only for a restricted set of frequencies, as the term 
  \begin{equation*}
    (\ddot{\delta}d_0 + g) \equiv (g - d_0 \omega^2)
  \end{equation*}must be positive. This is equivalent to requiring that $\omega < \sqrt{g/d_0}$, which in practice always occurs in the numerical tests discussed in Section~\ref{sec:results}. 
\end{remark}
\section{Reduced-order model}
\label{sec:rom}
In this section, we describe the \ac{rb} methodology adopted in this work. This data-driven, projection-based \ac{rom} consists of two distinct phases:
\begin{itemize}
    \item A computationally intensive offline phase, during which the following steps are performed:
    \begin{enumerate}
      \item a reduced subspace is computed from a dictionary of \ac{hf} solution snapshots;
      \item a hyper-reduction scheme is implemented to approximate the full-order \ac{lhs} and \ac{rhs}; and
      \item the Petrov-Galerkin projection of the \ac{fom} equations \eqref{eq:time weak form} and \eqref{eq:frequency weak form} is computed.
    \end{enumerate}
    \item A computationally efficient online phase, where the reduced approximation is rapidly evaluated for any given parameter $\bm{\mu}$.
\end{itemize}
Part (1) of the offline phase is discussed both for the frequency domain and for the time domain. The remaining steps are discussed mainly for the time domain, as the frequency can be seen as a corollary of the former.

\subsection{Subspace generation: frequency domain}
\label{subs:subspace generation frequency domain}
Let $\mathcal{P}_{\texttt{OFF}} \subset \mathcal{P}$ be a set of $N_{\mu}$ sampled parameters. The sampling strategy should adequately cover the parameter space; see \cite{quarteroni2015reduced} for further discussion. To construct the reduced subspace we employ a \ac{tpod} \cite{Volkwein2012} of \ac{hf} snapshots. These are defined as:
\begin{equation}
    \label{eq:frequency snapshots matrix}
    \begin{split}
      \bm{\Phi}_h &=
    \begin{pmatrix}
      \bm{\phi}_h^{\bm{\mu}_1} & \hdots & \bm{\phi}_h^{\bm{\mu}_{N_{\mu}}}
    \end{pmatrix} \in \mathbb{C}^{N^{\phi}_h \times N_{\mu}}, \\
    \bm{\mathcal{K}}_h &=
    \begin{pmatrix}
      \bm{\kappa}_h^{\bm{\mu}_1} & \hdots & \bm{\kappa}_h^{\bm{\mu}_{N_{\mu}}}
    \end{pmatrix} \in \mathbb{C}^{N^{\kappa}_h \times N_{\mu}}, \\
    \bm{\mathcal{E}}_h &=
    \begin{pmatrix}
      \bm{\eta}_h^{\bm{\mu}_1} & \hdots & \bm{\eta}_h^{\bm{\mu}_{N_{\mu}}}
    \end{pmatrix} \in \mathbb{C}^{N^{\eta}_h \times N_{\mu}},
    \end{split}
\end{equation}
whose columns correspond to the \ac{hf} solutions of Eq.~\eqref{eq:frequency algebraic form} for a set of parameters in $\mathcal{P}_{\texttt{OFF}}$. The snapshot matrices are then individually decomposed via \ac{svd}. Taking $\bm{\Phi}_h$ as an example, we have the following decomposition:
\begin{equation*}
    \bm{\Phi}_h = \bm{U}_h\bm{S}_h\bm{V}_h^* , \qquad  \bm{U}_h \in \mathbb{C}^{N^{\phi}_h \times R}, \quad \bm{S}_h \in \R^{R \times R}, \quad \bm{V}_h^* \in \mathbb{C}^{R \times N_{\mu}},
\end{equation*}
where $R \leq \min\{N^{\phi}_h, N_{\mu}\}$ is the rank of $\bm{\Phi}_h$, and $(\cdot)^*$ denotes the Hermitian (conjugate) transpose. Here, $\bm{U}_h$ and $\bm{V}_h$ are unitary matrices of left and right singular vectors, and $\bm{S}_h$ is a real, diagonal matrix of sorted singular values. The \ac{rb} matrix $\bm{\Pi}_h^{\phi}$ for the potential field is formed by selecting the first $n_h^{\phi}$ columns of $\bm{U}_h$, and similarly for $\bm{\Pi}_h^{\kappa}$ and $\bm{\Pi}_h^{\eta}$:
\begin{equation}
  \label{eq:frequency rb matrices}
    \bm{\Pi}_h^{\phi} \in \mathbb{C}^{N^{\phi}_h \times n_h^{\phi}}, \qquad
    \bm{\Pi}_h^{\kappa} \in \mathbb{C}^{N^{\kappa}_h \times n_h^{\kappa}}, \qquad
    \bm{\Pi}_h^{\eta} \in \mathbb{C}^{N^{\eta}_h \times n_h^{\eta}}.
\end{equation}
The variables $n_h^{\phi}, n_h^{\kappa},$ and $n_h^{\eta}$ indicate the dimension of the subspaces, and are usually adaptively chosen to meet a prescribed error tolerance $\varepsilon$, for e.g. using the energy selection criterion \cite{quarteroni2015reduced}:
\begin{equation}
    \label{eq: energy criterion}
    n_h^{\phi} = \arg\min\limits_{m = 1,\hdots,R} \left( 1 - \sum\limits_{i=1}^m \bm{S}_h[i,i]^2 / \sum\limits_{i=1}^{R} \bm{S}_h[i,i]^2 \leq \varepsilon^2 \right).
\end{equation}
By definition of \ac{svd}, the columns of the bases \eqref{eq:frequency rb matrices} are orthonormal with respect to the Euclidean inner product. However, it is more appropriate to consider an inner product that reflects the underlying function space structure. For this reason, we enforce orthogonality of the bases with respect to the inner product defined by \eqref{eq:inner product} -- or equivalently with respect to the norm matrix \eqref{eq:norm matrix}. Given that $\bm{X}_h$ is block-diagonal, this is equivalent to requiring the columns of $\bm{\Pi}_h^{\phi}$ to be orthogonal with respect to $\bm{X}_h^{\phi}$, and similarly for the other bases. This procedure is described in depth in \cite{quarteroni2015reduced}, and is recalled for completeness in Algorithm~\ref{alg: tpod} -- once again for the case of the potential field only.
\begin{algorithm}
    \caption{\texttt{TPOD}: Construct the $\bm{X}_h^{\phi}$-orthogonal spatial basis $\bm{\Pi}_h^{\phi} \in \mathbb{F}^{N^{\phi}_h \times n_h^{\phi}}$ from the matrix of snapshots $\bm{\Phi}_h \in \mathbb{F}^{N^{\phi}_h \times N_{\mu}}$, given a prescribed accuracy $\varepsilon$ and the norm matrix $\bm{X}_h^{\phi} \in \R^{N^{\phi}_h \times N^{\phi}_h}$, where $\mathbb{F} \doteq \R$ in time domain and $\mathbb{F} \doteq \mathbb{C}$ in frequency domain.}
    \begin{algorithmic}[1]
        \Function{\texttt{TPOD}}{$\bm{\Phi}_h, \bm{X}_h^{\phi}, \varepsilon $}
        \State Cholesky factorization: $\bm{H}_h^T\bm{H}_h = \texttt{Cholesky}\left(\bm{X}_h^{\phi}\right)$
        \State Spatial rescaling: $\widecheck{\bm{\Phi}}_h = \bm{H}_h\bm{\Phi}_h$
        \State Spatial reduction: $\widecheck{\bm{\Pi}}_h^{\phi}\widecheck{\bm{S}}_h\widecheck{\bm{v}}_h^* = \texttt{RSVD}(\widecheck{\bm{\Phi}}_h,\varepsilon)$
        \State Spatial inverse rescaling: $\bm{\Pi}_h^{\phi} = \bm{H}_h^{-1} \widecheck{\bm{\Pi}}_h^{\phi}$
        \State Return $\bm{\Pi}_h^{\phi}$
        \EndFunction
    \end{algorithmic}
    \label{alg: tpod}
\end{algorithm}
The function \texttt{RSVD} refers to the randomised \ac{svd} described in \cite{halko2010findingstructurerandomnessprobabilistic}, which discards the final $R - n_h^{\phi}$ modes of $\bm{\Phi}_h$ based on the energy criterion~\eqref{eq: energy criterion}. The procedure satisfies the following accuracy estimate:
\begin{equation}
  \label{eq: offline accuracy}
  \sum\limits_{k=1}^{N_{\mu}}\|\bm{\phi}_h^{\bm{\mu}_k} - \bm{\Pi}_h^{\phi}\left(\bm{\Pi}_h^{\phi}\right)^*\bm{X}_h^{\phi}\bm{\phi}_h^{\bm{\mu}_k}\|^2_{\bm{X}_h^{\phi}} \leq \varepsilon^2 \sum\limits_{k=1}^{N_{\mu}} \|\bm{\phi}_h^{\bm{\mu}_k}\|^2_{\bm{X}_h^{\phi}} \equiv \varepsilon^2 \|\left(\bm{X}_h^{\phi}\right)^{1/2}\bm{\Phi}_h\|^2_F.
\end{equation}
Once the \ac{rb} is constructed, the goal is to approximate an \ac{hf} solution with a reduced approximation of the form:
\begin{equation}
  \label{eq:rom approximation}
  \bm{\phi}_h^{\bm{\mu}} \approx \bm{\Pi}_h^{\phi} \widehat{\bm{\phi}}_h^{\bm{\mu}}, \qquad
  \bm{\kappa}_h^{\bm{\mu}} \approx \bm{\Pi}_h^{\kappa} \widehat{\bm{\kappa}}_h^{\bm{\mu}}, \qquad
  \bm{\eta}_h^{\bm{\mu}} \approx \bm{\Pi}_h^{\eta} \widehat{\bm{\eta}}_h^{\bm{\mu}},
\end{equation}
where $\widehat{\bm{\phi}}_h^{\bm{\mu}} \in \mathbb{C}^{n_h^{\phi}}, \widehat{\bm{\kappa}}_h^{\bm{\mu}} \in \mathbb{C}^{n_h^{\kappa}}, \widehat{\bm{\eta}}_h^{\bm{\mu}} \in \mathbb{C}^{n_h^{\eta}}$ are the reduced coefficients associated with the full-order variables $\bm{\phi}_h^{\bm{\mu}} , \bm{\kappa}_h^{\bm{\mu}}$ and $\bm{\eta}_h^{\bm{\mu}}$. More compactly, we can write the reduced approximation as
\begin{equation}
  \label{eq:rom approximation compact}
  \bm{x}_h^{\bm{\mu}} \approx \bm{\Pi}_h \widehat{\bm{x}}_h^{\bm{\mu}}, \qquad
  \bm{\Pi}_h \doteq 
  \begin{pmatrix}
    \bm{\Pi}_h^{\phi} & \bm{0} & \bm{0} \\
    \bm{0} & \bm{\Pi}_h^{\kappa} & \bm{0} \\
    \bm{0} & \bm{0} & \bm{\Pi}_h^{\eta}
  \end{pmatrix}
  \in \mathbb{C}^{N_h \times n_h}, \qquad
  \widehat{\bm{x}}_h^{\bm{\mu}} \doteq
  \begin{pmatrix}
    \widehat{\bm{\phi}}_h^{\bm{\mu}}\\
    \widehat{\bm{\kappa}}_h^{\bm{\mu}}\\
    \widehat{\bm{\eta}}_h^{\bm{\mu}}
  \end{pmatrix}
  \in \mathbb{C}^{n_h},
\end{equation}
where $n_h \doteq n_h^{\phi} + n_h^{\kappa} + n_h^{\eta}$ is the total dimension of the reduced subspace. \\
The efficiency of the \acp{rom} discussed here is a consequence of the fact that the dimension of the reduced subspace $n_h$ is usually much smaller than the \ac{fom} dimension $N_h$: as we show in Subsection~\ref{subs:galerkin projection}, the overall complexity of \acp{rom} scales with the reduced dimensions, rather than their full counterparts. This is possible because the manifold of parameterised \ac{hf} solutions is often low-dimensional, and can thus be well-approximated by a low-dimensional subspace; this is not always the case, however, for problems exhibiting a slow decay of the Kolmogorov $N$-width of the solution manifold \cite{buffa2012priori}.

\subsection{Subspace generation: time domain}
\label{subs:subspace generation time domain}
To construct the reduced subspace we employ the \ac{strb} method \cite{doi:10.1137/22M1509114,choi2021space,kim2021efficient,yano2014space2,MUELLER2024115767}, which extends the more common \ac{tpod}-based method to transient problems. This method proposes to construct space-time basis as the Kronecker product of a $\bm{X}_h^{\phi}$-orthogonal spatial basis and an $\ell^2$-orthogonal temporal one. In the literature, this procedure is often implemented either with the \ac{sthosvd} \cite{carlberg2017galerkin}, or with a Tucker decomposition \cite{hackbusch2014numerical,hackbusch2012tensor,tucker1966some,MUELLER2026116790} of the snapshot tensors
\begin{align}
    \label{eq:time snapshots matrix}
    \bm{\Phi}_{h,\delta} &=
    \begin{pmatrix}
      \bm{\phi}_{h,\delta}^{\bm{\mu}_1} & \hdots & \bm{\phi}_{h,\delta}^{\bm{\mu}_{N_{\mu}}}
    \end{pmatrix} \in \R^{N^{\phi}_h \times N_{\delta} \times N_{\mu}}, \\
    \bm{\mathcal{K}}_{h,\delta} &=
    \begin{pmatrix}
      \bm{\kappa}_{h,\delta}^{\bm{\mu}_1} & \hdots & \bm{\kappa}_{h,\delta}^{\bm{\mu}_{N_{\mu}}}
    \end{pmatrix} \in \R^{N^{\kappa}_h \times N_{\delta} \times N_{\mu}}, \\
    \bm{\mathcal{E}}_{h,\delta} &=
    \begin{pmatrix}
      \bm{\eta}_{h,\delta}^{\bm{\mu}_1} & \hdots & \bm{\eta}_{h,\delta}^{\bm{\mu}_{N_{\mu}}}
    \end{pmatrix} \in \R^{N^{\eta}_h \times N_{\delta} \times N_{\mu}}.
\end{align}
These tensors are computed by solving \eqref{eq:space-time algebraic form} for each parameter in $\mathcal{P}_{\texttt{OFF}}$. In this work we compute the space-time basis with the Tucker decomposition approach, as described in Algorithm~\ref{alg: strb} for the potential field only, and is repeated for the other variables.
\begin{algorithm}
    \caption{\texttt{ST-RB}: Given a tensor of space-time snapshots $\bm{\Phi}_{h,\delta} \in \R^{N^{\phi}_h \times N_{\delta} \times N_{\mu}}$, a prescribed accuracy $\varepsilon$, a norm matrix $\bm{X}_h^{\phi} \in \R^{N^{\phi}_h \times N^{\phi}_h}$, build the space-time operator $\bm{\Pi}^{\phi}_{h\delta} \in \R^{N^{\phi}_{h\delta} \times n^{\phi}_{h\delta}}$ that is $\bm{X}_h^{\phi}$-orthogonal in space, and $\ell^2$-orthogonal in time.}
    \begin{algorithmic}[1]
        \Function{\texttt{ST-RB}}{$\bm{\Phi}_{h,\delta}, \bm{X}_h^{\phi}, \text{$\varepsilon$}$}
		    \State Mode-1 reshape: $\bm{\Phi}_h = \text{\myfont{reshape}}(\bm{\Phi}_{h,\delta},N^{\phi}_h, N_{\delta} N_{\mu})$ \Comment{$\bm{\Phi}_h \in \R^{N^{\phi}_h \times N_{\delta} N_{\mu}}$}
        \State Spatial reduction: $\bm{\Pi}^{\phi}_h =\texttt{TPOD}\left(\bm{\Phi}_h, \bm{X}_h^{\phi}, \varepsilon\right)$ \Comment{$\bm{\Pi}^{\phi}_h \in \R^{N^{\phi}_h \times n_h^{\phi}}$}
		    \State Mode-2 reshape: $\widecheck{\bm{\Phi}}_{\delta} = \text{\myfont{reshape}}(\widecheck{\bm{S}}_h\widecheck{\bm{v}}_h^T,N_{\delta}, n_h^{\phi} N_{\mu})$ \Comment{$\widecheck{\bm{\Phi}}_{\delta} \in \R^{N_{\delta} \times n_h^{\phi} N_{\mu}}$}
        \State Temporal reduction: $\bm{\Pi}^{\phi}_{\delta} = \texttt{TPOD}(\widecheck{\bm{\Phi}}_{\delta},\bm{I}_{\delta},\text{$\varepsilon$})$ \Comment{$\bm{\Pi}^{\phi}_{\delta} \in \R^{N_{\delta} \times n_{\delta}}$}
		    \State Return $\bm{\Pi}^{\phi}_{h\delta} = \bm{\Pi}^{\phi}_h \otimes \bm{\Pi}^{\phi}_{\delta}$ \Comment{$\bm{\Pi}^{\phi}_{h\delta} \in \R^{N^{\phi}_{h\delta} \times n^{\phi}_{h\delta}}$, $n^{\phi}_{h\delta} \doteq n^{\phi}_h n^{\phi}_{\delta}$}
        \EndFunction
    \end{algorithmic}
    \label{alg: strb}
\end{algorithm}
We remark that the term $\widecheck{\bm{S}}_h\widecheck{\bm{v}}_h^T$ appearing at line $4$ is the remainder -- i.e. the discarded portion -- of the spatial \texttt{RSVD}, and is reshaped into a matrix of temporal coefficients. Also, when calling the temporal compression at line $5$, we introduce the $N_{\delta} \times N_{\delta}$ identity matrix $\bm{I}_{\delta}$ -- which represents the $\ell^2$-orthogonal temporal basis. As discussed in \cite{MUELLER2024115767}, the procedure satisfies the following accuracy estimate:
\begin{equation}
    \label{eq: time offline accuracy}
    \sum\limits_{k=1}^{N_{\mu}}\|\bm{\phi}_{h\delta}^{\bm{\mu}_k} - \bm{\Pi}_{h\delta}^{\phi}\left(\bm{\Pi}_{h\delta}^{\phi}\right)^T\bm{X}_{h\delta}^{\phi}\bm{\phi}_{h\delta}^{\bm{\mu}_k}\|^2_{\bm{X}_{h\delta}^{\phi}} \leq \varepsilon^2 \left(\|\left(\bm{X}_{h\delta}^{\phi}\right)^{1/2}\bm{\Phi}_h\|^2_F + \|\widecheck{\bm{\Phi}}_{\delta}\|^2_F\right),
\end{equation}
where
\begin{equation}
  \label{eq:space-time norm potential}
  \bm{X}_{h\delta}^{\phi} \doteq \bm{X}_h^{\phi} \otimes \bm{I}_{\delta} \in \R^{N^{\phi}_{h\delta} \times N^{\phi}_{h\delta}}
\end{equation}
is the norm matrix representing the energy product for the space-time potential field. We also remark that this quantity is never once assembled in practice, and is only used for theoretical purposes. Ultimately, the resulting \ac{rb} matrices constructed via \ac{strb} are:
\begin{equation}
  \label{eq:time rb matrices}
    \bm{\Pi}_{h\delta}^{\phi} \in \R^{N^{\phi}_{h\delta} \times n_{h\delta}^{\phi}}, \qquad
    \bm{\Pi}_{h\delta}^{\kappa} \in \R^{N^{\kappa}_{h\delta} \times n_{h\delta}^{\kappa}}, \qquad
    \bm{\Pi}_{h\delta}^{\eta} \in \R^{N^{\eta}_{h\delta} \times n_{h\delta}^{\eta}}.
\end{equation}
Once more, we can write the reduced approximation in a compact form:
\begin{equation}
  \label{eq:time rom approximation compact}
  \bm{x}_{h\delta}^{\bm{\mu}} \approx \bm{\Pi}_{h\delta} \widehat{\bm{x}}_{h\delta}^{\bm{\mu}}, \qquad 
  \bm{\Pi}_{h\delta} \doteq 
  \begin{pmatrix}
    \bm{\Pi}_{h\delta}^{\phi} & \bm{0} & \bm{0} \\
    \bm{0} & \bm{\Pi}_{h\delta}^{\kappa} & \bm{0} \\
    \bm{0} & \bm{0} & \bm{\Pi}_{h\delta}^{\eta}
  \end{pmatrix}
  \in \R^{N_{h\delta} \times n_{h\delta}}, \qquad
  \widehat{\bm{x}}_{h\delta}^{\bm{\mu}} \doteq 
  \begin{pmatrix}
    \widehat{\bm{\phi}}_{h\delta}^{\bm{\mu}}\\
    \widehat{\bm{\kappa}}_{h\delta}^{\bm{\mu}}\\
    \widehat{\bm{\eta}}_{h\delta}^{\bm{\mu}}
  \end{pmatrix}
  \in \R^{n_{h\delta}},
\end{equation}
where $n_{h\delta} \doteq n_{h\delta}^{\phi} + n_{h\delta}^{\kappa} + n_{h\delta}^{\eta}$ is the total dimension of the reduced subspace.

\subsection{Hyper-reduction}
\label{subs:hyper-reduction}
The need for hyper-reduction arises from the fact that the \ac{fom} equations feature, in general, parameter-dependent terms affecting the \ac{lhs} and \ac{rhs}. This necessarily implies that these quantities must be assembled during the online phase, which would contradict the \ac{rom}'s goal of reducing the online computational cost. Hyper-reduction techniques typically aim to approximate the \ac{lhs} (resp. \ac{rhs}) by a linear combination of a handful of $\bm{\mu}$-independent basis matrices (resp. vectors), which can be pre-computed during the offline phase. The coefficients of these combinations, which encode the parameter dependence, and are very small in size, are cheaply computed during the online phase. More formally, we seek an affine decomposition of the form:
\begin{equation}
  \begin{alignedat}{3}
    \label{eq:affine decomposition}
      \bm{K}_{h\delta}^{\bm{\mu}} &\approx \sum_{i=1}^{n_{h\delta}^K} \bm{K}_{h\delta,i} \theta_i^{\bm{\mu}} , &&\qquad \bm{K}_{h\delta,i} \in \R^{N_{h\delta} \times N_{h\delta}}, && \qquad \theta_i^{\bm{\mu}} \in \R, \\
      \bm{f}_{h\delta}^{\bm{\mu}} &\approx \sum_{j=1}^{n_{h\delta}^f} \bm{f}_{h\delta,j} \theta_j^{\bm{\mu}}, && \qquad \bm{f}_{h\delta,j} \in \R^{N_{h\delta}}, && \qquad \theta_j^{\bm{\mu}} \in \R.
  \end{alignedat}
\end{equation}
A similar decomposition is sought in frequency domain:
\begin{equation}
  \begin{alignedat}{3}
  \label{eq:affine decomposition frequency}
    \bm{K}_h^{\bm{\mu}} &\approx \sum_{i=1}^{n_h^K} \bm{K}_{h,i} \theta_i^{\bm{\mu}} , &&\qquad \bm{K}_{h,i} \in \R^{N_h \times N_h}, && \qquad \theta_i^{\bm{\mu}} \in \R, \\
    \bm{f}_h^{\bm{\mu}} &\approx \sum_{j=1}^{n_h^f} \bm{f}_{h,j} \theta_j^{\bm{\mu}}, && \qquad \bm{f}_{h,j} \in \R^{N_h}, && \qquad \theta_j^{\bm{\mu}} \in \R.
  \end{alignedat}
\end{equation}
Similarly to the \ac{rb} discussed in Subsections \ref{subs:subspace generation frequency domain}--\ref{subs:subspace generation time domain}, the number of terms in the affine decomposition, $n_{h\delta}^K$ and $n_{h\delta}^f$ (resp. $n_h^K$ and $n_h^f$), should be small enough to ensure efficiency. In this work, we employ the \ac{deim} for \ac{rhs} and \ac{mdeim} for \ac{lhs}, arguably the most popular amongst \ac{eim}-based procedures. We refer to \cite{chaturantabut2010nonlinear,NEGRI2015431} for a detailed description of the methods, and to \cite{MUELLER2024115767} for a generalisation of these techniques for time-dependent problems. For the latter, for reasons that will be clarified in the next subsection, we also recall that the affine terms admit a similar space-time decomposition to that of the \ac{strb} bases produced by Algorithm~\ref{alg: strb}:
\begin{equation}
  \label{eq:affine terms time}
  \bm{K}_{h\delta,i} = \bm{K}_{h,i_h} \otimes \bm{K}_{\delta,i_{\delta}}, \quad
  i \doteq i_h + n^K_{h\delta}(i_{\delta} - 1); \qquad
  \bm{f}_{h\delta,j} = \bm{f}_{h,j_h} \otimes \bm{f}_{\delta,j_{\delta}}, \quad 
  j \doteq j_h + n^f_{h\delta}(j_{\delta} - 1).
\end{equation}
The quantities $\bm{K}_{h,i_h} \in \R^{N_h \times N_h}$ and $\bm{f}_{h,j_h} \in \R^{N_h}$ can be interpreted as spatial affine terms, while $\bm{K}_{\delta,i_{\delta}} \in \R^{N_{\delta} \times N_{\delta}}$ and $\bm{f}_{\delta,j_{\delta}} \in \R^{N_{\delta}}$ are their temporal counterparts. The indices $i_h, j_h$ and $i_{\delta}, j_{\delta}$ are the spatial and temporal indices of the affine terms, respectively. As explained in \cite{MUELLER2024115767}, the \ac{mdeim} approximation of our time-dependent \ac{lhs} is computed from the nonzero values of the sparse matrix blocks forming $\bm{K}_{h\delta}^{\bm{\mu}}$. The outputs of the decomposition are a pair of matrices denoted by $\bm{k}_{\texttt{nz}} \in \R^{N_{\texttt{nz}} \times n^K_h}$ and $\bm{k}_{\delta} \in \R^{N_{\delta} \times n^K_{\delta}}$, with $N_{\texttt{nz}}$ denoting the number of nonzero (spatial) entries. Then, the terms 
\begin{equation}
  \label{eq: time LHS terms}
  \{\bm{K}_{h,i_h}\}_{i_h=1}^{n_h^K}, \quad \{\bm{K}_{\delta,i_{\delta}}\}_{i_{\delta}=1}^{n_{\delta}^K}
\end{equation}
appearing in Eq.~\eqref{eq:affine terms time} are obtained as 
\begin{equation}
  \bm{K}_{h,i_h} \doteq \texttt{reshape}\left(
  \begin{pmatrix}
    \bm{k}_{\texttt{nz}}
  \end{pmatrix}_{:,i_h}, N_h, N_h\right), \qquad
  \bm{K}_{\delta,i_{\delta}} \doteq  
  \begin{pmatrix}
    \bm{k}_{\delta}
  \end{pmatrix}_{:,i_{\delta}} \otimes \bm{1}^T_{N_{\delta}},
\end{equation}
where $\bm{1}_{N_{\delta}}$ is a $N_{\delta}$-dimensional vector of ones. We just underline the fact that the terms in \eqref{eq: time LHS terms} are never computed in practice, and they are only used to provide the clean formula in \eqref{eq:affine decomposition}.

\subsection{Petrov-Galerkin projection}
\label{subs:galerkin projection}

The last ingredient of the offline phase is the Petrov-Galerkin projection of the \ac{fom} equations onto the reduced subspace. In the frequency domain, this step is fairly straightforward: inserting $\Pi_h \widehat{x}_h^{\bm{\mu}} \in \mathcal{X}_h$ into the \ac{fom} equation \eqref{eq:frequency weak form}, and imposing that it hold for any basis function spanning $\Psi_h \doteq \Psi_h^{\phi} \times \Psi_h^{\kappa} \times \Psi_h^{\eta}$, a subspace which we leave unspecified for now, yields in algebraic terms
\begin{equation}
  \label{eq: frequency galerkin}
  \bm{\Psi}_h^* \left(\bm{K}_h^{\bm{\mu}} \bm{\Pi}_h \widehat{\bm{x}}_h^{\bm{\mu}} - \bm{f}_h^{\bm{\mu}}\right) = \bm{0}.
\end{equation}
Writing out the projections yields:
\begin{equation}
  \label{eq: frequency reduced system}
  \begin{pmatrix}
    \left(\bm{\Psi}_h^{\phi}\right)^*\bm{A}_h^{\bm{\mu}}\bm{\Pi}_h^{\phi} & \left(\bm{\Psi}_h^{\phi}\right)^*\bm{B}_h^{\bm{\mu}}\bm{\Pi}_h^{\kappa} & \left(\bm{\Psi}_h^{\phi}\right)^*\bm{C}_h^{\bm{\mu}}\bm{\Pi}_h^{\eta} \\
    \left(\bm{\Psi}_h^{\kappa}\right)^*\widetilde{\bm{B}}_h^{\bm{\mu}}\bm{\Pi}_h^{\phi} & \left(\bm{\Psi}_h^{\kappa}\right)^*\bm{D}_h^{\bm{\mu}}\bm{\Pi}_h^{\kappa} & \bm{0} \\
    \left(\bm{\Psi}_h^{\eta}\right)^*\widetilde{\bm{C}}_h^{\bm{\mu}}\bm{\Pi}_h^{\phi} & \bm{0} & \left(\bm{\Psi}_h^{\eta}\right)^*\bm{E}_h^{\bm{\mu}}\bm{\Pi}_h^{\eta}
  \end{pmatrix}
  \begin{pmatrix}
    \widehat{\bm{\phi}}_h^{\bm{\mu}}\\
    \widehat{\bm{\kappa}}_h^{\bm{\mu}}\\
    \widehat{\bm{\eta}}_h^{\bm{\mu}}
  \end{pmatrix}
  =
  \begin{pmatrix}
    \left(\bm{\Psi}_h^{\phi}\right)^*\bm{a}_h^{\bm{\mu}}\\
    \left(\bm{\Psi}_h^{\kappa}\right)^*\bm{b}_h^{\bm{\mu}}\\
    \left(\bm{\Psi}_h^{\eta}\right)^*\bm{c}_h^{\bm{\mu}}
  \end{pmatrix}
  \Longleftrightarrow
  \widehat{\bm{K}}_h^{\bm{\mu}} \widehat{\bm{x}}_h^{\bm{\mu}} = \widehat{\bm{f}}_h^{\bm{\mu}},
\end{equation}
where $\widehat{\bm{K}}_h^{\bm{\mu}} \in \mathbb{C}^{n_h \times n_h}$ and $\widehat{\bm{f}}_h^{\bm{\mu}} \in \mathbb{C}^{n_h}$ are the reduced \ac{lhs} and \ac{rhs}, respectively. The reduced system is then solved for the reduced coefficients $\widehat{\bm{x}}_h^{\bm{\mu}}$, which are used to reconstruct the full-order solution via \eqref{eq:rom approximation}. This is the essence of projection-based \acp{rom}, though in practice we must also account for the affine terms resulting from hyper-reduction. Inserting the decompositions \eqref{eq:affine decomposition} into \eqref{eq: frequency galerkin} yields the following \emph{hyper-reduced} system:
\begin{equation}
  \small
  \label{eq: frequency hyper-reduced system}
  \begin{pmatrix}
    \sum\limits_i\theta^{A,\bm{\mu}}_i\left(\bm{\Psi}_h^{\phi}\right)^*\bm{A}_{h,i}^{\bm{\mu}}\bm{\Pi}_h^{\phi} & \sum\limits_i\theta^{B,\bm{\mu}}_i\left(\bm{\Psi}_h^{\phi}\right)^*\bm{B}_{h,i}^{\bm{\mu}}\bm{\Pi}_h^{\kappa} & \sum\limits_i\theta^{C,\bm{\mu}}_i\left(\bm{\Psi}_h^{\phi}\right)^*\bm{C}_{h,i}^{\bm{\mu}}\bm{\Pi}_h^{\eta} \\
    \sum\limits_i\theta^{\widetilde{B},\bm{\mu}}_i\left(\bm{\Psi}_h^{\kappa}\right)^*\widetilde{\bm{B}}_{h,i}^{\bm{\mu}}\bm{\Pi}_h^{\phi} & \sum\limits_i\theta^{D,\bm{\mu}}_i\left(\bm{\Psi}_h^{\kappa}\right)^*\bm{D}_{h,i}^{\bm{\mu}}\bm{\Pi}_h^{\kappa} & \bm{0} \\
    \sum\limits_i\theta^{\widetilde{C},\bm{\mu}}_i\left(\bm{\Psi}_h^{\eta}\right)^*\widetilde{\bm{C}}_{h,i}^{\bm{\mu}}\bm{\Pi}_h^{\phi} & \bm{0} & \sum\limits_i\theta^{E,\bm{\mu}}_i\left(\bm{\Psi}_h^{\eta}\right)^*\bm{E}_{h,i}^{\bm{\mu}}\bm{\Pi}_h^{\eta}
  \end{pmatrix}
  \begin{pmatrix}
    \widehat{\bm{\phi}}_h^{\bm{\mu}}\\
    \widehat{\bm{\kappa}}_h^{\bm{\mu}}\\
    \widehat{\bm{\eta}}_h^{\bm{\mu}}
  \end{pmatrix}
  =
  \begin{pmatrix}
    \sum\limits_i\theta^{a,\bm{\mu}}_i\left(\bm{\Psi}_h^{\phi}\right)^*\bm{a}_{h,i}^{\bm{\mu}}\\
    \sum\limits_i\theta^{b,\bm{\mu}}_i\left(\bm{\Psi}_h^{\kappa}\right)^*\bm{b}_{h,i}^{\bm{\mu}}\\
    \sum\limits_i\theta^{c,\bm{\mu}}_i\left(\bm{\Psi}_h^{\eta}\right)^*\bm{c}_{h,i}^{\bm{\mu}}
  \end{pmatrix}.
\end{equation}
Since the affine terms are independent of $\bm{\mu}$, the corresponding reduced matrices and vectors, such as
\[
\left\{\left(\bm{\Psi}_h^{\phi}\right)^*\bm{A}_{h,i}^{\bm{\mu}}\bm{\Pi}_h^{\phi}\right\}_i,
\qquad
\text{and}
\qquad
\left\{\left(\bm{\Psi}_h^{\phi}\right)^*\bm{a}_{h,i}^{\bm{\mu}}\right\}_i,
\]
can be precomputed offline, thereby accounting for virtually the entire computational cost of the Petrov-Galerkin projection. During the online phase, only the reduced coefficients $\theta_i^{\bm{\mu}}$ need to be evaluated, which entails negligible computational cost.\\

\noindent
The derivation in time domain is considerably less straightforward. In the following, we develop a Petrov-Galerkin projection framework for second-order-in-time \acp{pde} reduced via \ac{strb}. To the best of our knowledge, this is an original contribution of this work, as existing \ac{strb} algorithms have thus far been developed exclusively for problems involving first-order time derivatives. The main difficulty lies in the fact that the \ac{strb} bases of Subsection~\ref{subs:subspace generation time domain} are built from the space-time unknowns $\bm{\phi}_{h\delta}^{\bm{\mu}}, \bm{\kappa}_{h\delta}^{\bm{\mu}}$ and $ \bm{\eta}_{h\delta}^{\bm{\mu}}$; on the other hand, the generalised-$\alpha$ method \eqref{eq: generalised alpha} evolves, alongside each unknown, an auxiliary velocity and an auxiliary acceleration field. We therefore first eliminate the auxiliary fields, so that the fully discrete operator acts on the primary unknowns only, and we then project the resulting space-time system.

For convenience, we express the hydroelastic problem in the form of a second-order \ac{ode}:
\begin{equation}
  \label{eq:model second order}
  \bm{M}(t) \ddot{\bm{x}}(t) + \bm{C}(t) \dot{\bm{x}}(t) + \bm{A}(t) \bm{x}(t) = \bm{f}(t), \qquad
  \bm{x}(0) = \bm{x}_0, \quad \dot{\bm{x}}(0) = \dot{\bm{x}}_0,
\end{equation}
with 
\begin{equation}
  \label{eq:terms second order}
  \begin{split}
    \bm{M}(t) \doteq 
  \begin{pmatrix}
    \bm{0} & \bm{0} & \bm{0} \\
    \bm{0} & \bm{0} & \bm{0} \\
    \bm{0} & \bm{0} & \bm{M}^{\eta\eta}(t)
  \end{pmatrix}&, \quad
  \bm{C}(t) \doteq
  \begin{pmatrix}
    \bm{C}^{\phi\phi}(t) & \bm{C}^{\phi\kappa}(t) & \bm{C}^{\phi\eta}(t) \\
    \bm{C}^{\kappa\phi}(t) & \bm{C}^{\kappa\kappa}(t) & \bm{0} \\
    \bm{C}^{\eta\phi}(t) & \bm{0} & \bm{0}
  \end{pmatrix}, \quad
  \bm{A}(t) \doteq
  \begin{pmatrix}
    \bm{A}^{\phi\phi}(t) & \bm{A}^{\phi\kappa}(t) & \bm{0} \\
    \bm{A}^{\kappa\phi}(t) & \bm{A}^{\kappa\kappa}(t) & \bm{0} \\
    \bm{0} & \bm{0} & \bm{A}^{\eta\eta}(t)
  \end{pmatrix},\\
  \bm{f}(t) &\doteq
  \begin{pmatrix}
    \bm{f}^{\phi}(t) & \bm{f}^{\kappa}(t) & \bm{f}^{\eta}(t)
  \end{pmatrix}^T, \qquad \quad
  \bm{x}(t) \doteq
  \begin{pmatrix}
    \bm{x}^{\phi}(t) & \bm{x}^{\kappa}(t) & \bm{x}^{\eta}(t)
  \end{pmatrix}^T.
  \end{split}
\end{equation}
The sizes of the quantities above can be easily inferred from the superindices (e.g. $\bm{A}^{\phi\phi}$ is a $N_h^{\phi} \times N_h^{\phi}$ matrix, whereas $\bm{f}^{\phi}$ is a $N_h^{\phi}$-dimensional vector). Recall from \eqref{eq: generalised alpha} that $\beta, \gamma$ are the Newmark parameters and $\delta$ is the time-step size. The generalised-$\alpha$ method enforces the residual of \eqref{eq:model second order} at the shifted instants $t_{n+\alpha_f}$ and $t_{n+\alpha_m}$,
\begin{equation}
  \label{eq:gen alpha equilibrium}
  \bm{M}_{n+\alpha_m} \ddot{\bm{x}}_{n+\alpha_m} + \bm{C}_{n+\alpha_f} \dot{\bm{x}}_{n+\alpha_f} + \bm{A}_{n+\alpha_f} \bm{x}_{n+\alpha_f} = \bm{f}_{n+\alpha_f}, \qquad n = 0, \dots, N_{\delta}-1,
\end{equation}
where $\alpha_f, \alpha_m$ are the generalised-$\alpha$ shift parameters such that 
\begin{equation}
  \label{eq: genalpha accuracy}
  \gamma = \frac{1}{2} - \alpha_m + \alpha_f, \qquad
  \beta = \frac{1}{4}\left(1 - \alpha_m + \alpha_f\right)^2,
\end{equation}
and where
\begin{equation}
  \label{eq:gen alpha averages}
  (\cdot)_{n+\alpha_f} \doteq (1-\alpha_f)(\cdot)_{n+1} + \alpha_f(\cdot)_{n}, \qquad
  (\cdot)_{n+\alpha_m} \doteq (1-\alpha_m)(\cdot)_{n+1} + \alpha_m(\cdot)_{n}.
\end{equation}

\subsubsection{Elimination of the auxiliary fields}
Collecting the velocity and acceleration into a block state vector $\bm{y}_{n} \doteq (\dot{\bm{x}}_{n}, \ddot{\bm{x}}_{n})$, we can conveniently express the update rules of the Newmark-$\beta$ scheme as a linear recurrence relation
\begin{equation}
  \label{eq:state recurrence}
  \bm{y}_{n+1} = \bm{P}\bm{y}_{n} + \bm{q}_{n+1}, \qquad
  \bm{P} \doteq \begin{pmatrix} c & d \\ g & h \end{pmatrix}, \qquad
  \bm{q}_{n+1} \doteq \begin{pmatrix} a\bm{x}_{n+1} + b\bm{x}_n \\ e\bm{x}_{n+1} + f\bm{x}_n \end{pmatrix},
\end{equation}
with the scheme-dependent scalars
\begin{equation}
  \label{eq:newmark scalars}
  \begin{aligned}
    a &\doteq \frac{\gamma}{\beta \delta}, &\quad
    b &\doteq -\frac{\gamma}{\beta \delta}, &\quad
    c &\doteq 1 - \frac{\gamma}{\beta}, &\quad
    d &\doteq \delta\left(1 - \frac{\gamma}{2\beta}\right), \\
    e &\doteq \frac{1}{\beta \delta^2}, &\quad
    f &\doteq -\frac{1}{\beta \delta^2}, &\quad
    g &\doteq -\frac{1}{\beta \delta}, &\quad
    h &\doteq 1 - \frac{1}{2\beta}.
  \end{aligned}
\end{equation}
Writing the recurrence \eqref{eq:state recurrence} from the initial state $\bm{y}_0 \doteq (\dot{\bm{x}}_0, \ddot{\bm{x}}_0)^T$ gives
\begin{equation}
  \label{eq:state unrolled}
  \bm{y}_{n+1} = \bm{P}^{n+1}\bm{y}_0 + \sum_{j=0}^{n} \bm{P}^{n-j}\bm{q}_{j+1}, \qquad n \geq 0.
\end{equation}
Reading the two rows of \eqref{eq:state unrolled} and grouping the coefficients of each $\bm{x}_j$, we introduce the history weights
\begin{equation}
  \label{eq:history weights}
  \begin{aligned}
    \chi^{v}_j &\doteq \big(\bm{P}^j\big)_{11}a + \big(\bm{P}^j\big)_{12}e, &\qquad
    \psi^{v}_j &\doteq \big(\bm{P}^j\big)_{11}b + \big(\bm{P}^j\big)_{12}f, \\
    \chi^{a}_j &\doteq \big(\bm{P}^j\big)_{21}a + \big(\bm{P}^j\big)_{22}e, &\qquad
    \psi^{a}_j &\doteq \big(\bm{P}^j\big)_{21}b + \big(\bm{P}^j\big)_{22}f,
  \end{aligned}
\end{equation}
with the conventions $\bm{P}^{0} \equiv \bm{I}$ and $\chi^{v}_j \equiv \psi^{v}_j \equiv \chi^{a}_j \equiv \psi^{a}_j \equiv 0$ for $j < 0$. Then
\begin{equation}
  \label{eq:vel acc expanded}
  \begin{aligned}
    \dot{\bm{x}}_{n+1}  &= \big(\bm{P}^{n+1}\big)_{11}\dot{\bm{x}}_0 + \big(\bm{P}^{n+1}\big)_{12}\ddot{\bm{x}}_0
      + \sum_{j=1}^{n+1}\big(\chi^{v}_{n-j+1} + \psi^{v}_{n-j}\big)\bm{x}_j + \psi^{v}_{n}\bm{x}_0, \\
    \ddot{\bm{x}}_{n+1} &= \big(\bm{P}^{n+1}\big)_{21}\dot{\bm{x}}_0 + \big(\bm{P}^{n+1}\big)_{22}\ddot{\bm{x}}_0
      + \sum_{j=1}^{n+1}\big(\chi^{a}_{n-j+1} + \psi^{a}_{n-j}\big)\bm{x}_j + \psi^{a}_{n}\bm{x}_0.
  \end{aligned}
\end{equation}
Inserting \eqref{eq:vel acc expanded}, together with its counterpart at step $n$, into the averages \eqref{eq:gen alpha averages} yields the representation we seek: the shifted velocity and acceleration are affine in the primary unknown and in the initial data,
\begin{equation}
  \label{eq:shifted vel acc}
  \dot{\bm{x}}_{n+\alpha_f}  = \sum_{j=1}^{n+1} v_{n,j}\bm{x}_j + v^{0}_{n}\bm{x}_0 + v^{1}_{n}\dot{\bm{x}}_0 + v^{2}_{n}\ddot{\bm{x}}_0, \qquad
  \ddot{\bm{x}}_{n+\alpha_m} = \sum_{j=1}^{n+1} w_{n,j}\bm{x}_j + w^{0}_{n}\bm{x}_0 + w^{1}_{n}\dot{\bm{x}}_0 + w^{2}_{n}\ddot{\bm{x}}_0,
\end{equation}
whose coefficients, setting $\zeta^{v}_{n,j} \doteq \chi^{v}_{n-j+1} + \psi^{v}_{n-j}$ and $\zeta^{a}_{n,j} \doteq \chi^{a}_{n-j+1} + \psi^{a}_{n-j}$, read
\begin{equation}
  \label{eq:shifted coeffs}
  \begin{aligned}
    v_{n,j} &= (1-\alpha_f)\zeta^{v}_{n,j} + \alpha_f\zeta^{v}_{n-1,j}, &\qquad
    v^{0}_{n} &= (1-\alpha_f)\psi^{v}_{n} + \alpha_f\psi^{v}_{n-1}, \\
    v^{1}_{n} &= (1-\alpha_f)\big(\bm{P}^{n+1}\big)_{11} + \alpha_f\big(\bm{P}^{n}\big)_{11}, &\qquad
    v^{2}_{n} &= (1-\alpha_f)\big(\bm{P}^{n+1}\big)_{12} + \alpha_f\big(\bm{P}^{n}\big)_{12}, \\[2pt]
    w_{n,j} &= (1-\alpha_m)\zeta^{a}_{n,j} + \alpha_m\zeta^{a}_{n-1,j}, &\qquad
    w^{0}_{n} &= (1-\alpha_m)\psi^{a}_{n} + \alpha_m\psi^{a}_{n-1}, \\
    w^{1}_{n} &= (1-\alpha_m)\big(\bm{P}^{n+1}\big)_{21} + \alpha_m\big(\bm{P}^{n}\big)_{21}, &\qquad
    w^{2}_{n} &= (1-\alpha_m)\big(\bm{P}^{n+1}\big)_{22} + \alpha_m\big(\bm{P}^{n}\big)_{22}.
  \end{aligned}
\end{equation}
Using the convention that all terms carrying a subscript $n-1$ vanish at $n = 0$, the coefficients in \eqref{eq:shifted coeffs} are well-defined for every $0 \leq j \leq n+1$, with $n \geq 0$.

\subsubsection{The space-time full-order operator}

Substituting \eqref{eq:shifted vel acc} into the equilibrium equation \eqref{eq:gen alpha equilibrium}, and collecting the primary unknowns on the left and the (known) initial data on the right, the $n$-th step of the generalised-$\alpha$ scheme becomes an equation in the primary unknowns alone,
\begin{equation}
  \label{eq:step system}
  \begin{split}
    \sum_{j=1}^{n+1}\big(w_{n,j}\bm{M}_{n+\alpha_m} + v_{n,j}\bm{C}_{n+\alpha_f}\big)\bm{x}_j
    &+ (1-\alpha_f)\bm{A}_{n+\alpha_f}\bm{x}_{n+1} + \alpha_f\bm{A}_{n+\alpha_f}\bm{x}_n
    \\ &= 
    \bm{f}_{n+\alpha_f} - \sum_{i=0}^{2}\big(w^{i}_{n}\bm{M}_{n+\alpha_m} + v^{i}_{n}\bm{C}_{n+\alpha_f}\big)\bm{d}_0^i,
  \end{split}
\end{equation}
with $(\bm{d}_0^0,\bm{d}_0^1,\bm{d}_0^2) \doteq (\bm{x}_0,\dot{\bm{x}}_0,\ddot{\bm{x}}_0)$. Stacking \eqref{eq:step system} for $n = 0, \dots, N_{\delta}-1$ into a space-time expression produces a block lower-triangular system, which expresses exactly Eq.~\eqref{eq:space-time algebraic form}. Reading this system blockwise in $(\bm{\phi}_{h\delta}^{\bm{\mu}}, \bm{\kappa}_{h\delta}^{\bm{\mu}}, \bm{\eta}_{h\delta}^{\bm{\mu}})$ -- that is, we group by variable, and stack in time -- $\bm{K}_{h\delta}^{\bm{\mu}}$ can be shown to assume the same block structure as in frequency domain:
\begin{equation}
  \begin{pmatrix}
    \label{eq: space-time block form}
    \bm{A}_{h\delta}^{\bm{\mu}} & \bm{B}_{h\delta}^{\bm{\mu}} & \bm{C}_{h\delta}^{\bm{\mu}} \\
    \widetilde{\bm{B}}_{h\delta}^{\bm{\mu}} & \bm{D}_{h\delta}^{\bm{\mu}} & \bm{0} \\
    \widetilde{\bm{C}}_{h\delta}^{\bm{\mu}} & \bm{0} & \bm{E}_{h\delta}^{\bm{\mu}}
  \end{pmatrix}
  \begin{pmatrix}
    \bm{\phi}_{h\delta}^{\bm{\mu}} \\
    \bm{\kappa}_{h\delta}^{\bm{\mu}} \\
    \bm{\eta}_{h\delta}^{\bm{\mu}}
  \end{pmatrix}
  =
  \begin{pmatrix}
    \bm{a}_{h\delta}^{\bm{\mu}} \\
    \bm{b}_{h\delta}^{\bm{\mu}} \\
    \bm{c}_{h\delta}^{\bm{\mu}}
  \end{pmatrix}
  \Longleftrightarrow
  \bm{K}^{\bm{\mu}}_{h\delta}\bm{x}^{\bm{\mu}}_{h\delta} = \bm{f}^{\bm{\mu}}_{h\delta}.
\end{equation}
Each matrix block featured in \eqref{eq: space-time block form} is still block lower-triangular in time. The expression of each block can be derived from Eqs.~\eqref{eq:terms second order} and \eqref{eq:step system}; for instance, the potential-potential block reads as
\begin{equation}
  \label{eq:potential-potential}
  \big(\bm{A}_{h\delta}^{\bm{\mu}}\big)_{k,j} \doteq
  \begin{cases}
    (1-\alpha_f)\bm{A}^{\phi\phi}_{k-1+\alpha_f} + v_{k-1,k}\bm{C}^{\phi\phi}_{k-1+\alpha_f}, & j = k, \\
    \alpha_f\bm{A}^{\phi\phi}_{k-1+\alpha_f} + v_{k-1,k-1}\bm{C}^{\phi\phi}_{k-1+\alpha_f}, & j = k-1, \\
    v_{k-1,j}\bm{C}^{\phi\phi}_{k-1+\alpha_f}, & j < k-1, \\
    \bm{0}, & j > k,
  \end{cases}
  \qquad k,j = 1,\dots,N_{\delta},
\end{equation}
which follows by reading \eqref{eq:step system} with the change of variable $k \doteq n+1$, and recalling the expression of the block structures \eqref{eq:terms second order}. An entirely analogous construction yields the remaining blocks of \eqref{eq: space-time block form}. Recall that the blocks in \eqref{eq:potential-potential} are actually $\bm{\mu}$-dependent, and we have dropped the superindex denoting the parameter only for the sake of notational simplicity. Like in frequency domain, each \ac{lhs} block is hyper-reduced separately, and the same holds for the \ac{rhs}. Considering once more the potential-potential block as our primary example, running the transient \ac{mdeim} algorithm on the two contributions
\begin{equation*}
  \{\bm{A}^{\phi\phi}_{k-1+\alpha_f}\}_{k=1}^{N_{\delta}}, \quad
  \{\bm{C}^{\phi\phi}_{k-1+\alpha_f}\}_{k=1}^{N_{\delta}}
\end{equation*}
yields the following hyper-reduced approximation:
\begin{equation}
  \bm{A}_{h\delta}^{\bm{\mu}} \approx \sum_i\theta^{A,\bm{\mu}}_i \bm{A}^{\phi\phi}_{h,i_h} \otimes \left(\bm{\alpha}_{\delta} \odot \bm{A}^{\phi\phi}_{\delta,i_{\delta}}\right) + \sum_i\theta^{C,\bm{\mu}}_i \bm{C}^{\phi\phi}_{h,i_h} \otimes \left(\bm{v}_{\delta} \odot \bm{C}^{\phi\phi}_{\delta,i_{\delta}}\right).
\end{equation}
Here, $\odot$ indicates the Hadamard (element-wise) product, and $\bm{\alpha}_{\delta}, \bm{v}_{\delta} \in \R^{N_{\delta} \times N_{\delta}}$ are two matrices defined by stacking the history weights as follows:
\begin{equation*}
  \begin{pmatrix}
    1-\alpha_f & \hdots & 1-\alpha_f \\
    \alpha_f & \hdots & \alpha_f \\
    0 & \hdots & 0 \\
    \vdots & & \vdots \\
    0 & \hdots & 0
  \end{pmatrix}, \qquad
  \begin{pmatrix}
    v_{0,1} & \hdots & v_{0,1} \\
    v_{1,2} & \hdots & v_{1,2} \\
    v_{2,3} & \hdots & v_{2,3} \\
    \vdots & & \vdots \\
    v_{N_{\delta}-1,N_{\delta}} & \hdots & v_{N_{\delta}-1,N_{\delta}}
  \end{pmatrix}.
\end{equation*}
A similar argument holds for the remaining blocks of the \ac{lhs} and for each \ac{rhs} block.

\subsubsection{Reduced system}
Following an analogous procedure as in frequency domain, we may write the Petrov-Galerkin projection of the space-time \ac{fom} system \eqref{eq: space-time block form} onto the reduced subspace,
\begin{equation}
  \label{eq: time galerkin}
  \bm{\Psi}_{h\delta}^T \left(\bm{K}_{h\delta}^{\bm{\mu}} \bm{\Pi}_{h\delta} \widehat{\bm{x}}_{h\delta}^{\bm{\mu}} - \bm{f}_{h\delta}^{\bm{\mu}}\right) = \bm{0}.
\end{equation}
Once again, we replace the full-order \ac{lhs} and \ac{rhs} in \eqref{eq: time galerkin} with their hyper-reduced counterparts, and we obtain the following hyper-reduced system:
\begin{equation}
  \small
  \label{eq: time hyper-reduced system}
  \begin{pmatrix}
    \sum\limits_i\theta^{A,\bm{\mu}}_i\left(\bm{\Psi}_{h\delta}^{\phi}\right)^T\bm{A}_{h\delta,i}^{\bm{\mu}}\bm{\Pi}_{h\delta}^{\phi} & \sum\limits_i\theta^{B,\bm{\mu}}_i\left(\bm{\Psi}_{h\delta}^{\phi}\right)^T\bm{B}_{h\delta,i}^{\bm{\mu}}\bm{\Pi}_{h\delta}^{\kappa} & \sum\limits_i\theta^{C,\bm{\mu}}_i\left(\bm{\Psi}_{h\delta}^{\phi}\right)^T\bm{C}_{h\delta,i}^{\bm{\mu}}\bm{\Pi}_{h\delta}^{\eta} \\
    \sum\limits_i\theta^{\widetilde{B},\bm{\mu}}_i\left(\bm{\Psi}_{h\delta}^{\kappa}\right)^T\widetilde{\bm{B}}_{h\delta,i}^{\bm{\mu}}\bm{\Pi}_{h\delta}^{\phi} & \sum\limits_i\theta^{D,\bm{\mu}}_i\left(\bm{\Psi}_{h\delta}^{\kappa}\right)^T\bm{D}_{h\delta,i}^{\bm{\mu}}\bm{\Pi}_{h\delta}^{\kappa} & \bm{0} \\
    \sum\limits_i\theta^{\widetilde{C},\bm{\mu}}_i\left(\bm{\Psi}_{h\delta}^{\eta}\right)^T\widetilde{\bm{C}}_{h\delta,i}^{\bm{\mu}}\bm{\Pi}_{h\delta}^{\phi} & \bm{0} & \sum\limits_i\theta^{E,\bm{\mu}}_i\left(\bm{\Psi}_{h\delta}^{\eta}\right)^T\bm{E}_{h\delta,i}^{\bm{\mu}}\bm{\Pi}_{h\delta}^{\eta}
  \end{pmatrix}
  \begin{pmatrix}
    \widehat{\bm{\phi}}_{h\delta}^{\bm{\mu}}\\
    \widehat{\bm{\kappa}}_{h\delta}^{\bm{\mu}}\\
    \widehat{\bm{\eta}}_{h\delta}^{\bm{\mu}}
  \end{pmatrix}
  =
  \begin{pmatrix}
    \sum\limits_i\theta^{a,\bm{\mu}}_i\left(\bm{\Psi}_{h\delta}^{\phi}\right)^T\bm{a}_{h\delta,i}^{\bm{\mu}}\\
    \sum\limits_i\theta^{b,\bm{\mu}}_i\left(\bm{\Psi}_{h\delta}^{\kappa}\right)^T\bm{b}_{h\delta,i}^{\bm{\mu}}\\
    \sum\limits_i\theta^{c,\bm{\mu}}_i\left(\bm{\Psi}_{h\delta}^{\eta}\right)^T\bm{c}_{h\delta,i}^{\bm{\mu}}
  \end{pmatrix},
\end{equation}
which we denote in compact form as $\widehat{\bm{K}}_{h\delta}^{\bm{\mu}} \widehat{\bm{x}}_{h\delta}^{\bm{\mu}} = \widehat{\bm{f}}_{h\delta}^{\bm{\mu}}$. The Kronecker structure of both the \ac{strb} bases and the affine decompositions for \ac{lhs} and \ac{rhs} allows us to write the reduced matrices and vectors very efficiently. For instance, exploiting the mixed-product property for Kronecker products
\begin{equation*}
  (\bm{P}\otimes\bm{Q})^T(\bm{R}\otimes\bm{S})(\bm{T}\otimes\bm{U}) = (\bm{P}^T\bm{R}\bm{T})\otimes(\bm{Q}^T\bm{S}\bm{U}),
\end{equation*}
the potential-potential block in \eqref{eq: time hyper-reduced system} reads as:
\begin{equation}
  \label{eq: A block reduced kronecker}
  \begin{split}
    \sum\limits_i\theta^{A,\bm{\mu}}_i\left(\bm{\Psi}_{h\delta}^{\phi}\right)^T\bm{A}_{h\delta,i}^{\bm{\mu}}\bm{\Pi}_{h\delta}^{\phi}
    &= \sum_i\theta^{A,\bm{\mu}}_i \left(\left(\bm{\Psi}_h^{\phi}\right)^T \bm{A}^{\phi\phi}_{h,i_h} \bm{\Pi}_h^{\phi}\right) \otimes \left(\left(\bm{\Psi}_{\delta}^{\phi}\right)^T \left(\bm{\alpha}_{\delta} \odot \bm{A}^{\phi\phi}_{\delta,i_{\delta}}\right) \bm{\Pi}_{\delta}^{\phi}\right)
    \\ & + \sum_i\theta^{C,\bm{\mu}}_i \left(\left(\bm{\Psi}_h^{\phi}\right)^T \bm{C}^{\phi\phi}_{h,i_h} \bm{\Pi}_h^{\phi}\right) \otimes \left(\left(\bm{\Psi}_{\delta}^{\phi}\right)^T \left(\bm{v}_{\delta} \odot \bm{C}^{\phi\phi}_{\delta,i_{\delta}}\right) \bm{\Pi}_{\delta}^{\phi}\right)
    \\ &= \sum_i\theta^{A,\bm{\mu}}_i \left(\widehat{\bm{A}}_{h,i_h}^{\phi\phi} \otimes \widehat{\bm{A}}_{\delta,i_{\delta}}^{\phi\phi}\right) + \sum_i\theta^{C,\bm{\mu}}_i \left(\widehat{\bm{C}}_{h,i_h}^{\phi\phi} \otimes \widehat{\bm{C}}_{\delta,i_{\delta}}^{\phi\phi}\right).
  \end{split}
\end{equation}

\subsection{Well-posedness of the reduced problem}
\label{subs:well-posedness of the reduced system}
One of the most attractive properties of projection-based \acp{rom} is that their well-posedness is closely tied to that of the associated \ac{fom}. This is because the \ac{rom} is essentially obtained by applying a linear projector to an affinely-decomposed version of the \ac{fom} system, the latter being shown to be arbitrarily close to the original \ac{fom} system \cite{chaturantabut2010nonlinear,MUELLER2024115767}. By a linearity and inclusion of subspaces argument, one can often show that the Petrov-Galerkin projection does not alter well-posedness of the original \ac{fom}, whenever for the latter one can prove the Lax-Milgram theorem's assumptions of continuity and coercivity. Unfortunately, this argument does not carry over to the present setting, neither in frequency nor in time domain:
\begin{itemize}
  \item As pointed out in \cite{wegert2026discontinuous}, the frequency-domain sesquilinear form \eqref{eq:frequency bilinear form} is not coercive, but only inf-sup stable; consequently, well-posedness of its Petrov-Galerkin projection onto the reduced subspace requires a dedicated stability assumption on that subspace, rather than following automatically from well-posedness of the \ac{fom}.
  \item The \ac{strb} approach does not project the \ac{fom}'s per-step time-marching recursion \eqref{eq:time weak form} -- which is coercive, given \eqref{eq:alpha} -- but instead recasts the whole trajectory as a single space-time problem, whose associated bilinear form is, as we show in Proposition~\ref{prop:instability time}, indefinite in general: a markedly stronger obstruction than the loss of inf-sup stability affecting the frequency-domain problem.
\end{itemize}
We begin by stating a well-posedness condition for the frequency-domain problem, before returning to the time-domain problem.
\begin{proposition}
  \label{prop:stability frequency}
  Let $\bm{\Psi}_h \doteq \bm{\Pi}_h$ and assume that \eqref{eq:alpha} holds. Assume moreover that, for every $\bm{\mu} \in \mathcal{P}$ and every admissible frequency $\omega$ (see Remark \ref{rmk:1}), the Galerkin-projected problem \eqref{eq: frequency galerkin} satisfies an inf-sup condition
  \begin{equation}
    \label{eq:inf-sup reduced assumption}
    \beta_r^{\bm{\mu}} \doteq
    \inf_{x^{\bm{\mu}}_r\in \mathrm{span}(\bm{\Pi}_h)\setminus\{0\}}
    \sup_{y_r\in \mathrm{span}(\bm{\Pi}_h)\setminus\{0\}}
    \frac{|\mathcal{B}_{h,\omega}^{\bm{\mu}}(x^{\bm{\mu}}_r,y_r)|}
    {\|x^{\bm{\mu}}_r\|_{\mathcal{X}_h}\|y_r\|_{\mathcal{X}_h}} \geq \beta_{r_0} > 0.
  \end{equation}
  Then there exists $\varepsilon_0 > 0$, depending on $\beta_{r_0}$, such that the hyper-reduced problem in frequency domain \eqref{eq: frequency hyper-reduced system} is well-posed whenever the \ac{mdeim} tolerance satisfies $\varepsilon < \varepsilon_0$.
\end{proposition}
\begin{proof}
  Adopting the algebraic notation, we recall an accuracy result for the \ac{mdeim} approximation from \cite{chaturantabut2010nonlinear}:
  \begin{equation}
    \label{eq:mdeim error steady}
    \| \bm{K}_h^{\bm{\mu}} - \widetilde{\bm{K}}_h^{\bm{\mu}} \|_F \lesssim \varepsilon \|\begin{pmatrix}
    \bm{K}_h^{\bm{\mu}_1} & \hdots & \bm{K}_h^{\bm{\mu}_{N_{\mu}}}
    \end{pmatrix}\|_F,
  \end{equation}
  where $\widetilde{\bm{K}}_h^{\bm{\mu}} \in \mathbb{C}^{N_h \times N_h}$ is the affinely decomposed \ac{lhs} (see \eqref{eq:affine decomposition frequency}), $\|\cdot\|_F$ is the Frobenius norm, $\varepsilon$ is the tolerance used in the \ac{mdeim} algorithm, and $\begin{pmatrix}
  \bm{K}_h^{\bm{\mu}_1} & \hdots & \bm{K}_h^{\bm{\mu}_{N_{\mu}}}
  \end{pmatrix} \in \mathbb{C}^{N_h \times N_h \times N_{\mu}}$ is the tensor of matrices used to construct the basis for $\bm{K}_h^{\bm{\mu}}$ (we refer, e.g., to \cite{MUELLER2024115767} for more details). Note that the Frobenius norm of the snapshot matrices can be treated as a constant that can be absorbed into $\varepsilon$. In particular, we can choose $\varepsilon$ such that
  \begin{equation}
    \label{eq:lipschitz bound}
    |\widetilde{\mathcal{B}}_{h,\omega}^{\bm{\mu}}\left(x_r^{\bm{\mu}}, y_r\right) - \mathcal{B}_{h,\omega}^{\bm{\mu}}\left(x_r^{\bm{\mu}}, y_r\right)| \leq \frac{\beta_{r_0}}{2} \|x_r^{\bm{\mu}}\|_{\mathcal{X}_h}\|y_r\|_{\mathcal{X}_h},
  \end{equation}
  where $\widetilde{\mathcal{B}}_{h,\omega}^{\bm{\mu}}$ is the bilinear form associated with $\widetilde{\bm{K}}_h^{\bm{\mu}}$.
  In particular, \eqref{eq:lipschitz bound} occurs by selecting
  \begin{equation}
    \varepsilon_0 \doteq \frac{\beta_{r_0}}{2} \left(\|\bm{X}_h^{-1/2}\|^2_F \|\begin{pmatrix}
    \bm{K}_h^{\bm{\mu}_1} & \hdots & \bm{K}_h^{\bm{\mu}_{N_{\mu}}}
    \end{pmatrix}\|_F\right)^{-1},
  \end{equation}
  and any $\varepsilon < \varepsilon_0$, since the following holds:
  \begin{equation}
    \label{eq:lipschitz bound proof}
    \begin{split}
      |\widetilde{\mathcal{B}}_{h,\omega}^{\bm{\mu}}\left(x_r^{\bm{\mu}}, y_r\right) - \mathcal{B}_{h,\omega}^{\bm{\mu}}\left(x_r^{\bm{\mu}}, y_r\right)|
      &\equiv |\bm{y}_r^* \left(\widetilde{\bm{K}}_h^{\bm{\mu}} - \bm{K}_h^{\bm{\mu}}\right) \bm{x}_r^{\bm{\mu}} | \leq  \|\bm{X}_h^{-1/2} \left(\widetilde{\bm{K}}_h^{\bm{\mu}} - \bm{K}_h^{\bm{\mu}}\right) \bm{X}_h^{-1/2}\|_F \|x_r^{\bm{\mu}}\|_{\mathcal{X}_h}\|y_r\|_{\mathcal{X}_h} \\
      &\lesssim \varepsilon \|\bm{X}_h^{-1/2}\|^2_F \|\begin{pmatrix}
    \bm{K}_h^{\bm{\mu}_1} & \hdots & \bm{K}_h^{\bm{\mu}_{N_{\mu}}}
    \end{pmatrix}\|_F \|x_r^{\bm{\mu}}\|_{\mathcal{X}_h}\|y_r\|_{\mathcal{X}_h}.
    \end{split}
  \end{equation}
  We recall that $\bm{X}_h$, defined in \eqref{eq:norm matrix}, is the algebraic representation of the (discrete) inner product on $\mathcal{X}_h$, and that $(\cdot)^*$ denotes the Hermitian transpose. Eqs.~\eqref{eq:inf-sup reduced assumption} and \eqref{eq:lipschitz bound} imply the following inf-sup condition for $\widetilde{\mathcal{B}}_{h,\omega}^{\bm{\mu}}$:
  \begin{equation}
    \label{eq:inf-sup reduced}
    \begin{split}
      \inf_{x^{\bm{\mu}}_r\in \mathrm{span}(\bm{\Pi}_h)\setminus\{0\}}
      \sup_{y_r\in \mathrm{span}(\bm{\Pi}_h)\setminus\{0\}}
      \frac{|\widetilde{\mathcal{B}}_{h,\omega}^{\bm{\mu}}(x^{\bm{\mu}}_r,y_r)|}
      {\|x^{\bm{\mu}}_r\|_{\mathcal{X}_h}\|y_r\|_{\mathcal{X}_h}}
      & \geq \\
      \inf_{x^{\bm{\mu}}_r\in \mathrm{span}(\bm{\Pi}_h)\setminus\{0\}}
      \sup_{y_r\in \mathrm{span}(\bm{\Pi}_h)\setminus\{0\}}
      \left(
      \frac{|\mathcal{B}_{h,\omega}^{\bm{\mu}}(x^{\bm{\mu}}_r,y_r)|}
      {\|x^{\bm{\mu}}_r\|_{\mathcal{X}_h}\|y_r\|_{\mathcal{X}_h}}
      -
      \frac{|\widetilde{\mathcal{B}}_{h,\omega}^{\bm{\mu}}(x^{\bm{\mu}}_r,y_r) - \mathcal{B}_{h,\omega}^{\bm{\mu}}(x^{\bm{\mu}}_r,y_r)|}
      {\|x^{\bm{\mu}}_r\|_{\mathcal{X}_h}\|y_r\|_{\mathcal{X}_h}}
      \right)
      & \geq \frac{\beta_{r_0}}{2} > 0,
    \end{split}
  \end{equation}
  so that the hyper-reduced form is itself inf-sup stable on the (finite-dimensional) reduced space, which is equivalent to well-posedness of \eqref{eq: frequency hyper-reduced system}.
\end{proof}
We stress that the assumption \eqref{eq:inf-sup reduced assumption} is necessary, as it cannot be derived from the inf-sup condition for the \ac{fom}
\begin{equation}
  \label{eq:inf-sup}
  \beta_h^{\bm{\mu}} \doteq
  \inf_{x^{\bm{\mu}}_h\in \mathcal{X}_h\setminus\{0\}}
  \sup_{y_h\in \mathcal{X}_h\setminus\{0\}}
  \frac{|\mathcal{B}_{h,\omega}^{\bm{\mu}}(x^{\bm{\mu}}_h,y_h)|}
  {\|x^{\bm{\mu}}_h\|_{\mathcal{X}_h}\|y_h\|_{\mathcal{X}_h}} \geq \beta_{h_0} > 0,
\end{equation}
of this kind is established in \cite{wegert2026discontinuous} for a closely related hydroelastic problem, under assumptions on $\alpha_{\texttt{F}}$ and $\omega$ analogous to those of the proposition above; we expect an analogous result to hold for the sesquilinear form \eqref{eq:frequency bilinear form} considered here, though we do not reproduce the (lengthy) argument in this work. Indeed, unlike coercivity, an inf-sup condition does not restrict automatically to an arbitrary conforming subspace -- this is the reason why, for instance, saddle-point problems require an inf-sup condition to be satisfied on the discrete spaces.

Additionally, from the proof above, and specifically from \eqref{eq:lipschitz bound proof}, it is clear that a good practice is to actually run the \ac{mdeim} algorithm on the ``normalised'' snapshot matrices 
\begin{equation}
  \label{eq:normalised matrices}
  \begin{pmatrix}
    \bm{X}_h^{-1/2}\bm{K}_h^{\bm{\mu}_1}\bm{X}_h^{-1/2} & \hdots & \bm{X}_h^{-1/2}\bm{K}_h^{\bm{\mu}_{N_{\mu}}}\bm{X}_h^{-1/2}
  \end{pmatrix},
\end{equation}
since otherwise the value of the tolerance $\varepsilon$ is not independent of the mesh size $h$, and may potentially cause stability issues for problems defined on very fine meshes. Indeed, recalling the definition of the inner product \eqref{eq:inner product}, we have that
\begin{equation*}
  \begin{split}
    \|x_h\|^2_{\mathcal{X}_h} &\doteq \|w_h\|^2_{H^1(\Omega_{\texttt{F},h})} + \|(\beta_{\texttt{F}}g)^{1/2}v_h\|^2_{L^2(\Gamma_{\texttt{FS},h})} + \|(\ddot{\delta}d_0 + g)^{1/2}u_h\|^2_{L^2(\Gamma_{\texttt{S},h})} + \|\bm{C}_{\rho}^{1/2} : \bm{\nabla}^2 u_h\|^2_{L^2(\Gamma_{\texttt{S},h})} 
    \\ & + \|k^{1/2} \llbracket \bm{\nabla} u_h \otimes \vec{n}_{\Lambda} \rrbracket\|^2_{L^2(\Lambda_{\texttt{J}})} 
    + \|h^{-1/2} \llbracket \bm{\nabla} u_h \otimes \vec{n}_{\Lambda} \rrbracket\|^2_{L^2(\Lambda_{\texttt{S},h})} \sim h^{d-2} + h^{d-1} + d^{d-5} + h^{d-4} + h^{d-9/2},
  \end{split}
\end{equation*}
which implies that the condition number of $\bm{X}_h^{-1}$ scales with $h^{1-d}$. However, in practice, this represents more of a theoretical consideration than a practical one, since our numerical experiments always consider reasonable values of $h$, which allows us to avoid both the expensive computation of the ``normalised'' snapshot matrices \eqref{eq:normalised matrices}, as well as very low values of $\varepsilon$. \\

\noindent
One might expect an analogous result to hold in the time domain. However, if we choose $\bm{\Psi}_{h\delta} \doteq \bm{\Pi}_{h\delta}$ (i.e., we perform a Galerkin projection), the argument of Proposition \ref{prop:stability frequency} no longer applies, since the bilinear form associated with the time-domain problem is in general indefinite.
\begin{proposition}
  \label{prop:instability time}
  For $\bm{\Psi}_{h\delta} \doteq \bm{\Pi}_{h\delta}$, the bilinear form associated with the reduced problem in time domain \eqref{eq: time galerkin} is in general indefinite, for any $\bm{\mu} \in \mathcal{P}$.
\end{proposition}
\begin{proof}
  We prove the statement on the time-continuous counterpart of the space-time problem, i.e. on Eq.~\eqref{eq:model second order} with constant-in-time matrices and homogeneous initial conditions. Let us consider $\bm{\Pi}_{h\delta}$ such that any element $\bm{x}^{\bm{\mu}}_r \in \mathrm{span}(\bm{\Pi}_{h\delta})$ can be expressed as
  \begin{equation}
    \bm{x}^{\bm{\mu}}_r(t) \doteq \sin(k\pi t/T)\bm{\Pi}_h\widehat{\bm{x}}^{\bm{\mu}}_h, \quad k \geq 1.
  \end{equation}
  With a slight abuse of notation -- as we replace functions with their discrete representations -- the bilinear of the time-continuous problem, evaluated at a trial function $\bm{x}^{\bm{\mu}}_r \in \mathrm{span}(\bm{\Pi}_{h\delta})$, reads as
  \begin{equation}
    \label{eq:time bilinear form galerkin}
    \mathcal{B}_r(\bm{x}^{\bm{\mu}}_r, \bm{x}^{\bm{\mu}}_r) \doteq \int_0^T \bm{x}^{\bm{\mu}}_r(t)^T \left(\bm{M} \ddot{\bm{x}}^{\bm{\mu}}_r(t) + \bm{C} \dot{\bm{x}}^{\bm{\mu}}_r(t) + \bm{A} \bm{x}^{\bm{\mu}}_r(t)\right) \mathrm{d}t.
  \end{equation}
  Since $\bm{x}^{\bm{\mu}}_r(0) \equiv \bm{x}^{\bm{\mu}}_r(T) \equiv \bm{0}$, the damping contribution is zero, and integrating by parts the remaining contributions we obtain
  \begin{equation}
    \label{eq:indefiniteness}
    \mathcal{B}_r(\bm{x}^{\bm{\mu}}_r, \bm{x}^{\bm{\mu}}_r) = \frac{T}{2}\left((\widehat{\bm{x}}_h^{\bm{\mu}})^T \widehat{\bm{A}} \widehat{\bm{x}}^{\bm{\mu}}_h - \left(\frac{k\pi}{T}\right)^2 (\widehat{\bm{\eta}}^{\bm{\mu}}_h)^T \widehat{\bm{M}}^{\eta\eta} \widehat{\bm{\eta}}^{\bm{\mu}}_h\right), \qquad 
    \widehat{\bm{A}} \doteq \bm{\Pi}_h^T \bm{A} \bm{\Pi}_h, \quad
    \widehat{\bm{M}}^{\eta\eta} \doteq \bm{\Pi}_h^{\eta T} \bm{M}^{\eta\eta} \bm{\Pi}_h^{\eta}.
  \end{equation}
  Since $\bm{M}^{\eta\eta}$ is a mass matrix, $\widehat{\bm{M}}^{\eta\eta}$ is symmetric positive definite, and therefore the second term -- which dominates for $k$ large enough -- is negative. On the other hand, is may be that $(\widehat{\bm{x}}_h^{\bm{\mu}})^T \widehat{\bm{A}} \widehat{\bm{x}}^{\bm{\mu}}_h$ is positive and dominating the negative term, hence the form is indefinite. In the fully discrete setting, the same conclusion holds as long as the time step resolves the oscillation, i.e. for $k \ll N_{\delta}$.
\end{proof}
\noindent
This issue is not inherent to our \ac{vlfs} application, rather it is a general property of second-order transient \acp{pde}, related to the oscillatory nature of second-order time derivatives. This explains why it is not observed in other references implementing \ac{strb} \cite{doi:10.1137/22M1509114,choi2021space,kim2021efficient,yano2014space2,MUELLER2024115767}, since the applications solved therein are first-order in time (where the time derivatives are dissipative). We also note that the indefiniteness hinges entirely on the structural unknown $\bm{\eta}_h(t)$, since $\bm{M}$ acts on the system only through the structure-structure block. We emphasise that Proposition \ref{prop:instability time} does not state that the Galerkin-projected problem is ill-posed, but only that its well-posedness cannot be inferred a priori from that of the \ac{fom}. \\
\noindent
A reduced problem whose well-posedness is directly inherited from the \ac{fom} can be obtained with a \ac{lspg} projection \cite{choi2019space,carlberg2017galerkin,NEGRI2015431}, i.e. by choosing $\bm{\Psi}_{h\delta} \doteq \bm{X}_{h\delta}^{-1}\bm{K}_{h\delta}^{\bm{\mu}}\bm{\Pi}_{h\delta}$. In this case, the reduced matrix is symmetric positive definite whenever $\bm{K}_{h\delta}^{\bm{\mu}}$ is invertible and $\bm{\Pi}_{h\delta}$ is full column rank. This strategy comes at the cost of increased complexity in the computation of the reduced system: indeed, the number of affine terms in the hyper-reduction is roughly the square of the number in the Galerkin projection case. In this work, we nevertheless adopt the Galerkin projection $\bm{\Psi}_{h\delta} \doteq \bm{\Pi}_{h\delta}$, which is cheaper and preserves the Kronecker structure of the reduced operators discussed above. Although Proposition \ref{prop:instability time} prevents us from guaranteeing its well-posedness a priori, we have not observed any instability in our numerical experiments. To support this claim empirically, Section~\ref{sec:results} reports the condition numbers of the reduced matrices $\widehat{\bm{K}}_{h\delta}^{\bm{\mu}}$, which remain moderate across all tests considered (we perform an analogous analysis for the frequency-domain case).

\subsection{Error estimates of the reduced problem}
\label{subs:error estimates of the reduced system}
Regarding the error bounds, we may cite \cite{NEGRI2015431} for a general result on a posteriori estimates for hyper-reduced \acp{rom}, with extensions in \cite{MUELLER2024115767} for time-dependent problems. Focussing firstly on the frequency domain, \cite{NEGRI2015431} proves the following result:
\begin{equation}
  \label{eq:error bound frequency}
  \begin{split}
    \|\bm{x}_r^{\bm{\mu}} - \bm{x}_h^{\bm{\mu}}\|_{\bm{X}_h} 
    &\leq 
    \left(\|\bm{X}_h^{-1/2}\widetilde{\bm{K}}_h^{\bm{\mu}}\bm{X}_h^{-1/2}\|_F\right)^{-1} \|\widetilde{\bm{K}}_h^{\bm{\mu}}\bm{x}_r^{\bm{\mu}} - \widetilde{\bm{f}}_h^{\bm{\mu}}\|_{\bm{X}_h^{-1}}
    \\ & + 
    \left(\|\bm{X}_h^{-1/2}\bm{K}_h^{\bm{\mu}}\bm{X}_h^{-1/2}\|_F \right)^{-1}
    \left(\|\widetilde{\bm{f}}_h^{\bm{\mu}} - \bm{f}_h^{\bm{\mu}}\|_{\bm{X}_h^{-1}} + \|\bm{X}_h^{-1/2}\left(\widetilde{\bm{K}}_h^{\bm{\mu}} - \bm{K}_h^{\bm{\mu}}\right)\bm{X}_h^{-1/2}\|_F \|\bm{x}_r^{\bm{\mu}}\|_{\bm{X}_h}\right).
  \end{split} 
\end{equation}
The first term in \eqref{eq:error bound frequency} can be interpreted as the error due to the Galerkin projection, whereas the second term is the error due to hyper-reduction (both terms are appropriately rescaled by the singular values of the ``normalised'' \ac{lhs} matrices). If $\bm{\mu}$ is a parameter in the training set (and assuming stability of the hyper-reduced system, which Proposition~\ref{prop:stability frequency} establishes under its stated assumptions), then we have that
\begin{equation}
  \label{eq:epsilon bounds}
  \|\widetilde{\bm{K}}_h^{\bm{\mu}}\bm{x}_r^{\bm{\mu}} - \widetilde{\bm{f}}_h^{\bm{\mu}}\|_{\bm{X}_h^{-1}} \sim \varepsilon, \qquad
  \|\widetilde{\bm{f}}_h^{\bm{\mu}} - \bm{f}_h^{\bm{\mu}}\|_{\bm{X}_h^{-1}} \sim \varepsilon, \qquad
  \|\bm{X}_h^{-1/2}\left(\widetilde{\bm{K}}_h^{\bm{\mu}} - \bm{K}_h^{\bm{\mu}}\right)\bm{X}_h^{-1/2}\|_F \sim \varepsilon,
\end{equation}
thus the \ac{rom} error is bounded by a constant multiple of $\varepsilon$. For parameters outside the training set, the bounds in \eqref{eq:epsilon bounds} are not guaranteed, but the \ac{rom} error is still expected to be small if the parameter is not too far from the training set. For this reason, it is crucial to select a training set that is representative of the parameter space, that is to use a sufficiently large and well-distributed number of snapshots to construct the \ac{rom} bases. \\
Lastly, as proven in \cite{MUELLER2024115767}, the error bounds in time domain are a trivial extension of those in \eqref{eq:error bound frequency}:
\begin{equation}
  \label{eq:error bound time}
  \begin{split}
    \|\bm{x}_r^{\bm{\mu}} - \bm{x}_{h\delta}^{\bm{\mu}}\|_{\bm{X}_{h\delta}} 
    &\leq 
    \left(\|\bm{X}_{h\delta}^{-1/2}\widetilde{\bm{K}}_{h\delta}^{\bm{\mu}}\bm{X}_{h\delta}^{-1/2}\|_F\right)^{-1} \|\widetilde{\bm{K}}_{h\delta}^{\bm{\mu}}\bm{x}_r^{\bm{\mu}} - \widetilde{\bm{f}}_{h\delta}^{\bm{\mu}}\|_{\bm{X}_{h\delta}^{-1}}
    \\ & + 
    \left(\|\bm{X}_{h\delta}^{-1/2}\bm{K}_{h\delta}^{\bm{\mu}}\bm{X}_{h\delta}^{-1/2}\|_F \right)^{-1}
    \left(\|\widetilde{\bm{f}}_{h\delta}^{\bm{\mu}} - \bm{f}_{h\delta}^{\bm{\mu}}\|_{\bm{X}_{h\delta}^{-1}} + \|\bm{X}_{h\delta}^{-1/2}\left(\widetilde{\bm{K}}_{h\delta}^{\bm{\mu}} - \bm{K}_{h\delta}^{\bm{\mu}}\right)\bm{X}_{h\delta}^{-1/2}\|_F \|\bm{x}_r^{\bm{\mu}}\|_{\bm{X}_{h\delta}}\right),
  \end{split} 
\end{equation}
where the space-time norm matrix $\bm{X}_{h\delta} \doteq \bm{X}_h \otimes \bm{I}_{\delta}$ is implicitly defined in \eqref{eq:space-time norm potential}.
\section{Numerical results}
\label{sec:results}

In this section, we assess the performance of the proposed \acp{rom} through three numerical tests, each conducted in both the frequency and time domains. In the first two tests we solve two-dimensional problems, whereas in the third benchmark we tackle a three-dimensional application. For each test, we consider disjoint training ($\mathcal{P}_{\texttt{OFF}}$) and validation ($\mathcal{P}_{\texttt{ON}}$) parameter sets. The training set is generated using a Halton sequence \cite{PHARR2017401}, while the validation set is obtained through uniform sampling over $\mathcal{P}$. Unless otherwise stated, we consider $|\mathcal{P}_{\texttt{OFF}}| \doteq 50$ offline parameters, of which only $30$ are used to run the hyper-reduction step, and $|\mathcal{P}_{\texttt{ON}}| \doteq 10$ online parameters. For each test, we report several diagnostic measures to assess the accuracy and computational efficiency of the proposed \acp{rom}, including:
\begin{itemize}
  \item The computational speedup achieved with respect to the full order simulations, both in time and in memory. These are defined as $T_{\texttt{FOM}} / T_{\texttt{ROM}}$ and $M_{\texttt{FOM}} / M_{\texttt{ROM}}$, where $T_{(\cdot)}$ is a time measure, while $M_{(\cdot)}$ is a memory measure.
  \item The relative error of the \ac{rom} solution with respect to the \ac{fom} solution, defined as 
  \begin{equation}
    \label{eq:relative errors}
    E_h \doteq \frac{1}{|\mathcal{P}_{\texttt{ON}}|}\sum\limits_{\bm{\mu} \in \mathcal{P}_{\texttt{ON}}}\frac{\|\bm{x}_h^{\bm{\mu}} - \bm{\Pi}_h\widehat{\bm{x}}_h^{\bm{\mu}}\|_{\bm{X}_h}}{\|\bm{x}_h^{\bm{\mu}}\|_{\bm{X}_h}}, \qquad 
    E_{h\delta} \doteq \frac{1}{|\mathcal{P}_{\texttt{ON}}|}\sum\limits_{\bm{\mu} \in \mathcal{P}_{\texttt{ON}}}\frac{\|\bm{x}_{h\delta}^{\bm{\mu}} - \bm{\Pi}_{h\delta}\widehat{\bm{x}}_{h\delta}^{\bm{\mu}}\|_{\bm{X}_{h\delta}}}{\|\bm{x}_{h\delta}^{\bm{\mu}}\|_{\bm{X}_{h\delta}}},
  \end{equation}
  for the frequency and time domain, respectively.
\end{itemize}
The tests are carried out for different values of the tolerance $\varepsilon \in \{10^{-i}\}_{i=1}^{4}$, in order to provide empirical validation to the error bounds discussed in Subsection \ref{subs:well-posedness of the reduced system}. To illustrate the approximation capabilities of the reduced subspaces, we follow the suggestion of \cite{quarteroni2015reduced} and consider a tolerance two orders of magnitude smaller for the hyper-reduction step than for the reduced basis construction.

\subsection{Implementation details}
\label{subs:implementation}

As discussed in the Introduction (Section \ref{sec:introduction}), a significant contribution of this work is the development of a software framework that enables all numerical experiments to be conducted on \ac{hpc} resources through high-level abstractions. The simulations are performed using \texttt{GridapROMs}\footnote{\url{https://github.com/Gridap/GridapROMs.jl}} \cite{MUELLER2026109985}, a Julia package for the reduced-order modelling of parameterised \acp{pde}. \texttt{GridapROMs} builds upon \texttt{Gridap} \cite{Verdugo2022}, arguably the most advanced open-source finite element (FE) framework in the Julia ecosystem, and \texttt{GridapDistributed} \cite{Badia2022}, its distributed-memory extension. These software packages provide several advanced capabilities. In particular, they allow users to express complex mathematical constructs, such as jump terms on lower-dimensional manifolds (as required by the \acp{fom} \eqref{eq:time weak form} and \eqref{eq:frequency weak form}), through a high-level API that closely mirrors the underlying mathematical notation. For problems in frequency domain, we employ a GMRES solver \cite{saad1986gmres} equipped with an upper-triangular preconditioner constructed from the blocks of the exact system matrix. For problems in time domain, the same GMRES solver is embedded within a Newmark time-stepping scheme \cite{newmark1959method}. The solvers are implemented in \texttt{GridapSolvers} \cite{manyer2024gridapsolvers}, which provides a broad range of algebraic solution methods, with an emphasis on \ac{hpc} applications. The numerical experiments are conducted on the \texttt{Snellius}\footnote{\url{https://www.surf.nl/en/services/compute/snellius-the-national-supercomputer}} supercomputer. The first two tests are run on $4$ cores, using a $2 \times 2$ mesh partition, whereas the third test is run on $32$ cores, using a $4 \times 4 \times 2$ mesh partition. We note that the reported cost estimates should be taken with a grain of salt, as we have noticed a non-negligible variability across different runs.

\begin{remark}
  Instead of running the \ac{fom} in time domain for the computation of the snapshots -- which entails a significant computational cost -- we reuse the snapshots from the frequency domain and reconstruct the time-domain trajectory via \eqref{eq:frequency ansatz}. We underline that this approach is only possible due to the linearity of the \ac{fom}, and in general there is no escaping the time marching scheme. We also underline that the cost estimates for the \ac{hf} simulations in time domain are obtained by profiling the average cost of a single linear solve within an actual run of the Newmark scheme, and multiplying it by the number of time steps $N_{\delta}$, rather than by running the full simulation to completion. This could in principle be unfair to the \ac{fom}, since a direct solver could factorise the (time-independent) \ac{lhs} only once and reuse this factorisation across all $N_{\delta}$ steps, at a cost well below $N_{\delta}$ times that of a single solve. We stress, however, that we solve the linear systems with GMRES rather than with a direct solver (as stated above), precisely because assembling and factorising the \ac{lhs} explicitly becomes prohibitive for the large, distributed-memory, complex-valued systems considered in this work (most notably Test~\ref{subs:test 3}). Our cost estimate is therefore representative of the solver actually used throughout this work, and furthermore of the computational effort required whenever \eqref{eq:frequency ansatz} does not hold.
\end{remark}

\subsection{Floating beam with elastic joint}
\label{subs:test 1}

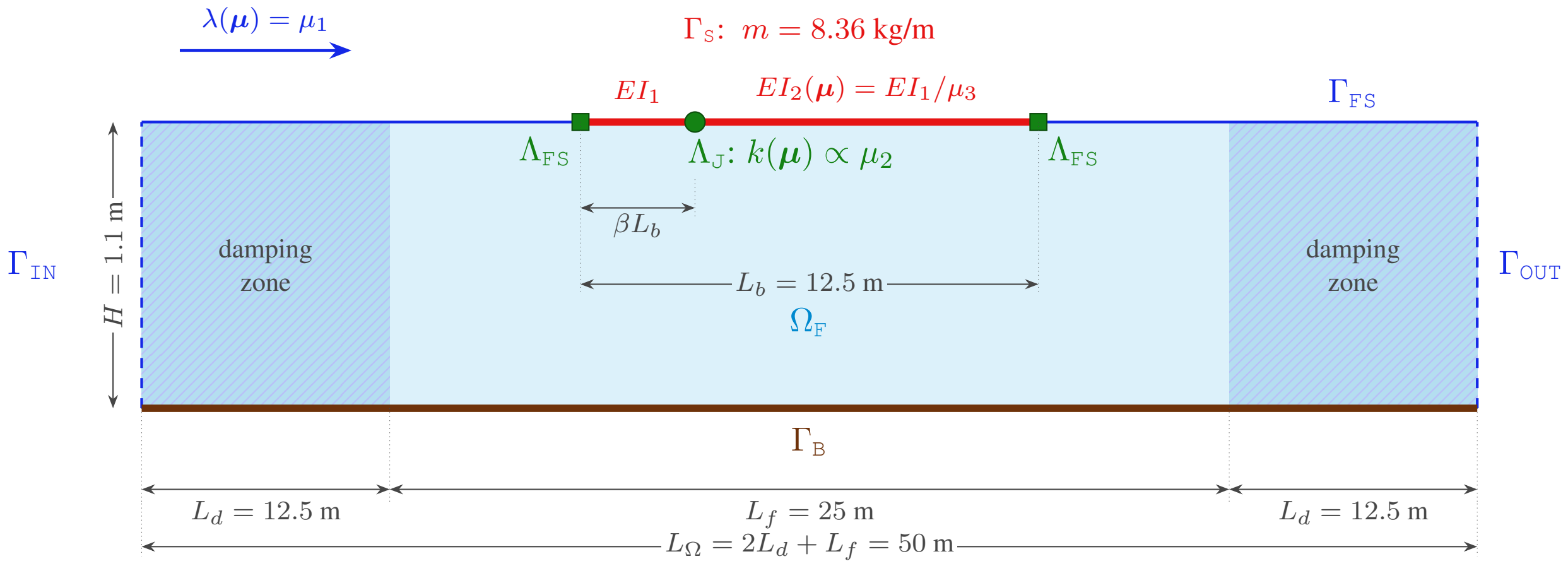
\begin{figure}[t]
  \centering
  \makebox[\textwidth][c]{
\begin{tikzpicture}[x=1cm,y=1cm,>=Stealth]
  \def\L{14}    
  \def\Ld{2.6}  
  \def\H{3}     
  \def\xa{4.6}  
  \def\xj{5.8}  
  \def\xb{9.4}  

  \fill[setupfluid] (0,0) rectangle (\L,\H);
  \foreach \xx in {0,\L-\Ld} {
    \fill[setupdamp] (\xx,0) rectangle ++(\Ld,\H);
    \fill[pattern=north east lines, pattern color=setupsurf!30] (\xx,0) rectangle ++(\Ld,\H);
  }
  \node[setup lbl, align=center] at (\Ld/2,\H/2) {damping\\zone};
  \node[setup lbl, align=center] at (\L-\Ld/2,\H/2) {damping\\zone};
  \node[text=cyan!70!blue] at (7,0.9) {$\Omega_{\texttt{F}}$};

  \draw[setup bdry] (0,0) -- (0,\H);
  \draw[setup bdry] (\L,0) -- (\L,\H);
  \draw[setup surf] (0,\H) -- (\xa,\H);
  \draw[setup surf] (\xb,\H) -- (\L,\H);
  \draw[setup bed] (0,0) -- (\L,0);
  \draw[setup struct] (\xa,\H) -- (\xb,\H);
  \node[setup lfs] at (\xa,\H) {};
  \node[setup lfs] at (\xb,\H) {};
  \node[setup lj] at (\xj,\H) {};

  \node[text=setupsurf, anchor=east] at (-0.75,\H/2) {$\Gamma_{\texttt{IN}}$};
  \node[text=setupsurf, anchor=west] at (\L+0.1,\H/2) {$\Gamma_{\texttt{OUT}}$};
  \node[text=setupsurf] at (12.7,\H+0.3) {$\Gamma_{\texttt{FS}}$};
  \node[text=setupbed] at (7,-0.35) {$\Gamma_{\texttt{B}}$};
  \node[text=setupjoint, anchor=north east, inner sep=1pt] at (\xa-0.05,\H-0.12) {$\Lambda_{\texttt{FS}}$};
  \node[text=setupjoint, anchor=north west, inner sep=1pt] at (\xb+0.05,\H-0.12) {$\Lambda_{\texttt{FS}}$};
  \node[text=setupjoint, anchor=north west, inner sep=1pt] at (\xj-0.12,\H-0.12) {$\Lambda_{\texttt{J}}$: $k(\bm{\mu}) \propto \mu_2$};

  \node[text=setupstruct, font=\small] at (7,\H+0.95) {$\Gamma_{\texttt{S}}$: \ $m = 8.36$ kg/m};
  \node[text=setupstruct, font=\footnotesize, anchor=south] at ({(\xa+\xj)/2},\H+0.08) {$EI_1$};
  \node[text=setupstruct, font=\footnotesize, anchor=south] at ({(\xj+\xb)/2},\H+0.08) {$EI_2(\bm{\mu}) = EI_1/\mu_3$};

  \draw[->, thick, setupsurf] (0.4,\H+0.75) -- (2.2,\H+0.75);
  \node[text=setupsurf, font=\footnotesize, anchor=south] at (1.3,\H+0.8) {$\lambda(\bm{\mu}) = \mu_1$};

  \draw[setup guide] (\xa,\H) -- (\xa,1.2);
  \draw[setup guide] (\xj,\H-0.6) -- (\xj,2.0);
  \draw[setup guide] (\xb,\H) -- (\xb,1.2);
  \draw[setup dim] (\xa,2.1) -- node[setup lbl, below, inner sep=1.5pt] {$\beta L_b$} (\xj,2.1);
  \draw[setup dim] (\xa,1.3) -- node[setup lbl, fill=setupfluid, inner sep=1pt] {$L_b = 12.5$ m} (\xb,1.3);

  \draw[setup dim] (-0.3,0) -- node[setup lbl, fill=white, inner sep=1pt, rotate=90] {$H = 1.1$ m} (-0.3,\H);

  \foreach \xx in {0,\Ld,\L-\Ld,\L} \draw[setup guide] (\xx,0) -- (\xx,-1.0);
  \draw[setup guide] (0,-1.0) -- (0,-1.55); \draw[setup guide] (\L,-1.0) -- (\L,-1.55);
  \draw[setup dim] (0,-0.85) -- node[setup lbl, below] {$L_d = 12.5$ m} (\Ld,-0.85);
  \draw[setup dim] (\Ld,-0.85) -- node[setup lbl, below] {$L_f = 25$ m} (\L-\Ld,-0.85);
  \draw[setup dim] (\L-\Ld,-0.85) -- node[setup lbl, below] {$L_d = 12.5$ m} (\L,-0.85);
  \draw[setup dim] (0,-1.45) -- node[setup lbl, fill=white, inner sep=1pt] {$L_{\Omega} = 2L_d + L_f = 50$ m} (\L,-1.45);
\end{tikzpicture}
}
  \caption{Test~\ref{subs:test 1}: schematic of the floating beam with an elastic joint $\Lambda_{\texttt{J}}$ located at $x_{b,J} = x_{b,0} + \beta L_b$, $\beta = 0.2$. The hatched regions denote the damping zones.}
  \label{fig:setup test 1}
\end{figure}

This test -- sketched in \autoref{fig:setup test 1} -- considers a compound floating beam connected by an elastic joint, following the setting of \cite{khabakhpasheva2002hydroelastic}. Damping zones on either side of the beam are included to reduce reflections from the boundaries (a similar configuration is considered in the following benchmarks). We consider the following parameterisations: 
\begin{align}
  \lambda(\bm{\mu}) &\doteq \mu_1 & \text{incident wavelength}, \\
  k(\bm{\mu}) &\doteq \mu_2 EI_1/(\rho_{\omega}L_b) & \text{joint stiffness}, \\
  EI_2(\bm{\mu}) &\doteq EI_1/\mu_3 & \text{downstream flexural rigidity},
\end{align}
where the parameter $\bm{\mu} \doteq (\mu_1,\mu_2,\mu_3)$ belongs to $\mathcal{P} \doteq (2.5,3.75) \times (0,625) \times (1,500) \subset \R^3$. Here, $EI_1 \doteq 47\,100$ N\,m$^2$ denotes the upstream flexural rigidity, whereas $\rho_{\omega} = 1025$ is the water density, and $k(\bm{\mu})$ is the joint's rotational stiffness. Furthermore, we consider the beam's areal mass $m = 8.36$ kg/m, the gravitational acceleration $g = 9.81$ m/s$^2$, and the damping coefficient $\beta_{\texttt{F}} = 0.5$. The two limiting configurations studied in \cite{khabakhpasheva2002hydroelastic,COLOMESMONOLITHIC2023714} -- a hinged joint and a stiff elastic joint -- are recovered at $\mu_2 = 0$ and $\mu_2 = 625$, respectively, while their nominal rigidity ratio $EI_1/EI_2 = 100$ is recovered at $\mu_3 = 100$. We consider the temporal domain $\mathcal{T} = (0, 20T_{\text{ref}})$, where we fix a reference period $T_{\text{ref}} \doteq 2\pi/\omega(\lambda_{\text{ref}})$, evaluated at the nominal wavelength $\lambda_{\text{ref}} \doteq \alpha L_b = 3.1125$ m ($\alpha = 0.249$, as in \cite{khabakhpasheva2002hydroelastic}) -- rather than at the (parameter-dependent) sampled wavelength $\lambda(\bm{\mu})$ -- so that the time grid is common to every $\bm{\mu}$. The domain is discretised with a $400 \times 5$ mesh of order $p = 4$ elements, resulting in $N_h^{\phi} = 33\,621$, $N_h^{\kappa} = 1\,202$ and $N_h^{\eta} = 401$, i.e. a \ac{fom} of size $N_h = 35\,224$. In time, we fix $\delta \doteq T_{\text{ref}}/20$, yielding $N_{\delta} = 400$ time steps, and thus $N_{h\delta} = 14\,089\,600$. The average cost per \ac{fom} solve in frequency domain is $(T_{\texttt{FOM}},M_{\texttt{FOM}}) \approx (2.95\,s,0.72\,Gb)$, whereas in time domain, $(T_{\texttt{FOM}},M_{\texttt{FOM}}) \approx 400 \times (1.94\,s,0.72\,Gb) = (774\,s,288\,Gb)$; the discrepancy between the two per-solve timings is a symptom of the run-to-run variability discussed in Subsection~\ref{subs:implementation}. \\

\begin{figure}[htbp]
  \centering
  \begin{minipage}{0.48\textwidth}
    \centering
    \includegraphics[width=\textwidth]{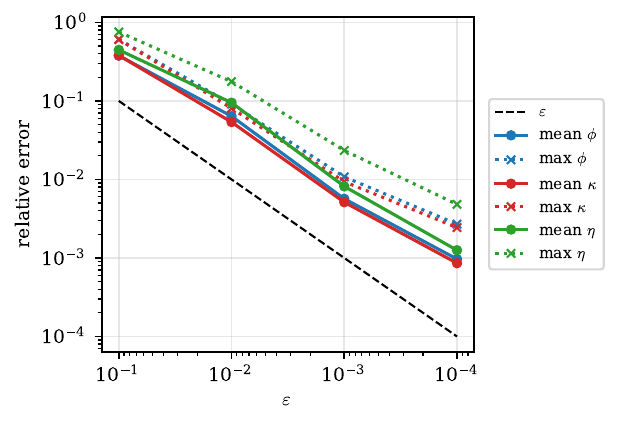}
    \caption{Relative errors for Test~\ref{subs:test 1}, frequency domain.}
    \label{fig:freq relative error test 1}
  \end{minipage}\hfill
  \begin{minipage}{0.48\textwidth}
    \centering
    \includegraphics[width=\textwidth]{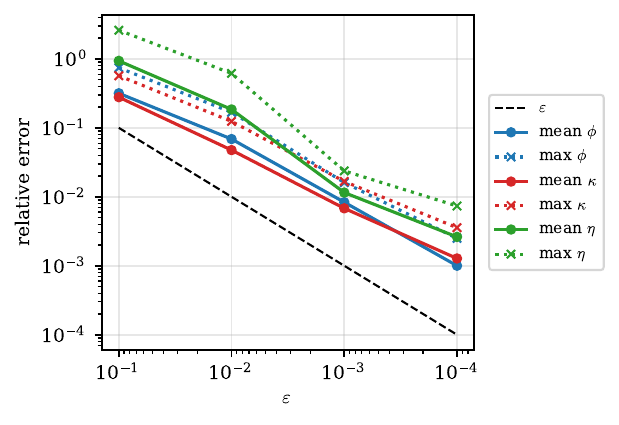}
    \caption{Relative errors for Test~\ref{subs:test 1}, time domain.}
    \label{fig:time relative error test 1}
  \end{minipage}
\end{figure}

\noindent
The results for this test are reported in Tables~\ref{tab:freq costs test 1}--\ref{tab:time costs test 1} and Figures~\ref{fig:freq relative error test 1}--\ref{fig:time relative error test 1} for both the frequency and time domains. In both cases, the error closely tracks the decay of the tolerance parameter. For the frequency-domain test, this aligns with the theoretical estimates in Subsection~\ref{subs:error estimates of the reduced system}, which, by Proposition~\ref{prop:stability frequency}, hold conditioned on the inf-sup stability of the reduced subspace -- a condition we verify empirically here by monitoring the maximum condition number of the hyper-reduced \ac{lhs} over $\mathcal{P}_{\texttt{ON}}$ (reported in Table~\ref{tab:freq costs test 1}), which remains bounded (of order $10^3$ across all tolerances); in the time domain, the error decay similarly holds conditioned on the well-posedness of the problem, which is indeed ensured here since the maximum condition number of the reduced \ac{lhs} over $\mathcal{P}_{\texttt{ON}}$ (reported in Table~\ref{tab:time costs test 1}) is also bounded. The speedups are substantial -- more than an order of magnitude relative to the \ac{hf} simulations. Although one might expect even larger gains in the time domain given the impact of a fairly large $N_{\delta}$ on the \ac{fom} cost, the oscillatory nature of the temporal modes forces a relatively high number of bases functions to be retained even at looser tolerances (at least around $20$ temporal bases per variable, and similarly for the hyper-reduced \ac{lhs} and \ac{rhs}). This explains why the time-domain speedup is well below $N_{\delta}$ times that of the frequency domain. In particular, the online hyper-reduction phase accounts for most of the \ac{rom} cost. We also note that, in the frequency domain, the time speedup at $\varepsilon = 10^{-2}$ is an outlier (roughly half that of the other tolerances), likely a symptom of the timing variability across runs already flagged in Subsection~\ref{subs:implementation}. A visual comparison of the \ac{fom} and \ac{rom} solutions, together with the pointwise error, is provided in Figures~\ref{fig:freq solution test 1}--\ref{fig:time solution test 1} in Appendix~\ref{appdx:appendix A} for both domains.

\begin{table}[htbp]
  \centering
  \small
  \begin{tabular}{c ccc c cc cc cc}
\toprule
 & \multicolumn{3}{c}{reduced dimension} & \multicolumn{1}{c}{well-posedness} & \multicolumn{2}{c}{FOM (per solve)} & \multicolumn{2}{c}{ROM (per solve)} & \multicolumn{2}{c}{speedup} \\
\cmidrule(lr){2-4}\cmidrule(lr){5-5}\cmidrule(lr){6-7}\cmidrule(lr){8-9}\cmidrule(lr){10-11}
$\varepsilon$ & $N^{\phi}$ & $N^{\kappa}$ & $N^{\eta}$ & max $\mathrm{cond}_2$ & time [s] & memory [Mb] & time [s] & memory [Mb] & time & memory \\
\midrule
$10^{-1}$ & 10 & 9 & 3 & $1.1\cdot 10^{3}$ & 2.95 & 723 & 0.0781 & 17.8 & 37.8 & 40.7 \\
$10^{-2}$ & 15 & 12 & 7 & $1.1\cdot 10^{3}$ & 2.95 & 723 & 0.174 & 17.9 & 17 & 40.5 \\
$10^{-3}$ & 20 & 16 & 11 & $1.1\cdot 10^{3}$ & 2.95 & 723 & 0.0798 & 18 & 37 & 40.2 \\
$10^{-4}$ & 25 & 21 & 15 & $1.3\cdot 10^{3}$ & 2.95 & 723 & 0.109 & 18.6 & 27.1 & 39 \\
\bottomrule
\end{tabular} \space
  \caption{Reduced dimensions, maximum condition number of the hyper-reduced LHS over $\mathcal{P}_{\texttt{ON}}$, cost per solve and average speedups for Test~\ref{subs:test 1}, frequency domain.}
  \label{tab:freq costs test 1}
\end{table}

\begin{table}[htbp]
  \centering
  \small
  \begin{tabular}{c ccc c cc cc cc}
\toprule
 & \multicolumn{3}{c}{reduced dimension} & \multicolumn{1}{c}{well-posedness} & \multicolumn{2}{c}{FOM (per solve)} & \multicolumn{2}{c}{ROM (per solve)} & \multicolumn{2}{c}{speedup} \\
\cmidrule(lr){2-4}\cmidrule(lr){5-5}\cmidrule(lr){6-7}\cmidrule(lr){8-9}\cmidrule(lr){10-11}
$\varepsilon$ & $N^{\phi}$ & $N^{\kappa}$ & $N^{\eta}$ & max $\mathrm{cond}_2$ & time [s] & memory [Mb] & time [s] & memory [Mb] & time & memory \\
\midrule
$10^{-1}$ & 192 & 168 & 72 & $4.8\cdot 10^{4}$ & 774 & 288\,256 & 5.06 & 1\,443 & 153 & 200 \\
$10^{-2}$ & 416 & 352 & 144 & $5.0\cdot 10^{5}$ & 774 & 288\,256 & 6.93 & 1\,461 & 112 & 197 \\
$10^{-3}$ & 576 & 486 & 285 & $1.6\cdot 10^{6}$ & 774 & 288\,256 & 8.13 & 1\,496 & 95.2 & 193 \\
$10^{-4}$ & 902 & 770 & 357 & $6.3\cdot 10^{6}$ & 774 & 288\,256 & 10 & 1\,552 & 77.4 & 186 \\
\bottomrule
\end{tabular} \space
  \caption{Reduced dimensions, maximum condition number of the reduced LHS over $\mathcal{P}_{\texttt{ON}}$, cost per solve and average speedups for Test~\ref{subs:test 1}, time domain.}
  \label{tab:time costs test 1}
\end{table}

\subsection{Floating beam on an irregular sea bed}
\label{subs:test 2}

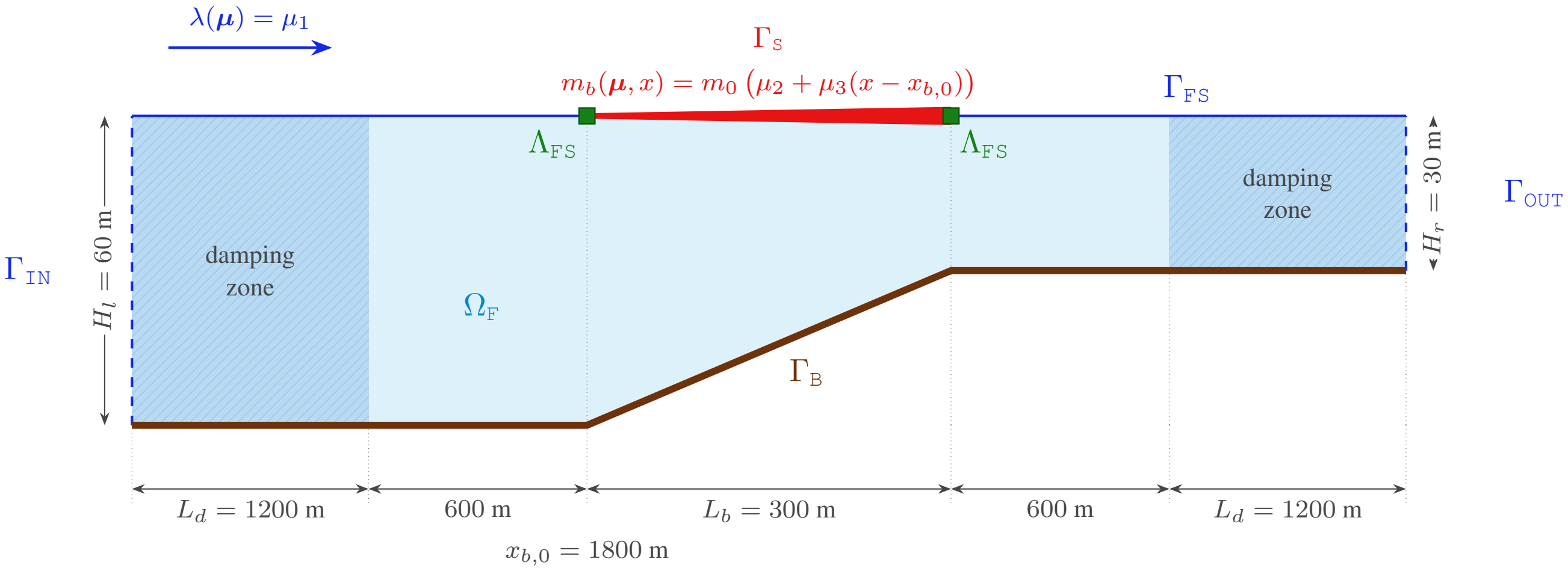
\begin{figure}[t]
  \centering
  \makebox[\textwidth][c]{
\begin{tikzpicture}[x=1cm,y=1cm,>=Stealth]
  \def\L{14}     
  \def\Ld{2.6}   
  \def\xa{5}     
  \def\xb{9}     
  \def\Hl{3.4}   
  \def\Hr{1.7}   

  \fill[setupfluid] (0,0) -- (\xa,0) -- (\xb,\Hr) -- (\L,\Hr) -- (\L,\Hl) -- (0,\Hl) -- cycle;
  \fill[setupdamp] (0,0) rectangle (\Ld,\Hl);
  \fill[pattern=north east lines, pattern color=setupsurf!30] (0,0) rectangle (\Ld,\Hl);
  \fill[setupdamp] (\L-\Ld,\Hr) rectangle (\L,\Hl);
  \fill[pattern=north east lines, pattern color=setupsurf!30] (\L-\Ld,\Hr) rectangle (\L,\Hl);
  \node[setup lbl, align=center] at (\Ld/2,\Hl/2) {damping\\zone};
  \node[setup lbl, align=center] at (\L-\Ld/2,{(\Hl+\Hr)/2}) {damping\\zone};
  \node[text=cyan!70!blue] at (3.85,1.3) {$\Omega_{\texttt{F}}$};

  \draw[setup bdry] (0,0) -- (0,\Hl);
  \draw[setup bdry] (\L,\Hr) -- (\L,\Hl);
  \draw[setup surf] (0,\Hl) -- (\xa,\Hl);
  \draw[setup surf] (\xb,\Hl) -- (\L,\Hl);
  \draw[setup bed] (0,0) -- (\xa,0) -- (\xb,\Hr) -- (\L,\Hr);
  \fill[setupstruct] (\xa,\Hl+0.03) -- (\xb,\Hl+0.10) -- (\xb,\Hl-0.10) -- (\xa,\Hl-0.03) -- cycle;
  \node[setup lfs] at (\xa,\Hl) {};
  \node[setup lfs] at (\xb,\Hl) {};

  \node[text=setupsurf, anchor=east] at (-0.75,\Hl/2) {$\Gamma_{\texttt{IN}}$};
  \node[text=setupsurf, anchor=west] at (\L+0.95,{(\Hl+\Hr)/2}) {$\Gamma_{\texttt{OUT}}$};
  \node[text=setupsurf] at (11.6,\Hl+0.3) {$\Gamma_{\texttt{FS}}$};
  \node[text=setupbed, anchor=north west] at (7.1,0.85) {$\Gamma_{\texttt{B}}$};
  \node[text=setupjoint, anchor=north east, inner sep=1pt] at (\xa-0.05,\Hl-0.12) {$\Lambda_{\texttt{FS}}$};
  \node[text=setupjoint, anchor=north west, inner sep=1pt] at (\xb+0.05,\Hl-0.12) {$\Lambda_{\texttt{FS}}$};

  \node[text=setupstruct, font=\small] at (7,\Hl+0.85) {$\Gamma_{\texttt{S}}$};
  \node[text=setupstruct, font=\footnotesize] at (7,\Hl+0.35) {$m_b(\bm{\mu},x) = m_0\left(\mu_2 + \mu_3(x - x_{b,0})\right)$};

  \draw[->, thick, setupsurf] (0.4,\Hl+0.75) -- (2.2,\Hl+0.75);
  \node[text=setupsurf, font=\footnotesize, anchor=south] at (1.3,\Hl+0.8) {$\lambda(\bm{\mu}) = \mu_1$};

  \draw[setup dim] (-0.3,0) -- node[setup lbl, fill=white, inner sep=1pt, rotate=90] {$H_l = 60$ m} (-0.3,\Hl);
  \draw[setup dim] (\L+0.3,\Hr) -- node[setup lbl, fill=white, inner sep=1pt, rotate=90] {$H_r = 30$ m} (\L+0.3,\Hl);
  \draw[setup guide] (\xa,\Hl) -- (\xa,0);
  \draw[setup guide] (\xb,\Hl) -- (\xb,\Hr);

  \foreach \xx in {0,\Ld,\xa,\xb,\L-\Ld,\L} \draw[setup guide] (\xx,0) -- (\xx,-0.85);
  \draw[setup guide] (\L,\Hr) -- (\L,0);
  \draw[setup guide] (\xb,\Hr) -- (\xb,0);
  \draw[setup guide] (\L-\Ld,\Hr) -- (\L-\Ld,0);
  \draw[setup dim] (0,-0.7) -- node[setup lbl, below] {$L_d = 1200$ m} (\Ld,-0.7);
  \draw[setup dim] (\Ld,-0.7) -- node[setup lbl, below] {$600$ m} (\xa,-0.7);
  \draw[setup dim] (\xa,-0.7) -- node[setup lbl, below] {$L_b = 300$ m} (\xb,-0.7);
  \draw[setup dim] (\xb,-0.7) -- node[setup lbl, below] {$600$ m} (\L-\Ld,-0.7);
  \draw[setup dim] (\L-\Ld,-0.7) -- node[setup lbl, below] {$L_d = 1200$ m} (\L,-0.7);
  \node[setup lbl, anchor=north] at (\xa,-1.15) {$x_{b,0} = 1800$ m};
\end{tikzpicture}
}
  \caption{Test~\ref{subs:test 2}: schematic of the floating beam over a sloping sea bed. The beam's mass varies linearly along its length. The hatched regions denote the damping zones.}
  \label{fig:setup test 2}
\end{figure}

This test -- sketched in \autoref{fig:setup test 2} -- considers a floating beam over a sloping sea bed, following the setting of \cite{liu2020dmm}, and is chosen to additionally assess the method's performance on an unstructured mesh. We consider the following parameterisations:
\begin{align}
  \lambda(\bm{\mu}) &\doteq \mu_1 & \text{incident wavelength}, \\
  m_b(\bm{\mu},\vec{x}) &\doteq m_0\left(\mu_2 + \mu_3(x_1 - x_{b,0})\right) & \text{beam areal mass}, \\
  EI(\bm{\mu},\vec{x}) &\doteq \frac{E_0}{12}\left(\frac{m_b(\bm{\mu},\vec{x})}{\rho_b}\right)^3 & \text{flexural rigidity},
\end{align}
where $\bm{\mu} \doteq (\mu_1,\mu_2,\mu_3) \in \mathcal{P} \doteq (120,180) \times (1.73,46.74) \times (0,1) \subset \R^3$. Here, $m_0 = 500$ kg is a reference mass, $x_{b,0}$ is the upstream end of the beam, $E_0 = 5\times10^9$ Pa is the Young's modulus and $\rho_b \approx 173.4$ kg/m$^3$ is the beam density; thus, $\mu_2$ and $\mu_3$ control the mass at $x_{b,0}$ and its gradient along the beam, respectively, and the rigidity follows from the beam thickness $m_b/\rho_b$. The constants $g$, $\rho_{\omega}$ and $\beta_{\texttt{F}}$ are as in Test~\ref{subs:test 1}. Since the depth is not uniform, the dispersion relation defining $\omega(\bm{\mu})$ is evaluated at the inlet depth $H_l$; the range of $\mu_1$ then corresponds to $\omega \in (0.58,0.72)$ rad/s, which lies between the two frequencies validated in \cite{liu2020dmm}. The temporal domain is $\mathcal{T} = (0,20T_{\text{ref}})$, with $T_{\text{ref}}$ defined as in Test~\ref{subs:test 1} for $\lambda_{\text{ref}} = 150$ m, i.e. the midpoint of the range of $\mu_1$. The domain is discretised with an unstructured mesh of order $p = 4$ elements, comprising $N_h^{\phi} = 50\,089$, $N_h^{\kappa} = 2\,386$ and $N_h^{\eta} = 197$, i.e. a \ac{fom} of size $N_h = 52\,672$. In time, we fix $\delta \doteq T_{\text{ref}}/20$, yielding $N_{\delta} = 400$ time steps, and thus $N_{h\delta} = 21\,068\,800$. The average cost per \ac{fom} solve in frequency domain is $(T_{\texttt{FOM}},M_{\texttt{FOM}}) \approx (2.71\,s,0.62\,Gb)$, while in time domain, estimated as in Test~\ref{subs:test 1}, it is $(T_{\texttt{FOM}},M_{\texttt{FOM}}) \approx 400 \times (1.76\,s,0.70\,Gb) = (702\,s,279\,Gb)$. \\

\begin{figure}[htbp]
  \centering
  \begin{minipage}{0.48\textwidth}
    \centering
    \includegraphics[width=\textwidth]{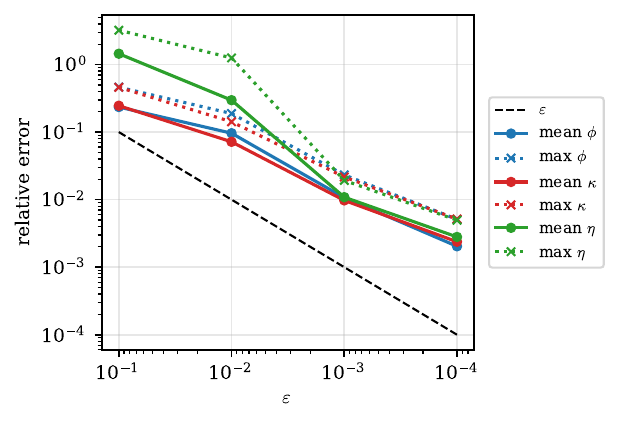}
    \caption{Relative errors for Test~\ref{subs:test 2}, frequency domain.}
    \label{fig:freq relative error test 2}
  \end{minipage}\hfill
  \begin{minipage}{0.48\textwidth}
    \centering
    \includegraphics[width=\textwidth]{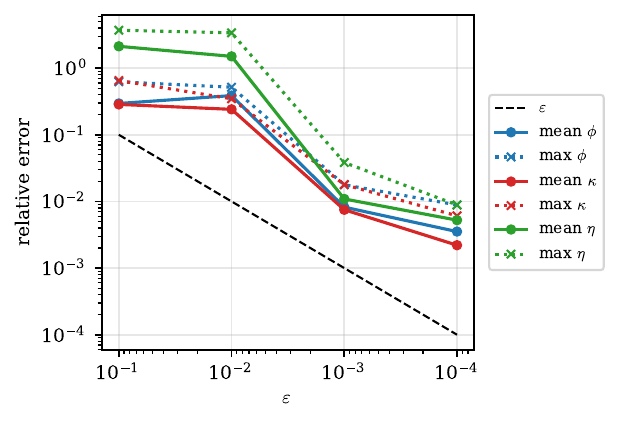}
    \caption{Relative errors for Test~\ref{subs:test 2}, time domain.}
    \label{fig:time relative error test 2}
  \end{minipage}
\end{figure}

\noindent
The results for this test are reported in Tables~\ref{tab:freq costs test 2}--\ref{tab:time costs test 2} and Figures~\ref{fig:freq relative error test 2}--\ref{fig:time relative error test 2} for both the frequency and time domains. The accuracy of the method still tracks the decay of $\varepsilon$, although the convergence slope is less regular than in Test~\ref{subs:test 1}. This stems from the more complex parameterisation of the problem; in particular, the variable $\eta^{\bm{\mu}}$ appears most affected, consistently with the linearly varying mass distribution along the beam. In addition, the richer parameterisation introduces an effect that becomes even more pronounced in Subsection~\ref{subs:test 3}: a worse reducibility of the \ac{rhs}. Specifically, the \ac{deim} algorithm selects a large number of basis functions to capture this term, whose spectrum decays more slowly and more irregularly than in Test~\ref{subs:test 1}. This is most visible in the time domain (\autoref{fig:time relative error test 2}), where, for $\varepsilon \in \{10^{-1},10^{-2}\}$, the errors remain of order $10^{-1}$--$10^{0}$, and tightening $\varepsilon$ yields no systematic improvement, illustrating a regime where the error is dominated by the hyper-reduction term, as shown in Eqs.~\eqref{eq:error bound frequency}--\eqref{eq:error bound time}. Only from $\varepsilon = 10^{-3}$ onwards does the \ac{rom} recover an accuracy comparable to that of Test~\ref{subs:test 1}. We remark that this behaviour cannot be ascribed to the conditioning of the reduced \ac{lhs}: although its maximum condition number increases from $3.6\times10^{7}$ to $4.6\times10^{9}$ between $\varepsilon = 10^{-1}$ and $\varepsilon = 10^{-2}$, it remains of the same order (or larger) at $\varepsilon \in \{10^{-3},10^{-4}\}$, where the errors are small (Table~\ref{tab:time costs test 2}). A sharper version of the same picture holds for the frequency-domain hyper-reduced \ac{lhs} (Table~\ref{tab:freq costs test 2}): its maximum condition number jumps from $8.0\times10^{4}$ to $1.4\times10^{9}$ between $\varepsilon=10^{-2}$ and $\varepsilon=10^{-3}$, then plateaus at that level. Despite this sharp increase, the frequency-domain error continues to track $\varepsilon$ cleanly with no sign of degradation (\autoref{fig:freq relative error test 2}). From a computational standpoint, the conclusions remain similar to those of the previous benchmark. A visual comparison of the \ac{fom} and \ac{rom} solutions, together with the pointwise error, is provided in Figures~\ref{fig:freq solution test 2}--\ref{fig:time solution test 2} in Appendix~\ref{appdx:appendix A} for both domains.

\begin{table}[htbp]
  \centering
  \small
  \begin{tabular}{c ccc c cc cc cc}
\toprule
 & \multicolumn{3}{c}{reduced dimension} & \multicolumn{1}{c}{well-posedness} & \multicolumn{2}{c}{FOM (per solve)} & \multicolumn{2}{c}{ROM (per solve)} & \multicolumn{2}{c}{speedup} \\
\cmidrule(lr){2-4}\cmidrule(lr){5-5}\cmidrule(lr){6-7}\cmidrule(lr){8-9}\cmidrule(lr){10-11}
$\varepsilon$ & $N^{\phi}$ & $N^{\kappa}$ & $N^{\eta}$ & max $\mathrm{cond}_2$ & time [s] & memory [Mb] & time [s] & memory [Mb] & time & memory \\
\midrule
$10^{-1}$ & 11 & 10 & 2 & $4.7\cdot 10^{4}$ & 2.71 & 620 & 0.181 & 31.1 & 15 & 20 \\
$10^{-2}$ & 17 & 16 & 2 & $8.0\cdot 10^{4}$ & 2.71 & 620 & 0.155 & 34.3 & 17.5 & 18.1 \\
$10^{-3}$ & 21 & 20 & 3 & $1.4\cdot 10^{9}$ & 2.71 & 620 & 0.0851 & 34.4 & 31.9 & 18 \\
$10^{-4}$ & 26 & 25 & 3 & $1.4\cdot 10^{9}$ & 2.71 & 620 & 0.0981 & 35 & 27.7 & 17.7 \\
\bottomrule
\end{tabular} \space
  \caption{Reduced dimensions, maximum condition number of the hyper-reduced LHS over $\mathcal{P}_{\texttt{ON}}$, cost per solve and average speedups for Test~\ref{subs:test 2}, frequency domain.}
  \label{tab:freq costs test 2}
\end{table}

\begin{table}[htbp]
  \centering
  \small
  \begin{tabular}{c ccc c cc cc cc}
\toprule
 & \multicolumn{3}{c}{reduced dimension} & \multicolumn{1}{c}{well-posedness} & \multicolumn{2}{c}{FOM (per solve)} & \multicolumn{2}{c}{ROM (per solve)} & \multicolumn{2}{c}{speedup} \\
\cmidrule(lr){2-4}\cmidrule(lr){5-5}\cmidrule(lr){6-7}\cmidrule(lr){8-9}\cmidrule(lr){10-11}
$\varepsilon$ & $N^{\phi}$ & $N^{\kappa}$ & $N^{\eta}$ & max $\mathrm{cond}_2$ & time [s] & memory [Mb] & time [s] & memory [Mb] & time & memory \\
\midrule
$10^{-1}$ & 180 & 192 & 24 & $3.6\cdot 10^{7}$ & 702 & 279\,049 & 6.31 & 1\,853 & 111 & 151 \\
$10^{-2}$ & 432 & 432 & 30 & $4.6\cdot 10^{9}$ & 702 & 279\,049 & 9.2 & 1\,895 & 76.3 & 147 \\
$10^{-3}$ & 612 & 612 & 54 & $6.5\cdot 10^{9}$ & 702 & 279\,049 & 11.8 & 1\,930 & 59.7 & 145 \\
$10^{-4}$ & 924 & 903 & 57 & $4.8\cdot 10^{9}$ & 702 & 279\,049 & 14.8 & 1\,980 & 47.4 & 141 \\
\bottomrule
\end{tabular} \space
  \caption{Reduced dimensions, maximum condition number of the reduced LHS over $\mathcal{P}_{\texttt{ON}}$, cost per solve and average speedups for Test~\ref{subs:test 2}, time domain.}
  \label{tab:time costs test 2}
\end{table}

\subsection{Floating plate}
\label{subs:test 3}

\begin{figure}[t]
  \centering
  \makebox[\textwidth][c]{
\begin{tikzpicture}[x={(0.95cm,0cm)}, y={(0.4cm,0.28cm)}, z={(0cm,1cm)}, >=Stealth]
  \def\L{12}     
  \def\B{6}      
  \def\H{1.8}    
  \def\Ld{3.6}   
  \def\xa{5.4}   
  \def\xb{6.6}   
  \def\ya{2.3}   
  \def\yb{3.7}   

  \fill[setupfluid] (0,0,0) -- (\L,0,0) -- (\L,0,\H) -- (0,0,\H) -- cycle;
  \fill[setupfluid!80!setupsurf!60] (\L,0,0) -- (\L,\B,0) -- (\L,\B,\H) -- (\L,0,\H) -- cycle;
  \fill[setupfluid!55!white] (0,0,\H) -- (\L,0,\H) -- (\L,\B,\H) -- (0,\B,\H) -- cycle;
  \foreach \xx in {0,\L-\Ld} {
    \fill[setupdamp] (\xx,0,\H) -- ++(\Ld,0,0) -- ++(0,\B,0) -- ++(-\Ld,0,0) -- cycle;
    \fill[pattern=north east lines, pattern color=setupsurf!30] (\xx,0,\H) -- ++(\Ld,0,0) -- ++(0,\B,0) -- ++(-\Ld,0,0) -- cycle;
    \fill[setupdamp] (\xx,0,0) -- ++(\Ld,0,0) -- ++(0,0,\H) -- ++(-\Ld,0,0) -- cycle;
    \fill[pattern=north east lines, pattern color=setupsurf!30] (\xx,0,0) -- ++(\Ld,0,0) -- ++(0,0,\H) -- ++(-\Ld,0,0) -- cycle;
  }
  \node[setup lbl, align=center] at (\Ld/2,0,\H/2) {damping zone};
  \node[setup lbl, align=center] at (\L-\Ld/2,0,\H/2) {damping zone};
  \node[text=cyan!70!blue] at (\L/2,0,\H/2) {$\Omega_{\texttt{F}}$};

  \draw[setupdim!45, thin, dashed] (0,0,0) -- (0,\B,0) -- (\L,\B,0);
  \draw[setupdim!45, thin, dashed] (0,\B,0) -- (0,\B,\H);
  \draw[setup bdry] (0,0,0) -- (0,0,\H);
  \draw[setup bdry] (\L,0,0) -- (\L,0,\H);
  \draw[setup bdry] (\L,\B,0) -- (\L,\B,\H);
  \draw[setup bed] (0,0,0) -- (\L,0,0) -- (\L,\B,0);
  \draw[setup surf] (0,0,\H) -- (\L,0,\H) -- (\L,\B,\H) -- (0,\B,\H) -- cycle;

  \fill[setupstruct] (\xa,\ya,\H) -- (\xb,\ya,\H) -- (\xb,\yb,\H) -- (\xa,\yb,\H) -- cycle;
  \draw[setupjoint, line width=1.2pt] (\xa,\ya,\H) -- (\xb,\ya,\H) -- (\xb,\yb,\H) -- (\xa,\yb,\H) -- cycle;

  \node[text=setupsurf, anchor=east] at (-0.75,0,\H/2) {$\Gamma_{\texttt{IN}}$};
  \node[text=setupsurf, anchor=west] at (\L+0.15,\B/2,\H/2) {$\Gamma_{\texttt{OUT}}$};
  \node[text=setupsurf] at (10,\B-1,\H) {$\Gamma_{\texttt{FS}}$};
  \node[text=setupbed, anchor=north west, inner sep=1pt] at (\L+0.1,\B/2-0.6,0) {$\Gamma_{\texttt{B}}$};
  \draw[setupjoint, thin, ->] (\xb+1.6,\ya-1.6,\H) node[anchor=west, font=\small] {$\Lambda_{\texttt{FS}}$} -- (\xb+0.05,\ya+0.2,\H);

  \draw[setupstruct, thin] (\xa+0.6,\yb-0.4,\H) -- (\xa+0.6,\yb-0.4,\H+1.0);
  \node[text=setupstruct, font=\footnotesize, anchor=south, align=center] at (\xa+0.6,\yb-0.4,\H+1.0)
    {$\Gamma_{\texttt{S}}$: \ $L \times B = 300 \times 60$ m$^2$ \\ $m_b(\bm{\mu},\vec{x}) = m_0\left(\mu_2 + \mu_3(x_1 - x_{b,0})\right)$, \ $D(\bm{\mu},\vec{x}) = E I_b(\bm{\mu},\vec{x})/(1-\nu^2)$};

  \draw[->, thick, setupsurf] (0.3,0,\H+0.55) -- (2.1,0,\H+0.55);
  \node[text=setupsurf, font=\footnotesize, anchor=south] at (1.2,0,\H+0.6) {$\lambda(\bm{\mu}) = \mu_1$};

  \draw[setup dim] (-0.3,0,0) -- node[setup lbl, fill=white, inner sep=1pt, rotate=90] {$H = 58.5$ m} (-0.3,0,\H);
  \draw[setup guide] (\L,\B,0) -- (\L+1.4,\B,0);
  \draw[setup guide] (\L,0,0) -- (\L+1.4,0,0);
  \draw[setup dim] (\L+1.25,0,0) -- node[setup lbl, anchor=west, xshift=1pt] {$B_{\Omega} = 1080$ m} (\L+1.25,\B,0);

  \foreach \xx in {0,\Ld,\xa,\xb,\L-\Ld,\L} \draw[setup guide] (\xx,0,0) -- (\xx,0,-0.75);
  \foreach \xx in {\xa,\xb} \draw[setup guide] (\xx,0,0) -- (\xx,0,\H) -- (\xx,\ya,\H);
  \draw[setup dim] (0,0,-0.6) -- node[setup lbl, below] {$L_d = 900$ m} (\Ld,0,-0.6);
  \draw[setup dim] (\Ld,0,-0.6) -- node[setup lbl, below] {$450$ m} (\xa,0,-0.6);
  \draw[setup dim] (\xa,0,-0.6) -- node[setup lbl, below] {$L$} (\xb,0,-0.6);
  \draw[setup dim] (\xb,0,-0.6) -- node[setup lbl, below] {$450$ m} (\L-\Ld,0,-0.6);
  \draw[setup dim] (\L-\Ld,0,-0.6) -- node[setup lbl, below] {$L_d = 900$ m} (\L,0,-0.6);
\end{tikzpicture}
}
  \caption{Test~\ref{subs:test 3}: schematic of the floating plate, centred in the cross-stream direction. The hatched regions denote the damping zones.}
  \label{fig:setup test 3}
\end{figure}
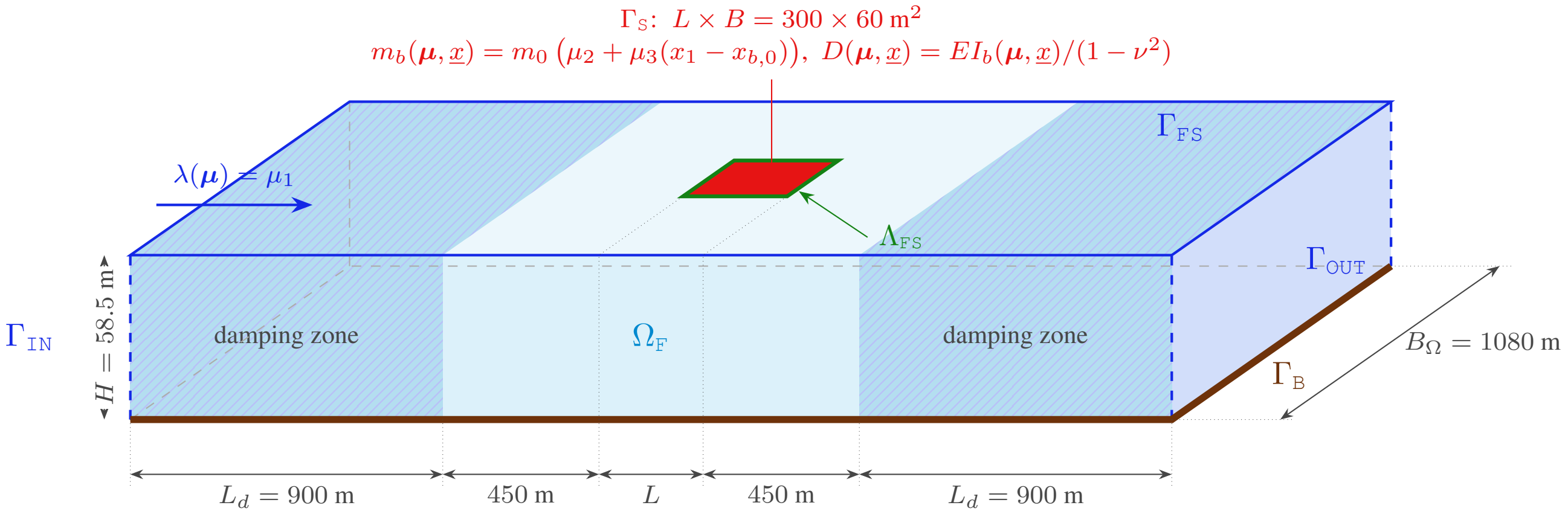

This test -- sketched in \autoref{fig:setup test 3} -- considers a three-dimensional floating plate, following the setting of \cite{yago1996hydroelastic}. We consider the following parameterisations:
\begin{align}
  \lambda(\bm{\mu}) &\doteq \mu_1 & \text{incident wavelength}, \\
  m_b(\bm{\mu},\vec{x}) &\doteq m_0\left(\mu_2 + \mu_3(x_1 - x_{b,0})\right) & \text{plate areal mass}, \\
  D(\bm{\mu},\vec{x}) &\doteq \frac{E}{12(1-\nu^2)}\left(\frac{m_b(\bm{\mu},\vec{x})}{\rho_b}\right)^3 & \text{flexural rigidity},
\end{align}
where $\bm{\mu} \doteq (\mu_1,\mu_2,\mu_3) \in \mathcal{P} \doteq (187.5,281.25) \times (2.56,212.5) \times (0,1) \subset \R^3$. Here, $m_0$ and $x_{b,0}$ are as in Test~\ref{subs:test 2}, while $E = 11.9\times10^9$ Pa, $\nu = 0.13$ and $\rho_b = 256.25$ kg/m$^3$ are the Young's modulus, Poisson's ratio and density of the plate, as in \cite{yago1996hydroelastic}; the rigidity $D(\bm{\mu},\vec{x})$ enters the elastic tensor \eqref{eq:elastic tensor}. The remaining constants are as in Test~\ref{subs:test 1}. The range of $\mu_1$ includes the longest wavelength tested in \cite{yago1996hydroelastic}, $\lambda = 240$ m. The temporal domain is $\mathcal{T} = (0,10T_{\text{ref}})$, with $T_{\text{ref}}$ defined as in Test~\ref{subs:test 1} for $\lambda_{\text{ref}} = 234.375$ m, i.e. the midpoint of the range of $\mu_1$. The domain is discretised with a $320 \times 72 \times 4$ Cartesian mesh of order $p = 2$ elements, graded in the vertical direction towards $\Gamma_{\texttt{FS}} \cup \Gamma_{\texttt{S}}$, resulting in $N_h^{\phi} \approx 836\,505$, $N_h^{\kappa} \approx 92\,360$ and $N_h^{\eta} \approx 585$, i.e. a \ac{fom} of size $N_h \approx 929\,450$. In time, we fix $\delta \doteq T_{\text{ref}}/20$, yielding $N_{\delta} = 200$ time steps, and thus $N_{h\delta} \approx 1.86\times10^8$. The average cost per \ac{fom} solve in the frequency domain is $(T_{\texttt{FOM}}, M_{\texttt{FOM}}) \approx (706\,s, 51.6\,Gb)$, whereas in the time domain -- estimated as in Test~\ref{subs:test 1} -- it is $(T_{\texttt{FOM}}, M_{\texttt{FOM}}) \approx (1.41\times10^5\,s, 10.3\,Tb)$, i.e., roughly $39$~hours per solve. In the time-domain test, $|\mathcal{P}_{\texttt{OFF}}| = 100$ parameter samples (instead of the customary $50$ used in Tests~\ref{subs:test 1}--\ref{subs:test 2}). A richer training set is necessary to properly approximate the \ac{rhs} via hyper-reduction: we have empirically verified that with only $30$--$50$ training parameters, the \ac{deim} approximation of this term fails to generalise to $\mathcal{P}_{\texttt{ON}}$, yielding relative errors of order $10^{-1}$--$10^{0}$ regardless of $\varepsilon$. A qualitatively similar behaviour was observed in Test~\ref{subs:test 2} at the looser tolerances, albeit less pronounced. \\

\begin{figure}[htbp]
  \centering
  \begin{minipage}{0.48\textwidth}
    \centering
    \includegraphics[width=\textwidth]{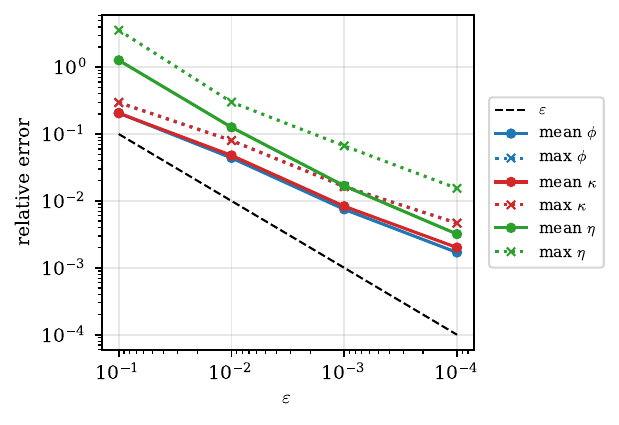}
    \caption{Relative errors for Test~\ref{subs:test 3}, frequency domain.}
    \label{fig:freq relative error test 3}
  \end{minipage}\hfill
  \begin{minipage}{0.48\textwidth}
    \centering
    \includegraphics[width=\textwidth]{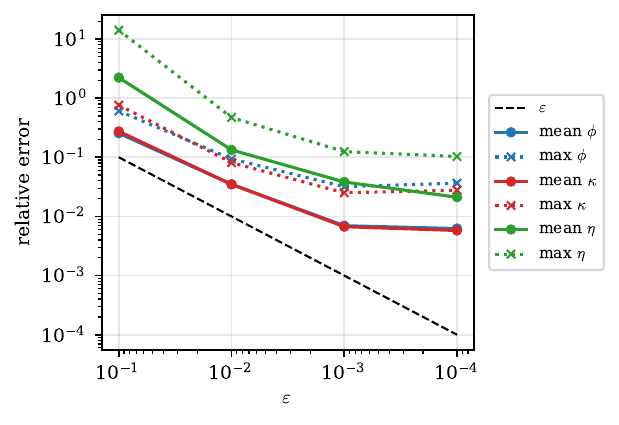}
    \caption{Relative errors for Test~\ref{subs:test 3}, time domain.}
    \label{fig:time relative error test 3}
  \end{minipage}
\end{figure}

\noindent
The results for this test are reported in Tables~\ref{tab:freq costs test 3}--\ref{tab:time costs test 3} and Figures~\ref{fig:freq relative error test 3}--\ref{fig:time relative error test 3} for both the frequency and time domains. In the frequency domain, the error once again closely tracks the decay of the tolerance parameter, despite higher values of the maximum condition number. In the time domain, on the other hand, the errors decrease with $\varepsilon$ down to $\varepsilon = 10^{-3}$; below this value, the errors on $\phi^{\bm{\mu}}$ and $\kappa^{\bm{\mu}}$ stagnate at the level of the hyper-reduction error of the \ac{rhs}, while the error on $\eta^{\bm{\mu}}$ still decreases, though at a slower rate. As in Test~\ref{subs:test 2}, the conditioning of the reduced \ac{lhs} is not the limiting factor: its maximum condition number does not grow monotonically with the reduced dimension and remains below the values reached in Test~\ref{subs:test 2} (Table~\ref{tab:time costs test 3}). Despite this, the speedups are substantial -- ranging between three and four orders of magnitude relative to the \ac{hf} simulations. The benefit of adopting a \ac{rom} is particularly pronounced in this benchmark -- which is computationally far more demanding than the previous two -- and especially in the time domain. A visual comparison of the \ac{fom} and \ac{rom} solutions, together with the pointwise error, is provided in Figures~\ref{fig:freq solution test 3}--\ref{fig:time solution test 3} in Appendix~\ref{appdx:appendix A} for both domains.

\begin{table}[htbp]
  \centering
  \small
  \begin{tabular}{c ccc c cc cc cc}
\toprule
 & \multicolumn{3}{c}{reduced dimension} & \multicolumn{1}{c}{well-posedness} & \multicolumn{2}{c}{FOM (per solve)} & \multicolumn{2}{c}{ROM (per solve)} & \multicolumn{2}{c}{speedup} \\
\cmidrule(lr){2-4}\cmidrule(lr){5-5}\cmidrule(lr){6-7}\cmidrule(lr){8-9}\cmidrule(lr){10-11}
$\varepsilon$ & $N^{\phi}$ & $N^{\kappa}$ & $N^{\eta}$ & max $\mathrm{cond}_2$ & time [s] & memory [Mb] & time [s] & memory [Mb] & time & memory \\
\midrule
$10^{-1}$ & 12 & 13 & 4 & $1.3\cdot 10^{5}$ & 706 & 51\,582 & 0.176 & 40.5 & 4\,002 & 1\,274 \\
$10^{-2}$ & 33 & 33 & 5 & $9.0\cdot 10^{5}$ & 706 & 51\,582 & 0.138 & 40.7 & 5\,115 & 1\,269 \\
$10^{-3}$ & 48 & 48 & 6 & $8.4\cdot 10^{6}$ & 706 & 51\,582 & 0.204 & 41 & 3\,466 & 1\,258 \\
$10^{-4}$ & 63 & 63 & 7 & $1.0\cdot 10^{10}$ & 706 & 51\,582 & 0.532 & 47.7 & 1\,327 & 1\,082 \\
\bottomrule
\end{tabular} \space
  \caption{Reduced dimensions, maximum condition number of the hyper-reduced LHS over $\mathcal{P}_{\texttt{ON}}$, cost per solve and average speedups for Test~\ref{subs:test 3}, frequency domain.}
  \label{tab:freq costs test 3}
\end{table}

\begin{table}[htbp]
  \centering
  \small
  \begin{tabular}{c ccc c cc cc cc}
\toprule
 & \multicolumn{3}{c}{reduced dimension} & \multicolumn{1}{c}{well-posedness} & \multicolumn{2}{c}{FOM (per solve)} & \multicolumn{2}{c}{ROM (per solve)} & \multicolumn{2}{c}{speedup} \\
\cmidrule(lr){2-4}\cmidrule(lr){5-5}\cmidrule(lr){6-7}\cmidrule(lr){8-9}\cmidrule(lr){10-11}
$\varepsilon$ & $N^{\phi}$ & $N^{\kappa}$ & $N^{\eta}$ & max $\mathrm{cond}_2$ & time [s] & memory [Mb] & time [s] & memory [Mb] & time & memory \\
\midrule
$10^{-1}$ & 184 & 225 & 32 & $1.1\cdot 10^{8}$ & 141\,196 & 10\,316\,372 & 6.72 & 2\,837 & 21\,026 & 3\,637 \\
$10^{-2}$ & 720 & 732 & 60 & $5.4\cdot 10^{8}$ & 141\,196 & 10\,316\,372 & 12.6 & 2\,909 & 11\,242 & 3\,546 \\
$10^{-3}$ & 1190 & 1190 & 84 & $2.8\cdot 10^{8}$ & 141\,196 & 10\,316\,372 & 16.5 & 2\,994 & 8\,533 & 3\,446 \\
$10^{-4}$ & 1776 & 1792 & 112 & $4.1\cdot 10^{9}$ & 141\,196 & 10\,316\,372 & 21.7 & 3\,151 & 6\,505 & 3\,274 \\
\bottomrule
\end{tabular} \space
  \caption{Reduced dimensions, maximum condition number of the reduced LHS over $\mathcal{P}_{\texttt{ON}}$, cost per solve and average speedups for Test~\ref{subs:test 3}, time domain.}
  \label{tab:time costs test 3}
\end{table}

\section{Conclusions}
\label{sec:conclusions}

In this work, we develop a general-purpose framework for projection-based \acp{rom} applied to parameterised hydroelasticity problems on \acp{vlfs}. Starting from the monolithic, mixed-dimensional \ac{fom} of~\cite{COLOMESMONOLITHIC2023714}, we construct reduced subspaces via \ac{tpod} in the frequency domain and via an \ac{strb} approach in the time domain. For computational efficiency, we hyper-reduce the resulting operators using \ac{deim} and \ac{mdeim}. The methodology is agnostic to the dimensionality and geometry of the fluid and structural domains, as well as to the specific parameterisation of the problem. To the best of our knowledge, this is among the first applications of projection-based \acp{rom} to hydroelasticity problems on \acp{vlfs}, and the first to combine the \ac{strb} approach with hyper-reduction of the weak form in an \ac{fsi} setting.

The numerical results in Section~\ref{sec:results}, obtained across three benchmark problems in both the frequency and time domains, demonstrate the accuracy and efficiency of the proposed approach. In terms of accuracy, the relative error of the \ac{rom} solution in the frequency domain tracks the tolerance $\varepsilon$ across all tests, in agreement with the error estimates in Subsection~\ref{subs:error estimates of the reduced system}. In the time domain, error convergence matches the decay of $\varepsilon$ closely for the simplest parameterisation (Test~\ref{subs:test 1}), but more loosely for the richer ones (Tests~\ref{subs:test 2}--\ref{subs:test 3}), where the error is dominated by the hyper-reduction of the \ac{rhs}. In Test~\ref{subs:test 3}, a larger training set for the hyper-reduction of the residual proves necessary for the \ac{deim} approximation to generalise to unseen parameters. In terms of efficiency, the speedups are substantial in every test and grow with the cost of the underlying \ac{fom}: from one to two orders of magnitude for the two-dimensional benchmarks (Tests~\ref{subs:test 1}--\ref{subs:test 2}) up to three or four orders of magnitude for the three-dimensional benchmark (Test~\ref{subs:test 3}), where a single \ac{hf} time-domain solve takes on the order of a day.

Despite these encouraging results, several avenues for improvement remain. First, because richer parameterisations in the time domain are associated with lower accuracy, and since enriching the training set was key to the accuracy of Test~\ref{subs:test 3}, it is worth investigating whether alternative (e.g. adaptive) training-set sampling strategies improve the convergence of the \ac{strb} approach, or whether a different collocation method for hyper-reducing the \ac{rhs} -- such as \ac{sopt}~\cite{Lauzon_2024} -- offers advantages. Second, we plan to address nonlinear problems in future work, which will require a nonlinear \ac{rom} strategy, such as a deep-learning-based model~\cite{Fresca_2021}.

\printbibliography

\appendix

\section[Appendix A]{Figures}
\label{appdx:appendix A}

The figures below complement the quantitative results of Section~\ref{sec:results} with a visual comparison between the \ac{fe} and \ac{rom} solutions, and their pointwise difference, at a representative online parameter for each test (and, where applicable, the last time step).

\begin{figure}[h]
  \centering
  \includegraphics[width=\textwidth]{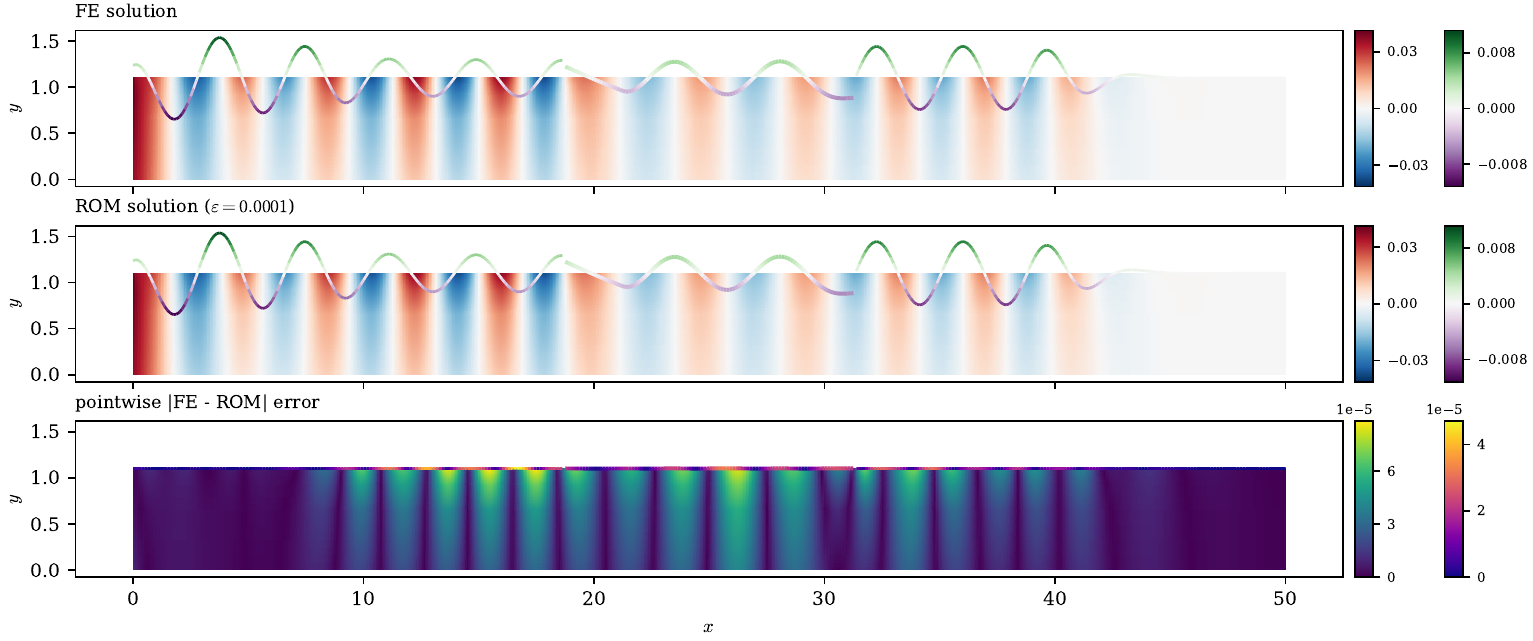}
  \caption{Test~\ref{subs:test 1}, frequency domain: FE solution, ROM solution and pointwise error, at $\bm{\mu}^{(7)} \doteq (\mu_1,\mu_2,\mu_3) = (3.75, 468, 55.9)$.}
  \label{fig:freq solution test 1}
\end{figure}

\begin{figure}[h]
  \centering
  \includegraphics[width=\textwidth]{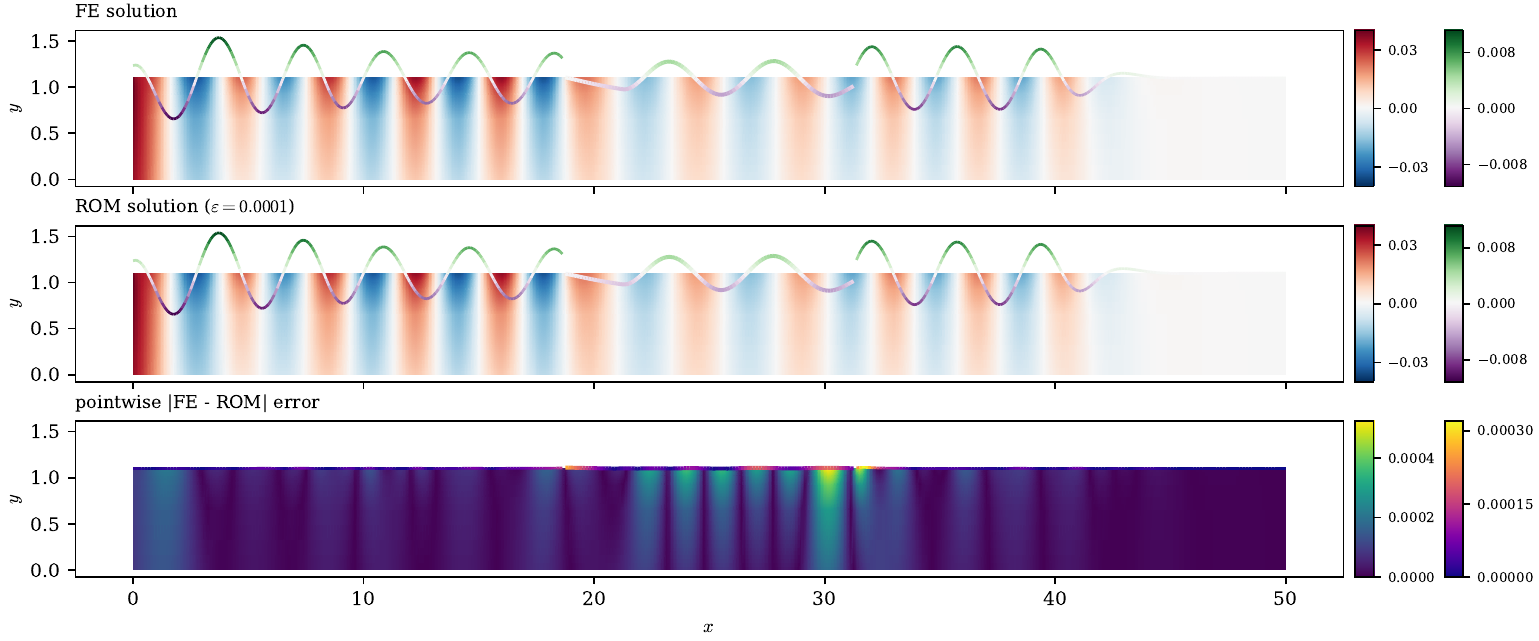}
  \caption{Test~\ref{subs:test 1}, time domain: FE solution, ROM solution and pointwise error, at $\bm{\mu}^{(7)} \doteq (\mu_1,\mu_2,\mu_3) = (3.75, 468, 55.9)$ and the last time step.}
  \label{fig:time solution test 1}
\end{figure}

\begin{figure}[h]
  \centering
  \includegraphics[width=\textwidth]{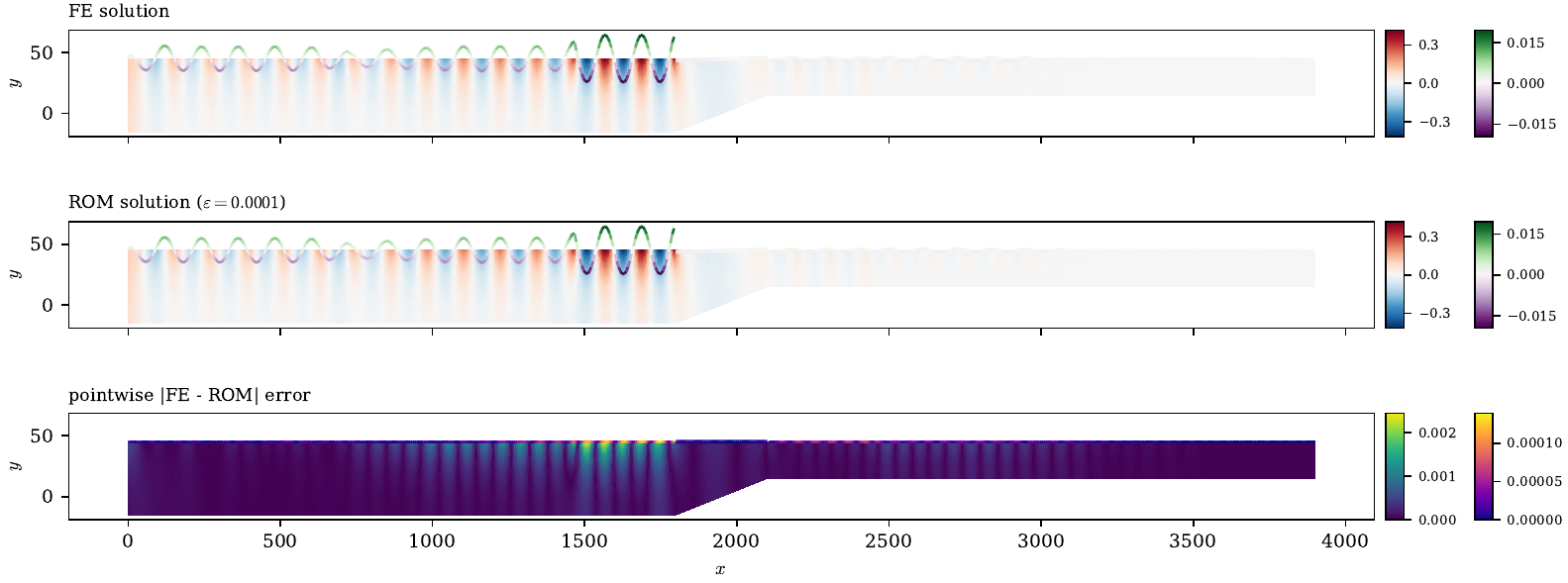}
  \caption{Test~\ref{subs:test 2}, frequency domain: FE solution, ROM solution and pointwise error, at $\bm{\mu}^{(5)} \doteq (\mu_1,\mu_2,\mu_3) = (120, 10.7, 0.439)$.}
  \label{fig:freq solution test 2}
\end{figure}

\begin{figure}[h]
  \centering
  \includegraphics[width=\textwidth]{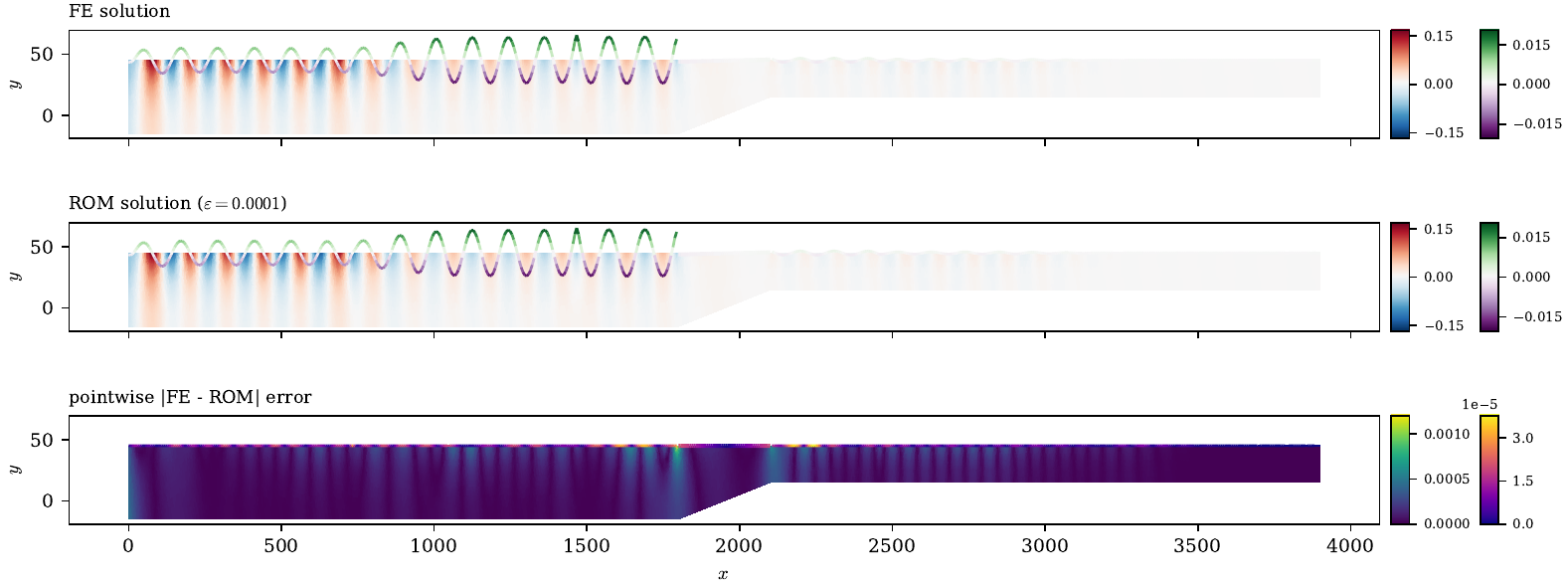}
  \caption{Test~\ref{subs:test 2}, time domain: FE solution, ROM solution and pointwise error, at $\bm{\mu}^{(5)} \doteq (\mu_1,\mu_2,\mu_3) = (120, 10.7, 0.439)$ and the last time step.}
  \label{fig:time solution test 2}
\end{figure}

\begin{figure}[htbp]
  \centering
  \includegraphics[width=\textwidth]{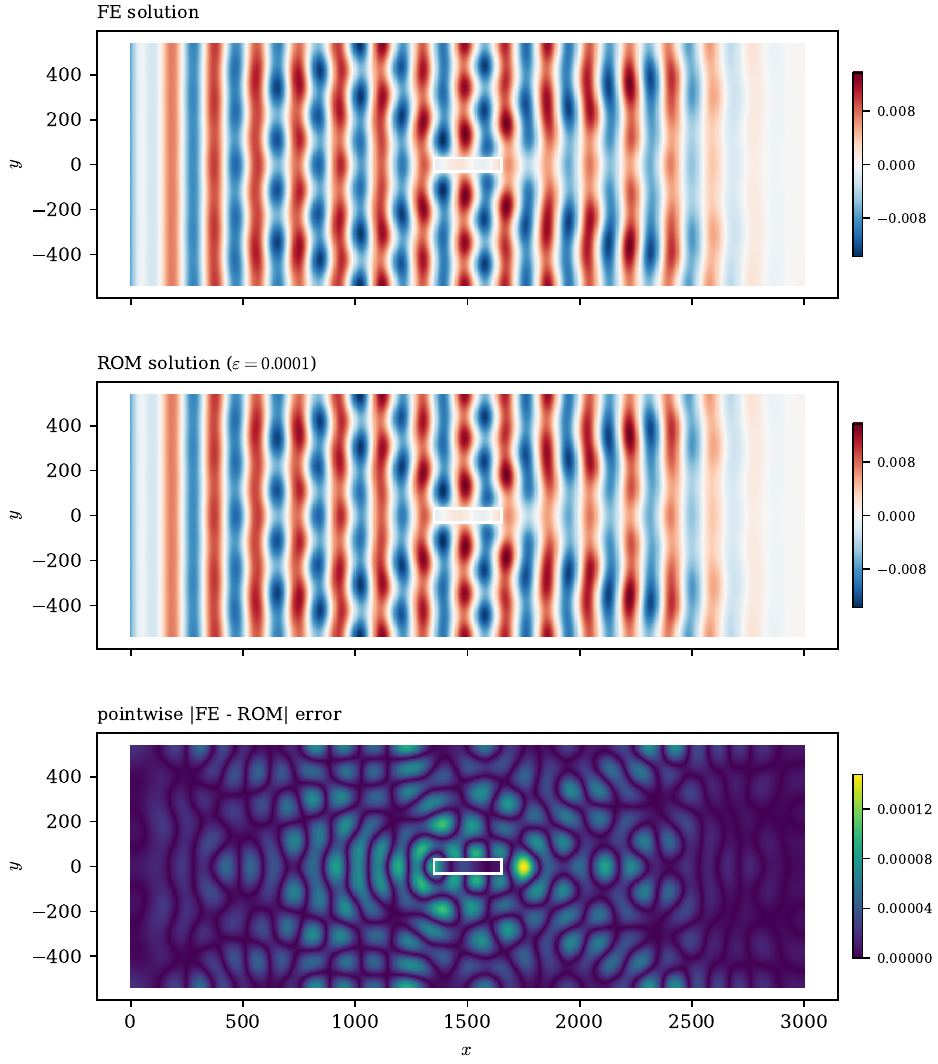}
  \caption{Test~\ref{subs:test 3}, frequency domain: FE solution, ROM solution and pointwise error, at $\bm{\mu}^{(5)} \doteq (\mu_1,\mu_2,\mu_3) = (188, 44.4, 0.439)$, shown as a plan view of the free-surface elevation $\kappa$ and plate deflection $\eta$.}
  \label{fig:freq solution test 3}
\end{figure}

\begin{figure}[htbp]
  \centering
  \includegraphics[width=\textwidth]{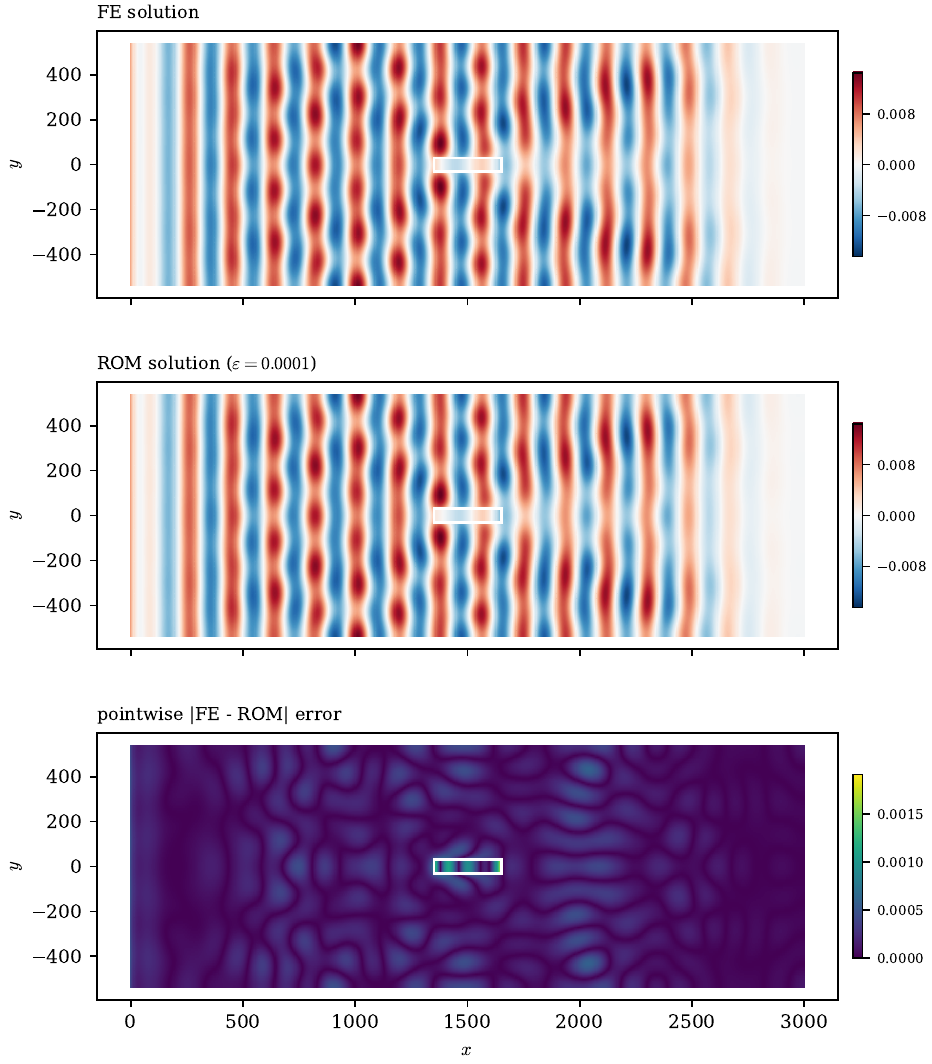}
  \caption{Test~\ref{subs:test 3}, time domain: FE solution, ROM solution and pointwise error, at $\bm{\mu}^{(5)} \doteq (\mu_1,\mu_2,\mu_3) = (188, 44.4, 0.439)$ and the last time step, shown as a plan view of the free-surface elevation $\kappa$ and plate deflection $\eta$.}
  \label{fig:time solution test 3}
\end{figure}

\end{document}